\documentclass[a4paper,12pt]{article}

\usepackage[T1]{fontenc}
\usepackage[utf8]{inputenc}
\IfFileExists{cm-super-t1.map}{}{\usepackage[nomath]{lmodern}}
\usepackage[intlimits]{amsmath}
\usepackage{amssymb}
\usepackage{amsthm}
\usepackage{mathtools}
\usepackage{mathrsfs}
\usepackage{bm}
\usepackage{geometry}
\usepackage{xcolor}
\usepackage[hidelinks,bookmarksnumbered=true,bookmarksdepth=2]{hyperref}
\hypersetup{
  pdftitle={The inverse boundary value problem for the p-Laplacian on bordered surfaces of arbitrary genus},
  pdfauthor={Catalin I. Carstea, Manas Kar, Subham Mishra}
}

\newcommand{\R}{\mathbb{R}}

\newcommand{\Id}{\operatorname{Id}}
\newcommand{\tr}{\operatorname{tr}}
\newcommand{\Div}{\operatorname{div}}
\newcommand{\C}{\mathbb C}
\newcommand{\Z}{\mathbb Z}
\newcommand{\T}{\mathbb T}
\newcommand{\Tr}{\operatorname{Tr}}
\newcommand{\supp}{\operatorname{supp}}
\newcommand{\Sym}{\operatorname{Sym}}
\newcommand{\ind}{\operatorname{ind}}
\newcommand{\bd}{\partial M}
\newcommand{\inter}{M^\circ}
\newcommand{\pair}[2]{\langle #1,#2\rangle}
\newcommand{\LL}{\mathcal L}
\newcommand{\PP}{\mathcal P}
\newcommand{\RR}{\mathcal R}
\newcommand{\EE}{\mathcal E}
\newcommand{\TT}{\mathcal T}
\newcommand{\NN}{\mathcal N}
\newcommand{\JJ}{\mathcal J}
\newcommand{\CC}{\mathcal C}
\newcommand{\X}{\mathsf X}
\newcommand{\Y}{\mathsf Y}
\newcommand{\lin}{\mathrm{lin}}
\newcommand{\eps}{\varepsilon}
\newcommand{\wt}{\widetilde}
\newcommand{\bmat}[1]{\begin{pmatrix}#1\end{pmatrix}}
\newcommand{\dmu}{d\mu_h}
\newcommand{\muf}{d\mu_0}
\newcommand{\vol}{\operatorname{Vol}}

\newtheorem{theorem}{Theorem}[section]
\newtheorem{proposition}[theorem]{Proposition}
\newtheorem{lemma}[theorem]{Lemma}
\newtheorem{corollary}[theorem]{Corollary}
\theoremstyle{definition}

\theoremstyle{remark}
\newtheorem{remark}[theorem]{Remark}
\allowdisplaybreaks[2]
\title{The inverse boundary value problem for the $p$-Laplacian
on bordered surfaces of arbitrary genus}
\author{C\u{a}t\u{a}lin I. C\^{a}rstea\thanks{Department of Applied Mathematics,
National Yang Ming Chiao Tung University, Hsinchu 300, Taiwan. Email catalin.carstea@gmail.com}
\and Manas Kar\thanks{Department of Mathematics, Indian Institute of Science Education
and Research Bhopal, Bhopal 462066, Madhya Pradesh, India. Email manas@iiserb.ac.in}
\and Subham Mishra\thanks{Department of Mathematics, Indian Institute of Science
Education
and Research Bhopal, Bhopal 462066, Madhya Pradesh, India. Email subham23@iiserb.ac.in}}
\date{}

\begin{document}
\maketitle

\begin{abstract}
Let $M$ be a compact connected oriented surface with smooth nonempty boundary.
We consider the inverse boundary value problem for
\[
 \Div_g\big(|du|_g^{p-2}\nabla_g u\big)=0,\qquad 1<p<\infty.
\]
For $p\neq2$, we prove that the nonlinear Dirichlet-to-Neumann map determines a
smooth Riemannian metric $g$ up to a diffeomorphism fixing the boundary
pointwise. We allow arbitrary genus and any number of boundary components. The
main step is to construct a real solution whose differential never vanishes. A
holomorphic immersion gives two globally defined phase variables, even when
distinct points of the surface have the same image. We use these variables to
construct a modulated Wolff solution and solve the correction equation on the
surface. Equality of the boundary currents and an index argument then give a
common Dirichlet value at which both equations can be linearized. We recover the
metric pointwise from the resulting conductivity density and the differential of
the solution. Symmetric second differences of the energy in all smooth
directions at one such voltage also suffice for uniqueness. Finally, the maximum
winding of the current and tangential derivative over admissible voltages
equals the negative Euler characteristic, even for $p=2$. The main results, including the linear inverse theorem used in the proof, have been formalized in the Lean~4 proof assistant.
\end{abstract}

\medskip
\noindent\textbf{2020 Mathematics Subject Classification.}\par
\noindent Primary 35R30.\quad Secondary 35J92, 58J32, 30F15.

\smallskip
\noindent\textbf{Keywords.}\par
\noindent Inverse boundary value problem, $p$-Laplacian, bordered Riemann
surface, Dirichlet-to-Neumann map, Wolff solution, noncritical solution.
\section{Introduction and statement of results}\label{sec:intro}
Let $M$ be a compact connected oriented $C^\infty$ surface with nonempty
$C^\infty$ boundary $\bd$. We allow $\bd$ to have several connected components.
All metrics and coefficients that we call smooth are smooth up to the boundary.
Fix $1<p<\infty$. For a Riemannian metric $g$ on $M$, we consider the Dirichlet
problem
\begin{equation}\label{eq:dir}
 \begin{cases}
 \Delta_{p,g}u:=\Div_g\big(|du|_g^{p-2}\nabla_g u\big)=0&\text{in }\inter,\\
 u=f&\text{on }\bd .
 \end{cases}
\end{equation}
We write $\nabla_g u=g^{-1}du$ and $|du|_g^2=g^{-1}(du,du)$. The energy of a
function $u$ is
\begin{equation}\label{eq:energy}
 E_{p,g}(u)=\frac1p\int_M |du|_g^p\,dV_g .
\end{equation}
The inverse problem is to determine $g$ by prescribing the boundary voltage $f$
and measuring the corresponding current on $\bd$. To compare measurements for
different metrics, we regard the current as a functional on boundary voltages.
Set
\[
 X_p(\bd)=W^{1-1/p,p}(\bd),\qquad p'=\frac{p}{p-1}.
\]
We use the Sobolev--Slobodeckij trace norm, defined in a fixed smooth atlas.
The space and its dual are independent of the choice of equivalent norms.
For $f\in X_p(\bd)$, denote the unique variational solution of \eqref{eq:dir} by
$u_f$. The nonlinear Dirichlet-to-Neumann map $\Lambda_{p,g}:X_p(\bd)\to
X_p(\bd)^*$ is defined by
\begin{equation}\label{eq:DN}
 \pair{\Lambda_{p,g}(f)}h
  =\int_M |du_f|_g^{p-2}\langle du_f,dw_h\rangle_g\,dV_g,
 \qquad \Tr w_h=h.
\end{equation}
Here $w_h\in W^{1,p}(M)$, and the inner product on covectors is the one induced
by $g^{-1}$. The flux is defined by continuity at $du_f=0$. The weak formulation
shows that the right-hand side of \eqref{eq:DN} is independent of the choice of
$w_h$. In particular no arclength measure associated with an unknown metric
enters the definition of equality of the maps.

A change of variables by a diffeomorphism $\Phi:M\to M$ which fixes $\bd$
pointwise gives
\begin{equation}\label{eq:gauge}
 \Lambda_{p,(\Phi^{-1})^*g}=\Lambda_{p,g}.
\end{equation}
There is a simple reason to distinguish the exponent $2$. If $\omega$ is a
smooth real function on $M$, then
\[
 |du|_{e^{2\omega}g}^{p}\,dV_{e^{2\omega}g}
     = e^{(2-p)\omega}|du|_g^p\,dV_g .
\]
Thus at $p=2$ every conformal multiple of $g$ gives the same measurements. We
prove that for each $p\neq2$ the change of variables in \eqref{eq:gauge}
accounts for all the nonuniqueness.

\subsection{Background and relation to previous work}

Calder\'on~\cite{Cal} asked whether the energy dissipated by all boundary
voltages determines the conductivity of a body. In the linear problem this
energy is a quadratic form, so polarization gives the full
Dirichlet-to-Neumann map. For an introduction to the linear theory see
Feldman, Salo and Uhlmann~\cite{FSU}. In the plane, Nachman~\cite{Na}
proved uniqueness for smooth scalar conductivities, and Astala and
P\"aiv\"arinta~\cite{AP} proved it for bounded measurable conductivities
with a positive lower bound. An anisotropic conductivity has the additional
freedom of a boundary-fixing change of variables. Astala, Lassas and
P\"aiv\"arinta~\cite{ALP} identified this ambiguity in the plane. The
corresponding theorem of Henkin and Santacesaria~\cite[Corollary~1.2]{HS}
on bordered surfaces is the linear inverse result we use in
Section~\ref{sec:recovery}.

The distinction between a conformal class and a metric is central to the
surface problem. Lassas and Uhlmann~\cite{LU} recovered the conformal class
of a surface from harmonic Cauchy data on an open part of its boundary.
For the Riemannian minimal surface equation, C\^arstea, Lassas, Liimatainen
and Oksanen~\cite{CLLO} used the third linearization to recover the
conformal factor as well. In the present problem a single linearization
at a suitable nonconstant solution already contains the scale of the
metric when $p\ne2$. The choice of that solution is the main difficulty.

For the weighted equation
\[
 \Div_g\big(\sigma|du|_g^{p-2}\nabla_g u\big)=0,
\]
multiplying the boundary value by a constant only rescales the solution.
Moreover, at a critical point the differential of the flux vanishes for
$p>2$ and is singular for $1<p<2$. Thus linearization at a constant
solution cannot give a uniformly elliptic equation for $p\ne2$.
Hannukainen, Hyv\"onen and Mustonen~\cite{HHM} considered a different
variation, differentiating with respect to the conductivity in a family
that includes regularized equations.

Salo and Zhong~\cite{SZ} determined boundary values of the weight using
solutions that concentrate near a boundary point. Their real solutions
use the periodic profile introduced by Wolff~\cite{W}. Brander~\cite{Br}
recovered the first derivatives of the weight at the boundary. His
thesis~\cite{BrTh} gives a broader account of the inverse problem.
Brander, Kar and Salo~\cite{BKS} used Wolff solutions to detect inclusions
by the enclosure method. Brander, Harrach, Kar and Salo~\cite{BHKS}
combined this method with monotonicity, while Brander, Ilmavirta and
Kar~\cite{BIK} treated perfectly conducting and insulating inclusions.
For two ordered positive Lipschitz weights in the plane, Guo, Kar and
Salo~\cite[Theorem~1.1]{GKS} combined monotonicity with unique continuation
to prove interior uniqueness.

The direct precursor of Theorem~\ref{th:weight} is the planar result of
C\^arstea and Feizmohammadi~\cite[Theorem~1.2]{CF}. They recovered an
arbitrary smooth positive scalar weight by linearizing at a solution
without critical points. The linearized conductivity is anisotropic even
when the original weight is scalar. On a surface, we must also recover the
unknown metric modulo \eqref{eq:gauge}. Section~\ref{sec:recovery} shows
how to do this from the linearized conductivity and the differential
of the background solution.

For a planar domain with holes, one can extend the coefficients to a disk,
solve the equation there and restrict a noncritical solution to the original
domain. In Section~\ref{sub:genuszero} we use the nonlinear
Rad\'o theorem of Alessandrini and Sigalotti~\cite[Theorem~5.1(a)]{AS} to
construct such a solution on the disk. Filling the boundary circles of a surface
of positive genus leaves its handles in place. The $p$-harmonic coordinates
of Julin, Liimatainen and Salo~\cite{JLS} provide noncritical solutions
locally, whereas our argument requires one solution on all of $M$.

We construct this solution by adapting the modulated Wolff solutions of
Colbrook~\cite{Col} and Qiu, Xu, Zhao and Zhou~\cite{Q}. Both preprints
address scalar uniqueness in Euclidean dimensions at least three.
Colbrook's construction of noncritical solutions also covers dimension two.
The immersion theorem of Gunning and Narasimhan~\cite{GN} supplies
single-valued functions $x,y$ on a neighborhood of $M$ for which $dx,dy$
are linearly independent and $g$ is conformal to $dx^2+dy^2$. Distinct
points of $M$ with the same image $(x,y)$ may carry different values of
the coefficient. We therefore solve the transport equations for the
amplitude and phase, and the final correction equation, on the surface
itself enlarged by a collar.

\subsection{Main results}
\begin{theorem}\label{th:main}
Let $g_1$ and $g_2$ be smooth Riemannian metrics on $M$, and let
$p\in(1,\infty)\setminus\{2\}$. Then
\[
 \Lambda_{p,g_1}=\Lambda_{p,g_2}
\]
if and only if there exists an orientation-preserving $C^\infty$ diffeomorphism
$\Phi:M\to M$ such that
\[
 \Phi|_{\bd}=\Id,\qquad \Phi^*g_2=g_1 .
\]
\end{theorem}
The diffeomorphism fixes each boundary component pointwise. In
Corollary~\ref{cor:twosurfaces} we also allow the two surfaces to be different
at the outset.

The main analytic ingredient is the following existence result for the weighted
equation. We call $u\in C^1(M)$ \emph{noncritical} if $du$ is nowhere zero on
$M$, including the boundary. By compactness this is equivalent to a positive
lower bound for $|du|_g$.
\begin{theorem}\label{th:exist}
Let $g$ be smooth and $\sigma\in C^\infty(M)$ be strictly positive. For every
fixed $1<p<\infty$ there is a real smooth solution of
\begin{equation}\label{eq:weighted}
 \Div_g\big(\sigma |du|_g^{p-2}\nabla_g u\big)=0
\end{equation}
on a neighborhood of $M$ in a larger surface, with smoothly extended
coefficients, such that
\begin{equation}\label{eq:positive}
 \inf_M |du|_g>0 .
\end{equation}
\end{theorem}

The boundary value furnished by Theorem~\ref{th:exist} may depend on $p$,
$\sigma$ and $g$. For the inverse problem we only need to make this choice for
$g_1$. The data will imply that the solution for $g_2$ with the same trace is
also noncritical. The construction imposes no trace on the auxiliary
outer boundary. This freedom is used when we solve the adjoint problem in
Section~\ref{sec:exact}.

Write $\Lambda_{p,\sigma,g}$ for the map obtained by solving \eqref{eq:weighted}
and inserting $\sigma$ in the integral in \eqref{eq:DN}. The conformal change of
the energy gives the following consequence of Theorem~\ref{th:main}.
\begin{theorem}\label{th:weight}
Let $\sigma_j$ be smooth strictly positive weights and $g_j$ smooth metrics on
$M$. For $p\neq2$ put $\widehat g_j=\sigma_j^{2/(2-p)}g_j$. Then
\[
 \Lambda_{p,\sigma_1,g_1}=\Lambda_{p,\sigma_2,g_2}
\]
if and only if there is a smooth diffeomorphism $\Phi:M\to M$ fixing $\bd$
pointwise such that $\Phi^*\widehat g_2=\widehat g_1$. If $g_1=g_2$ is known,
the weight is uniquely determined for every $1<p<\infty$, including $p=2$.
\end{theorem}
For the Euclidean metric on a smooth bounded plane domain and $p\ne2$,
the last assertion recovers the scalar uniqueness theorem
of C\^arstea and Feizmohammadi~\cite[Theorem~1.2]{CF}.

It is natural to ask how much one needs to know about the metric in order to
choose a suitable voltage in advance. Near a flat metric induced by an immersion
the same trace works on a whole interval of exponents.
\begin{theorem}\label{th:fixed}
Fix a smooth immersion $\kappa=(x,y):M\to\R^2$, a constant symmetric positive
definite matrix $G_0$, and $a\in\R^2\setminus\{0\}$. Set
\[
 g_0=\kappa^*\big((G_0)_{ij}\,dx^i\otimes dx^j\big),\quad
 \ell=a\cdot\kappa,\qquad s_0=(a^TG_0^{-1}a)^{1/2}.
\]
Given $0<\alpha<1$ and a compact interval $I\Subset(1,\infty)$, there are
$\eps_I,C_I>0$ such that, for $p\in I$ and $\|g-g_0\|_{C^{1,\alpha}}<\eps_I$,
the solution of \eqref{eq:dir} with $f_0=\ell|_{\bd}$ satisfies
\begin{equation}\label{eq:fixed}
 \|u_{p,g}-\ell\|_{C^{2,\alpha}}\leq C_I\|g-g_0\|_{C^{1,\alpha}},
 \qquad \inf_M |du_{p,g}|_{g_0}\geq s_0/2 .
\end{equation}
The norms are taken in a fixed finite atlas on $M$.
\end{theorem}
For any genus, such immersions exist by Lemma~\ref{lem:frame} below. For general
compact families of smooth metrics and exponents we obtain a finite family of
traces in Corollary~\ref{cor:finite}.

\subsection{Reduction to a common boundary value}

The following proposition isolates the part of the inverse argument which is
independent of the construction of the solution.
\begin{proposition}\label{prop:conditional}
Suppose $p\neq2$ and $\Lambda_{p,g_1}=\Lambda_{p,g_2}$. If a smooth boundary
value $f_0$ gives a noncritical solution for $g_1$, then the conclusion of
Theorem~\ref{th:main} holds.
\end{proposition}
To see why it suffices to construct one solution, fix a reference metric and
resolve the two gradients into normal and tangential components on the boundary.
The tangential components agree. Where they vanish, the common current
determines the sign of the normal components. The gradients are therefore
homotopic on $\bd$ through nonzero fields. The first gradient supplies a global
frame in which its direction is constant. The boundary degree of the second
gradient in this frame is zero. By the local index theorem of Alessandrini and
Sigalotti~\cite{AS}, each interior critical point would contribute strictly
negative degree. Consequently the second gradient never vanishes.

We can now differentiate both boundary maps. Let $C$ be the conductivity density
of one of the linearized equations and $u$ its background solution. In dimension
two, the determinant of $C$ is an intrinsic scalar, and
\[
 \det C=(p-1)|du|_g^{2p-4}.
\]
For $p\neq2$ this determines the length of $du$. Moreover, $u$ solves its own
linearized equation with the original boundary value. Thus the diffeomorphism
relating the two linearized conductivities also identifies the two
differentials. The pointwise formula in Lemma~\ref{lem:algebra} then determines
the metric.

\subsection{Second variations and the topology of the surface}
The following refinement uses scalar measurements near one chosen voltage.
Define the reduced energy
\[
 \mathsf E_g(f)= E_{p,g}(u_f)=p^{-1}\langle\Lambda_{p,g}(f),f\rangle .
\]
Here and below we write $\mathsf E_{\sigma,g}$ in the presence of a weight. For
a smooth variation $k$ define the symmetric response, whenever it exists, by
\begin{equation}\label{eq:symintro}
 \mathsf S_{g,f}(k)=\lim_{t\to0}
 \frac{\mathsf E_g(f+tk)+\mathsf E_g(f-tk)-2\mathsf E_g(f)}{t^2}.
\end{equation}
This definition involves no subtraction of an independently measured current.

\begin{theorem}\label{th:response}
Let $p\neq2$ and let $f$ be a smooth trace whose solution for $g_1$ is
noncritical on $M$. Assume that, for every smooth real $k$ on $\bd$, the
two limits in \eqref{eq:symintro} exist as finite real numbers and are equal. Then $\Phi^*g_2=g_1$ for a smooth
boundary-fixing diffeomorphism.
\end{theorem}
Section~\ref{sec:response} proves the theorem and treats the variational limit
for more general backgrounds. The statement requires infinitely many directions.
Scaling a single voltage alone cannot furnish these data.

Fix any known smooth positive density $ds$ on $\bd$. For smooth real $f$ define
the continuous current function $j_f$ by
\[
 \langle\Lambda_{p,\sigma,g}(f),k\rangle=\int_{\bd} k\,j_f\,ds
 \quad (k\in C^\infty(\bd)).
\]
In a positively oriented parameter $t$ with $ds=\omega(t)|dt|$, put $\partial_s
f=\omega^{-1}\partial_t f$. Use the same orientation for degrees. When
$j_f+i\partial_s f$ is nowhere zero on $\bd$, set
\begin{equation}\label{eq:winddef}
 \operatorname{wind}(f)=\sum_{\Gamma\subset\bd}
   \deg\left(\left.\frac{j_f+i\partial_s f}{|j_f+i\partial_s f|}\right|_\Gamma\right),
\end{equation}
where the sum runs over boundary components. Replacing $ds$ by a positive
multiple rescales both terms by the same positive function.
\begin{theorem}\label{th:genus}
Let $g_{\rm top}$ be the genus of $M$ and $b\geq1$ the number of its boundary
components. For every fixed $1<p<\infty$, smooth metric $g$ and smooth strictly
positive weight $\sigma$, the full boundary map satisfies
\[
 \max_{f}\operatorname{wind}(f)=-\chi(M)=2g_{\rm top}+b-2 ,
\]
where the maximum is over smooth real traces for which \eqref{eq:winddef} is
defined. The maximizers are exactly the traces with a noncritical solution on
$M$.
\end{theorem}
In particular, if the boundary consists of $b$ circles, its measured currents
determine the genus by
\[
 g_{\rm top}=\tfrac12\big(2-b+\max_f\operatorname{wind}(f)\big).
\]
Here the measurement at a given voltage is the full current on every circle.

\subsection{Formalization}

Theorems~\ref{th:main}, \ref{th:exist}, \ref{th:weight}, \ref{th:fixed},
\ref{th:response}, \ref{th:genus}, \ref{th:mixedrecovery}, \ref{th:form}
and~\ref{th:HS} have been formalized in the Lean~4 proof assistant, using the
libraries Mathlib and Tau Ceti. The proofs have been checked by Lean's kernel
and depend only on its standard axioms. In particular, the formalization does
not assume the results of Henkin and Santacesaria~\cite{HS}, Gunning and
Narasimhan~\cite{GN}, and Alessandrini and Sigalotti~\cite{AS} that we cite
below. What is needed from them is also proved in Lean. The source code, with notes
on the formal statements and proofs, is available at
\begin{center}
\url{https://github.com/catalin-carstea/p-laplace-arbitrary-genus-lean}.
\end{center}

\subsection{Organization of the paper}

Sections~\ref{sec:forward}--\ref{sec:recovery} establish
Proposition~\ref{prop:conditional}. We construct a global coframe in
Section~\ref{sec:frame} and study the periodic linearized equation in
Section~\ref{sec:profile}. Section~\ref{sec:modulation} gives the two transport
equations and an approximate solution to any finite order. We correct this
solution in Section~\ref{sec:exact}, completing the proofs of
Theorems~\ref{th:exist} and~\ref{th:main}.

Section~\ref{sec:prescribed} treats prescribed boundary values. In
Section~\ref{sec:weights} we prove Theorem~\ref{th:weight} and consider
measurements at two exponents and a mixed conductivity law.
Sections~\ref{sec:response} and~\ref{sec:topology} concern second variations and
the recovery of the genus, respectively. Appendix~\ref{app:hs} records the
linear inverse theorem in the notation used here.

\section{The forward problem and its geometric invariance}\label{sec:forward}
We collect the forward results used in the proof of Theorem~\ref{th:main}. The
pointwise boundary current will be needed before we know whether the second
solution has critical points. For this reason we first define the boundary map
weakly and then identify its continuous representative.

\subsection{The variational Dirichlet problem}
Fix a smooth reference metric $r$. Since $M$ is compact, the norms of covectors
induced by $r$ and by $g$ are uniformly equivalent and so are the associated
volume densities. In particular,
\[
 c|\xi|_r^p\leq |\xi|_g^p\,\frac{dV_g}{dV_r}\leq C|\xi|_r^p.
\]
The same inequalities hold after multiplication by a weight $\sigma$ bounded
above and below by positive constants. These bounds and uniform equivalence of
the metrics suffice for the variational assertions in this subsection.

\begin{proposition}\label{prop:forward}
For $f\in X_p(\bd)$ there is a unique minimizer of \eqref{eq:energy} in
\[
 \mathcal A_f=\{v\in W^{1,p}(M):\Tr v=f\}.
\]
It is the unique weak solution of \eqref{eq:dir}. The boundary map in
\eqref{eq:DN} is well defined, and
\begin{equation}\label{eq:bounds}
 \|u_f\|_{W^{1,p}}\leq C\|f\|_{X_p},\qquad
 \|\Lambda_{p,g}(f)\|_{X_p^*}\leq C\|f\|_{X_p}^{p-1}.
\end{equation}
For the weighted problem the same assertions hold with
\[
 E_{p,\sigma,g}(v)=\frac{1}{p}\int_M \sigma|dv|_g^p\,dV_g .
\]
\end{proposition}
\begin{proof}
Let $E:X_p(\bd)\to W^{1,p}(M)$ be a bounded linear extension for the trace. This
is obtained from the usual trace theorem in smooth boundary charts and a
partition of unity. A minimizing sequence $u_j$ can be chosen with energy at
most $E_{p,g}(Ef)+1$. Thus $du_j$ is bounded in $L^p$. Since $u_j-Ef$ has zero
trace, the Poincar\'e inequality bounds $\|u_j-Ef\|_{L^p}$ by
$C\|du_j-d(Ef)\|_{L^p}$. There is a weakly converging subsequence in $W^{1,p}$.
Its limit belongs to $\mathcal A_f$ by continuity of the trace, and weak lower
semicontinuity gives a minimizer.

For each base point the function $\xi\mapsto |\xi|_g^p/p$ is strictly convex.
Equality in the convexity inequality at the midpoint of two minimizing functions
forces their differentials to agree almost everywhere. Their difference is
constant on connected $M$ and has zero trace. This proves uniqueness. For a
variation $\phi\in W^{1,p}_0(M)$ the derivative at $t=0$ in $E_{p,g}(u_f+t\phi)$
exists by dominated convergence, since for $|t|\leq1$ the differentiated
integrand is bounded by
$C(|du_f|_g+|d\phi|_g)^{p-1}|d\phi|_g$. It follows that
\begin{equation}\label{eq:weak}
 \int_M |du_f|_g^{p-2}\langle du_f,d\phi\rangle_g\,dV_g=0
 \qquad(\phi\in W^{1,p}_0(M)).
\end{equation}
Conversely, the convexity inequality at $du_f$ applied to $dv$ and integrated
over $M$ bounds $E_{p,g}(v)-E_{p,g}(u_f)$ from below by the left side of
\eqref{eq:weak} with $\phi=v-u_f$. This proves minimality.

Comparison with $Ef$ gives $\|du_f\|_{L^p}\leq C\|f\|_{X_p}$, and the preceding
Poincar\'e argument gives the first estimate in \eqref{eq:bounds}. The
difference of two liftings of $h$ has zero trace, so \eqref{eq:weak} proves
independence of the lifting in \eqref{eq:DN}. With $w_h=Eh$, H\"older's
inequality gives
\[
 |\pair{\Lambda_{p,g}(f)}h|\leq
 C\|du_f\|_{L^p}^{p-1}\|Eh\|_{W^{1,p}}
 \leq C\|f\|_{X_p}^{p-1}\|h\|_{X_p}.
\]
Insertion of the positive factor $\sigma$ throughout gives the weighted assertions.
\end{proof}
In particular, using $u_f$ itself as the extension in \eqref{eq:DN} gives
\begin{equation}\label{eq:energyDN}
 \pair{\Lambda_{p,g}(f)}f=p E_{p,g}(u_f).
\end{equation}
For real $t$, uniqueness and homogeneity give $u_{tf}=tu_f$ and
$\Lambda_{p,g}(tf)=|t|^{p-2}t\Lambda_{p,g}(f)$, with value zero at $t=0$.

\subsection{The first variation without a gradient assumption}
We record a fact needed when only energy measurements are given. Write
$\sigma=1$ in the unweighted case, and let $J_g(\xi)=|\xi|_g^{p-2}\xi$ on
covectors, with $J_g(0)=0$. Pairings in this subsection use the inner product of
$g$ on covectors.
\begin{lemma}\label{lem:energyone}
The map $f\mapsto u_f$ is continuous from $X_p(\bd)$ into $W^{1,p}(M)$. The
reduced energy $\mathsf E_{\sigma,g}$ is continuously Fr\'echet differentiable
on $X_p(\bd)$ and
\begin{equation}\label{eq:DE}
 D\mathsf E_{\sigma,g}(f)[k]=\pair{\Lambda_{p,\sigma,g}(f)}k .
\end{equation}
The assertion includes solutions with critical points.
\end{lemma}
\begin{proof}
Let $f_\ell\to f$ in $X_p$ and put $u_\ell=u_{f_\ell}$. The a priori bounds give
weak compactness. Each weak accumulation point $v$ has trace $f$ by continuity
of the trace. With $E$ the fixed trace lifting, the competitor $u_f+E(f_\ell-f)$
gives
\[
 \mathsf E_{\sigma,g}(f)\leq E_{p,\sigma,g}(v)
 \leq\liminf_\ell E_{p,\sigma,g}(u_\ell)
 \leq\limsup_\ell E_{p,\sigma,g}(u_\ell)\leq\mathsf E_{\sigma,g}(f)
\]
along the weakly convergent subsequence. Uniqueness gives $v=u_f$. We have both
weak convergence of the gradients and convergence of their norms in
$L^p(T^*M,\sigma\,dV_g)$. Uniform convexity gives strong convergence in this
space. Applying Poincar\'e's inequality to $u_\ell-u_f-E(f_\ell-f)$ proves
convergence in $W^{1,p}(M)$. Every subsequence admits a further subsequence with
this property, which proves the assertion for the whole sequence.

For covectors $a,b$ one has
\[
 |J_g(a)-J_g(b)|_g\leq C_p
 \begin{cases}
 (|a|_g+|b|_g)^{p-2}|a-b|_g,&p\geq2,\\
 |a-b|_g^{p-1},&1<p<2 .
 \end{cases}
\]
In the first range integrate the derivative on the segment. In the second range
set $R=\max(|a|_g,|b|_g)$. If $|a-b|_g\geq R/2$, use $2R^{p-1}$ as an upper
bound. Otherwise the segment stays at distance at least $R/2$ from zero, and
$C_p R^{p-2}|a-b|_g\leq C_p|a-b|_g^{p-1}$. The case $R=0$ is immediate.
H\"older's inequality now gives convergence of $J_g(du_\ell)$ in $L^{p'}$. In
the first range the exponents for the product satisfy $1/p'=(p-2)/p+1/p$. In the
second range $(p-1)p'=p$. Testing against $Ek$ proves continuity of the measured
map in $X_p^*$.

Apply the tangent inequality of the convex energy first at $u_f$ and then at
$u_{f+k}$. The difference of the two solutions is a lift of $k$. Consequently
\[
 \pair{\Lambda_{p,\sigma,g}(f)}k
 \leq\mathsf E_{\sigma,g}(f+k)-\mathsf E_{\sigma,g}(f)
 \leq\pair{\Lambda_{p,\sigma,g}(f+k)}k .
\]
Subtract the left side. The remainder is bounded by
$\|\Lambda_{p,\sigma,g}(f+k)-\Lambda_{p,\sigma,g}(f)\|_{X_p^*}\|k\|_{X_p}$,
which is $o(\|k\|_{X_p})$. This proves \eqref{eq:DE}.
\end{proof}

\begin{remark}
For any nonconstant smooth $f$, the work $P(f)=\langle\Lambda(f),f\rangle$ is
positive by connectedness and the energy identity. If the exponent is an unknown
constant, the same medium tested at $f$ and $\lambda f$, with $\lambda>1$, gives
\[
 p=\frac{\log(P(\lambda f)/P(f))}{\log\lambda}.
\]
After $p$ is identified, other multiples give the same information. This
observation does not apply to a variable exponent or to a sum of two different
powers.
\end{remark}

\subsection{Local coefficients and regularity}
Let $G=(g_{ij})$ in an oriented coordinate chart and use the column vector
$\partial u=(\partial_1u,\partial_2u)^T$. Put
\begin{equation}\label{eq:localA}
 A=(\sigma\sqrt{\det G})^{2/p}G^{-1}.
\end{equation}
Then $(\partial u^TA\partial u)^{p/2}=\sigma\sqrt{\det G}\,|du|_g^p$. Thus the
weighted equation in this chart is
\begin{equation}\label{eq:local}
 \partial_i\big[(\partial u^TA\partial u)^{(p-2)/2}(A\partial u)^i\big]=0 .
\end{equation}
We use the summation convention for repeated coordinate indices. In the
unweighted case $A=(\det G)^{1/p}G^{-1}$. Taking determinants gives $\det
A=(\det G)^{(2-p)/p}$. For $p\neq2$ the inverse relation is therefore
\[
 G=(\det A)^{1/(2-p)}A^{-1}.
\]
These identities concern matrices in a fixed chart. The invariant reconstruction
from the \emph{linearized} coefficient will be derived in
Section~\ref{sec:recovery}.

\begin{proposition}\label{prop:reg}
For smooth $g,\sigma,f$, with $\sigma>0$, the solution belongs to
$C^{1,\beta}(M)$ for some $\beta>0$. It is smooth wherever $du\neq0$, up to the
boundary on noncritical boundary patches.
\end{proposition}
\begin{proof}
Write $P(q,\xi)=(\xi^TA(q)\xi)^{(p-2)/2}A(q)\xi$ and $b=\xi^TA\xi$. For $\xi\neq0$,
\[
 D_\xi P(q,\xi)[\eta]\cdot\eta
 =b^{(p-2)/2}\left(\eta^TA\eta+
 (p-2)\frac{(\eta^TA\xi)^2}{b}\right).
\]
Cauchy--Schwarz for $A$ bounds the bracket below and above by
$\min(1,p-1)\eta^TA\eta$ and $\max(1,p-1)\eta^TA\eta$. The smooth positive
matrices on compact subcharts therefore satisfy
\begin{align*}
 c|\xi|^{p-2}|\eta|^2
 &\leq D_\xi P(q,\xi)[\eta]\cdot\eta\leq C|\xi|^{p-2}|\eta|^2,\\
 |P(q,\xi)|+|D_qP(q,\xi)|&\leq C|\xi|^{p-1}.
\end{align*}
Each derivative of $b$ of first order in $q$ is bounded by $C|\xi|^2$, which
proves the last estimate. In particular $P$ extends continuously across $\xi=0$.
The same calculation applies in a chart flattening the boundary, since
\eqref{eq:localA} already includes the change of volume. Testing the equation
with $(u-\max_{\bd}f)^+$ and $(\min_{\bd}f-u)^+$ gives
\[
 \min_{\bd} f\leq u\leq\max_{\bd} f .
\]
For clarity, in the structural conditions for the gradient estimates the
growth function can be taken to be $G_*(s)=s^{p-1}$ for $s>0$. The ratio
$sG_*'(s)/G_*(s)$ equals $p-1>0$. Symmetry and the upper quadratic
bound give $\|D_\xi P\|\leq C G_*(|\xi|)/|\xi|$. On a convex subchart the
spatial bound also gives
\[
 |P(q,\xi)-P(q',\xi)|\leq C|q-q'|G_*(|\xi|).
\]
There is no dependence on $u$ and there is no source term. At a flat
boundary face the trace has a smooth extension constant in the transverse
variable. The local interior estimate of Tolksdorf~\cite{To} and the
Dirichlet boundary estimate of Lieberman~\cite[Theorem~1]{Li} therefore
apply, including the singular range $1<p<2$. Taking the smallest of the
exponents on a finite cover gives $u\in C^{1,\beta}(M)$, with $0<\beta<1$.

We give the additional regularity argument on a patch where $du$ does not
vanish. In a small coordinate ball or flattened half-ball the gradients lie in a
closed ball disjoint from the origin. This ball can be chosen convex. Thus
$D_\xi P$ is uniformly elliptic on all the line segments used below.

In the interior let $e$ be either coordinate direction. At the boundary take $e$
tangential to the flat face and set
\[
 v_h(q)=\frac{u(q+he)-u(q)}h .
\]
Subtract the original equation from the translated equation on a smaller
patch and divide by $h$. This gives
\[
 \partial_i\big(B_h^{ij}\partial_j v_h+F_h^i\big)=0,
\]
where, writing $a(q)=\partial u(q)$,
\begin{align*}
 B_h(q)&=\int_0^1 D_\xi P\big(q+he,(1-t)a(q)+ta(q+he)\big)\,dt,\\
 F_h(q)&=\int_0^1 \partial_e^q P(q+the,a(q))\,dt .
\end{align*}
The superscript $q$ indicates differentiation with the covector fixed. On a
smaller patch $B_h$ and $F_h$ have bounded $C^{0,\beta}$ norms uniformly in $h$,
and $v_h$ is bounded in $C^0$. On the flat face its boundary value is a
difference quotient of the smooth trace. If $F$ is a smooth extension of
the trace, its tangential quotient $F^{[h]}$ is uniformly bounded in
$C^{1,\beta}$. Subtracting it from $v_h$ gives zero boundary data on the
flat face and replaces $F_h$ in the flux by $F_h+B_h\partial F^{[h]}$.
For each fixed $h\ne0$ the quotient belongs to $H^1$ on the smaller patch,
since $u$ is $C^1$ there. The local divergence form estimate
of~\cite[Corollary~8.36]{GT}, with the boundary portion empty in the
interior case, gives a uniform $C^{1,\beta}$ bound on a still smaller patch.
The quotients tend uniformly to $\partial_e u$. Compactness in
$C^{1,\beta'}$ for $0<\beta'<\beta$ therefore gives the second derivatives
involving $e$. In particular $\partial_1u$ is $C^{1,\beta'}$
when $e$ is tangential. The identity
$\partial_1(\partial_2u)=\partial_2(\partial_1u)$ in distributions then
identifies the tangential derivative of $\partial_2u$ with a continuous
function up to the flat face.

In boundary coordinates $(q^1,q^2)$ with $q^2$ inward, the equation now gives
\[
 \partial_2 P_2(q,\partial u)=-\partial_1 P_1(q,\partial u)
\]
in distributions, with a H\"older continuous right hand side. The tangential
derivative of $P_2(q,\partial u)$ is also H\"older continuous. Hence this flux
component is $C^{1,\beta'}$ up to the flat face, by integration along coordinate
lines. More explicitly, the continuous distributional derivatives give the
classical first derivatives in the open half-ball. Integrate the normal
derivative from $t_0>0$ to $t>t_0$ at fixed $q^1$ and let $t_0\downarrow0$.
Continuity identifies the initial value with the boundary flux. The same
limit in tangential line integrals identifies the derivative of its trace.
Both extended derivatives retain their H\"older bounds. Since $\partial_{\xi_2}P_2$ has a strictly positive lower bound, the
implicit function theorem expresses $\partial_2u$ smoothly in terms of $q$,
$\partial_1u$ and $P_2(q,\partial u)$. This gives the missing second derivative.
We may now use the classical equation
\[
 (D_{\xi_j}P_i)(q,\partial u)\,\partial_i\partial_j u
   =-(\partial_{q_i}P_i)(q,\partial u)
\]
and bootstrap by the interior and boundary Schauder
estimates~\cite[Chapter~6]{GT}. This proves smoothness wherever $du\neq0$.
\end{proof}

\subsection{The boundary current in a fixed metric}
Put $\rho_g=dV_g/dV_r$ and $V_{g,u}=\rho_g |du|_g^{p-2}\nabla_g u$ for the
unweighted problem. This continuous vector field has $\Div_r V_{g,u}=0$ in the
sense of distributions. Write $\nu_r$ for the exterior unit normal and
$\nu_r^\flat=r(\nu_r,\cdot)$. Define
\begin{equation}\label{eq:current}
 \JJ_{p,g}^r(f)=r(V_{g,u_f},\nu_r)
  =\rho_g |du_f|_g^{p-2}g^{-1}(du_f,\nu_r^\flat).
\end{equation}
At a critical point the right side is interpreted by continuity.
\begin{lemma}\label{lem:current}
For a continuous vector field $V$ on $M$ with $\Div_r V=0$ in $\inter$ and for
$\psi\in C^\infty(M)$,
\[
 \int_M d\psi(V)\,dV_r=\int_{\bd}\psi\,r(V,\nu_r)\,dS_r.
\]
In particular for smooth $f,h$,
\begin{equation}\label{eq:current2}
 \pair{\Lambda_{p,g}(f)}h=\int_{\bd}h\JJ_{p,g}^r(f)\,dS_r .
\end{equation}
\end{lemma}
\begin{proof}
Use inward distance $t$ in a thin $r$-collar. Choose a smooth nondecreasing
cutoff $\chi$ vanishing near $0$ and equal to $1$ on $[1,\infty)$. Extend
$\chi_\eps=\chi(t/\eps)$ by one outside the collar. Testing by $\chi_\eps\psi$
gives
\[
 0=\int_M\chi_\eps d\psi(V)\,dV_r+
   \int_M\psi\,d\chi_\eps(V)\,dV_r .
\]
The first integral converges by domination. Write $dV_r=a(q,t)dS_r(q)\,dt$ with
$a(q,0)=1$. Substitution of $t=\eps s$ changes the second integral into
\[
 \int_{\bd}\int_0^1\psi(q,\eps s)\chi'(s)
   dt(V(q,\eps s))a(q,\eps s)\,ds\,dS_r(q).
\]
Uniform continuity, $\int_0^1\chi'=1$ and $dt=-\nu_r^\flat$ at the boundary give
the negative of the claimed boundary integral. Taking $V=V_{g,u_f}$ proves
\eqref{eq:current2}.
\end{proof}
Equality of the weak maps implies equality of the two continuous current
functions in this fixed reference metric for every common smooth datum. The
density $\JJ^r_{p,g}\,dS_r$ is independent of $r$ by \eqref{eq:current2}.
For the weighted problem take $V=\sigma V_{g,u_f}$, where $u_f$ now solves the
weighted equation. This field is continuous even at critical points, since its
norm is bounded by a constant times $|du_f|_g^{p-1}$. It has zero distributional
divergence with respect to $r$. For any positive boundary density $ds$ the
function in \eqref{eq:winddef} is therefore
\[
 j_f=\frac{dS_r}{ds}\, r(\sigma V_{g,u_f},\nu_r).
\]
This is an equality of continuous representatives. Indeed the weak map specifies
the integrals against every smooth boundary function, and a nonzero continuous
difference has a strict sign on some open arc.

\subsection{Diffeomorphism covariance}
Let $\Phi:M\to\widetilde M$ be an orientation-preserving diffeomorphism of
compact bordered surfaces. Put $\widetilde g=(\Phi^{-1})^*g$, $\widetilde
u=u\circ\Phi^{-1}$ and $\phi=\Phi|_{\bd}$. Then $\Phi^*d\widetilde u=du$,
$\Phi^*dV_{\widetilde g}=dV_g$ and $|d\widetilde u|_{\widetilde
g}\circ\Phi=|du|_g$. These identities hold first for smooth $u$, then almost
everywhere for $W^{1,p}$ functions by approximation in finitely many charts. The
trace also commutes with this change of variables by continuity. We obtain
\begin{equation}\label{eq:cov}
 E_{p,\widetilde g}(\widetilde u)=E_{p,g}(u),\qquad
 \pair{\Lambda_{p,\widetilde g}(f\circ\phi^{-1})}{h\circ\phi^{-1}}
     =\pair{\Lambda_{p,g}(f)}h .
\end{equation}
Indeed composition with $\Phi^{-1}$ is a bijection between the two admissible
classes, so it identifies their minimizers. In the second identity we use
$w_h\circ\Phi^{-1}$ as a lift of $h\circ\phi^{-1}$. In the weighted case the new
weight is $\sigma\circ\Phi^{-1}$. Taking $\widetilde M=M$ and $\phi=\Id$ proves
\eqref{eq:gauge}.

\section{Transfer of noncriticality on a surface}\label{sec:transfer}
Let $u_1$ and $u_2$ correspond to the same Dirichlet value for two metrics. The
boundary currents need not determine either of their normal derivatives in a
fixed reference metric. We shall only need the signs of these derivatives at the
points where the tangential derivative vanishes.

\subsection{The index of an interior critical point}

For a positive locally Lipschitz scalar weight in the plane, Guo and
Kar~\cite{GK} proved strong unique continuation for the weighted
$p$-Laplace equation. Here we need more information about a critical
point. To exclude cancellation in the boundary degree, we must determine
the sign of the index of each zero of the gradient. We obtain this sign
from the planar representation of Alessandrini and Sigalotti~\cite{AS}.

For an isolated zero $q$ of a continuous vector field $X$ in an oriented
coordinate disk, let $\ind_q X$ denote the degree of its direction on a small
positively oriented circle about $q$, computed in an oriented frame which
extends across the disk.

\begin{lemma}\label{lem:index}
Every interior critical point of a nonconstant solution of \eqref{eq:dir} is
isolated and has strictly negative index for the field $\nabla_r u$. The same
conclusion holds with a smooth positive weight.
\end{lemma}
\begin{proof}
In a positively oriented chart the weighted equation is \eqref{eq:local}.
Choose concentric disks $B'\Subset B\Subset B^+$ inside the chart. Let $\chi$
be a smooth cutoff supported in $B^+$, equal to one near $\overline B$, with
$0\leq\chi\leq1$. Extend $\chi A+(1-\chi)I$ by $I$ to the plane. This matrix
satisfies the global Lipschitz and ellipticity bounds
of~\cite[(3.1)--(3.2)]{AS} and the equation on $B$ is unchanged. The local
representation of Alessandrini and Sigalotti~\cite[Proposition~3.3 and
Remark~3.4]{AS} gives
\[
 u_z=\tfrac12(\partial_1u-i\partial_2u)=e^\eta H
\]
on $B'$, where $\eta$ is continuous and $H$ is quasiregular. Vanishing of $u_z$
on an open subdisk forces $H$ to vanish on its connected representation disk by
the identity principle. A chain of overlapping disks would propagate constancy
through the connected interior. Thus, for a globally nonconstant solution, any
$H$ with a zero is nonconstant. Its zeros are isolated with positive
multiplicity by~\cite[Proposition~3.3 and Remark~3.4]{AS}.

The positive geometric index in~\cite[p.~253]{AS} is the negative of the
winding of the real gradient. Our $\ind$ is the winding of the vector field
itself. We check this sign directly.

The factor $e^\eta$ has zero winding around a small circle since it has a
continuous logarithm there. The vector $(\partial_1u,\partial_2u)$ corresponds
to $2\overline{u_z}$, so its degree is the negative of the multiplicity. If $R$
is the matrix of $r$, the components of $\nabla_r u$ are $R^{-1}\partial u$. The
matrices $(1-t)I+tR^{-1}$ are positive for $0\leq t\leq1$ and give a homotopy
through nonzero vectors on the circle. An oriented change of frame over a disk
preserves the degree, since its restriction to the circle is homotopic to a
constant matrix in $\mathrm{GL}^+(2,\R)$. The asserted sign follows.
\end{proof}

\subsection{The boundary homotopy}
\begin{proposition}\label{prop:transfer}
Let $u_j$ solve \eqref{eq:dir} for $g_j$ with the same smooth trace $f$. Assume
$\Lambda_{p,g_1}(f)=\Lambda_{p,g_2}(f)$ and $du_1$ never vanishes on $M$. Then
$du_2$ never vanishes on $M$.
\end{proposition}
\begin{proof}
Set $X_j=\nabla_r u_j$. Let $\tau_r$ be the positive unit tangent to $\bd$ for
$r$. On every component we have
\[
 X_j=(\partial_{\tau_r}f)\tau_r+a_j\nu_r,\qquad a_j=du_j(\nu_r).
\]
At a point where $\partial_{\tau_r}f\neq0$, every convex combination of these
two fields has the same nonzero tangential part. At a point where
$\partial_{\tau_r}f=0$, write $du_j=a_j\nu_r^\flat$. Equation \eqref{eq:current}
gives
\begin{equation}\label{eq:sign}
 \JJ^r_{p,g_j}(f)=\rho_{g_j}\big[g_j^{-1}(\nu_r^\flat,\nu_r^\flat)\big]^{p/2}
                    |a_j|^{p-2}a_j .
\end{equation}
The factor $|a_j|^{p-2}a_j$ is understood to be zero at $a_j=0$. All factors
preceding it are positive. As $a_1\neq0$, Lemma~\ref{lem:current} and the
equality of the measured currents imply $a_2\neq0$ and $a_1a_2>0$. It follows in
both cases that
\[
 X(t)=(\partial_{\tau_r}f)\tau_r+((1-t)a_1+ta_2)\nu_r,
 \qquad 0\leq t\leq1,
\]
joins $X_1$ to $X_2$ through nonvanishing fields along $\bd$.

The first solution gives a global oriented $r$-orthonormal frame
\[
 E_1=\frac{X_1}{|X_1|_r},\qquad E_2=J_r E_1 ,
\]
where $J_r$ is positive rotation by $\pi/2$. In this frame the direction of
$X_1$ is the constant $(1,0)$. Hence on every original boundary component the
direction of $X_2$ has degree zero. The trace $f$ cannot be a single constant on the entire boundary, since its
first solution would then be constant by uniqueness. Thus $u_2$ is
nonconstant, even if $f$ is constant on individual components. By Lemma~\ref{lem:index} its
critical points are isolated, and by continuity and compactness a whole boundary
collar is free of them. There are consequently only finitely many such points,
say $q_1,\ldots,q_N$.

Remove disjoint open coordinate disks about them with nonvanishing field on
their boundary circles. On the remaining compact surface the direction of $X_2$
in the frame $(E_1,E_2)$ defines a continuous map to $S^1$. The oriented sum of
its boundary cycles is zero in first homology because it bounds the fundamental
chain of this surface. Applying the induced homomorphism into $H_1(S^1;\Z)=\Z$
gives zero for the sum of the boundary degrees. The new inner circles have
orientation opposite to that used for the local index. We have proved
\[
 0=\sum_{j=1}^N\ind_{q_j}(\nabla_r u_2).
\]
Each summand is strictly negative. Therefore $N=0$. Compactness now gives the
required strictly positive minimum.
\end{proof}
The proof uses the current at a single trace on all boundary components. It also
explains why one cannot first choose unrelated noncritical traces for the two
metrics and then compare the linearized maps.

\section{Linearization at a noncritical background}\label{sec:lin}
The choice of background distinguishes this argument from small-data
expansions for fluxes with an elliptic linear part. For example,
C\^arstea, Nakamura and Vashisth~\cite{CNV} recovered the coefficients
of the linear and quadratic terms in a flux expanded at zero.
C\^arstea and Feizmohammadi~\cite{CFan} treated anisotropic nonlinear
terms analytic in the gradient with the Laplacian as linear part.
For isotropic quasilinear conductivities, C\^arstea, Feizmohammadi,
Kian, Krupchyk and Uhlmann~\cite{CFKKU} used higher order linearizations
to recover successive derivatives of the conductivity. For the pure
$p$-power law with $p\ne2$, uniform ellipticity of the first variation
comes instead from a positive lower bound on the background gradient,
as in the planar argument of C\^arstea and Feizmohammadi~\cite{CF}.

Fix $f_0\in C^\infty(\bd)$ for which the solution $u$ has $s=|du|_g>0$ on $M$.
We shall differentiate with respect to the Dirichlet value in a H\"older space.
This choice ensures that the differential stays away from zero under small
perturbations of $f_0$. We then extend the resulting linear boundary map to the
energy trace space.

\subsection{The conductivity density}
A symmetric conductivity density $C$ is a section of
$\Sym^2(TM)\otimes|\Lambda^2T^*M|$ acting on covectors. In oriented coordinates
write $C(\xi,\eta)=\xi^TC_x\eta\,|dx^1dx^2|$. If $y=y(x)$ has derivative $P$ and
$J=\det P>0$, the equalities $\xi_x=P^T\xi_y$ and $|dx^1 dx^2|=J^{-1}|dy^1dy^2|$
give
\begin{equation}\label{eq:push}
 C_y=J^{-1}P C_xP^T.
\end{equation}
Differentiating the flux density at $du$ gives
\begin{equation}\label{eq:C}
 C_{g,u}(\xi,\eta)=s^{p-2}
 \left(g^{-1}(\xi,\eta)+(p-2)
  \frac{g^{-1}(du,\xi)g^{-1}(du,\eta)}{s^2}\right)dV_g .
\end{equation}
Indeed $D_\xi|\xi|_g^{p-2}[\zeta]=(p-2)|\xi|_g^{p-4}g^{-1}(\xi,\zeta)$ at
$\xi\neq0$. In a $g$-orthonormal coframe with first element $du/s$, the two
eigenvalues after removing the factor $s^{p-2}dV_g$ are $p-1$ and $1$. Thus
\begin{equation}\label{eq:ellC}
 a_p s^{p-2}|\xi|_g^2dV_g\leq C_{g,u}(\xi,\xi)\leq
 b_p s^{p-2}|\xi|_g^2dV_g,
\end{equation}
where $a_p=\min(1,p-1)$ and $b_p=\max(1,p-1)$. The upper and lower bounds for
$s$ give uniform ellipticity, also when $p<2$.

For a positive smooth conductivity density $C$ let $v_h$ solve
\begin{equation}\label{eq:lin}
 \Tr v_h=h,\qquad
 \int_M C(dv_h,d\psi)=0\quad(\psi\in H_0^1(M)).
\end{equation}
The bilinear form is bounded and coercive on $H^1_0$ by Poincar\'e's inequality.
Subtracting a bounded $H^1$ lifting of $h\in H^{1/2}(\bd)$ and applying the
Lax--Milgram theorem gives a unique $v_h$ with $\|v_h\|_{H^1}\leq
C_0\|h\|_{H^{1/2}}$. Its linear Dirichlet-to-Neumann map is determined by
\begin{equation}\label{eq:linDN}
 \pair{\Lambda_C^{\lin} h}k=\int_M C(dv_h,dw_k)
             =\int_M C(dv_h,dv_k),\qquad \Tr w_k=k .
\end{equation}
The second equality follows by using $w_k-v_k$ as a test. It also gives
symmetry, and the estimate for $v_h$ gives boundedness from $H^{1/2}$ to
$H^{-1/2}$.

\subsection{Smooth dependence of the Dirichlet solution}
Fix $0<\alpha<1$ and set
\[
 B=C^{2,\alpha}(\bd),\quad
 X_0=\{z\in C^{2,\alpha}(M):\Tr z=0\},\quad Y=C^{0,\alpha}(M).
\]
A bounded linear lifting $E:B\to C^{2,\alpha}(M)$ is obtained by extending
constantly in the normal variable of a collar and multiplying by a fixed cutoff.
Use the divergence of $r$ to define
\begin{equation}\label{eq:N}
 \NN_{p,\sigma,g}(w)=
 \Div_r\big(\rho_g\sigma |dw|_g^{p-2}\nabla_g w\big).
\end{equation}
This equals $\rho_g\Div_g(\sigma |dw|_g^{p-2}\nabla_g w)$, as follows either in
coordinates or by testing against $dV_r$. We take $\sigma=1$ until
Section~\ref{sec:frame}.

\begin{proposition}\label{prop:ift}
There is a neighborhood $\mathcal V$ of zero in $B$ and a smooth map $S:\mathcal
V\to C^{2,\alpha}(M)$ with $S(0)=u$ such that $S(h)$ is the variational solution
with trace $f_0+h$. All these solutions are noncritical. For each $h\in B$,
$DS(0)[h]=v_h$ for $C=C_{g,u}$ in \eqref{eq:lin}.
\end{proposition}
\begin{proof}
Let $m=\inf_M |du|_r>0$. Choose a $C^{2,\alpha}$ neighborhood of $u$ with
$|dw|_r\geq m/2$ and a uniform upper bound. On this set the coefficients of the
flux are smooth functions of the first derivatives of $w$ in a compact subset of
the complement of the zero section. The H\"older product estimate and Taylor's
formula with integral remainder give smooth composition into $C^{1,\alpha}$, and
one divergence maps to $Y$. Consequently
\[
 \mathcal G(h,z)=\NN_{p,1,g}(u+Eh+z),\qquad (h,z)\in B\times X_0
\]
is smooth near $(0,0)$ and vanishes there. Its derivative in $z$ at the origin is
\begin{equation}\label{eq:Linop}
 Lz=\Div_r\left(\rho_g s^{p-2}
       \left[\nabla_g z+(p-2)
          \frac{\langle du,dz\rangle_g}{s^2}\nabla_g u\right]\right).
\end{equation}
For $\psi$ of zero trace, integration by parts gives
\[
 \int_M \psi Lz\,dV_r=-\int_M C_{g,u}(dz,d\psi).
\]
In particular the zero-trace kernel is trivial by \eqref{eq:ellC}. We verify
that $L:X_0\to Y$ is onto and has a bounded inverse. Global Schauder estimates
in a finite atlas~\cite[Chapter~6]{GT} give
\[
 \|z\|_{C^{2,\alpha}}
 \leq C\big(\|Lz\|_{C^{0,\alpha}}+\|z\|_{C^0}\big),\qquad z\in X_0 .
\]
If the last term could not be removed, there would exist $z_j\in X_0$ with
$\|z_j\|_{C^{2,\alpha}}=1$ and $Lz_j\to0$ in $Y$. A subsequence converges in
$C^2$ to a zero-trace null solution, hence to zero. This contradicts the
estimate.

Given $F\in Y$, choose smooth $F_j$ converging to $F$ uniformly with
$\sup_j\|F_j\|_{C^{0,\alpha}}\leq C\|F\|_{C^{0,\alpha}}$. Local extension across
a flat boundary by reflection, convolution and a finite partition of unity give
this approximation. Coercivity and the Lax--Milgram theorem give $z_j\in
H^1_0(M)$ with
\[
 \int_M C_{g,u}(dz_j,d\psi)=-\int_M F_j\psi\,dV_r .
\]
For smooth $F_j$ the linear interior and boundary regularity
theorems~\cite[Chapter~8]{GT} give smoothness of $z_j$ up to $\bd$. The estimate
just proved bounds $z_j$ uniformly in $C^{2,\alpha}$. A subsequence converges in
$C^2$ to a solution of $Lz=F$ with zero trace. Passing to the limit in the
H\"older inequalities for the second derivatives gives $z\in X_0$ with the
claimed bound. In particular we have avoided assuming density of smooth
functions in the $C^{0,\alpha}$ norm.

The implicit function theorem gives $z=z(h)$ with $z(0)=0$ and $\mathcal
G(h,z(h))=0$. Set $S(h)=u+Eh+z(h)$. After shrinking the neighborhood we have
$|dS(h)|_r\geq m/2$ throughout $M$. The resulting solution agrees with the
variational solution by Proposition~\ref{prop:forward}. Differentiation of the
equation and trace gives $L(DS(0)[h])=0$ with boundary value $h$, which proves
the last assertion by \eqref{eq:lin}.
\end{proof}

\subsection{Derivative of the measured map}
\begin{proposition}\label{prop:derivative}
Near $f_0$ the restriction of the nonlinear map to $B$, paired against $B$, is
smooth as a map to $B^*$. For $h,k\in B$ one has
\begin{equation}\label{eq:derivative}
 \pair{D\Lambda_{p,g}(f_0)[h]}k
  =\int_M C_{g,u}(dv_h,d(Ek))
  =\pair{\Lambda^{\lin}_{C_{g,u}}h}k .
\end{equation}
\end{proposition}
\begin{proof}
With the fixed lifting $Ek$ the boundary pairing at $f_0+h$ is
\[
 \int_M |dS(h)|_g^{p-2}g^{-1}(dS(h),d(Ek))\,dV_g .
\]
The flux is smooth in $h$ by Proposition~\ref{prop:ift}. Pairing with $d(Ek)$
and integrating is bounded uniformly for $\|k\|_B\leq1$, so the differentiation
is in the dual norm. Differentiating at zero gives the two terms of
\eqref{eq:C}, since $DS(0)[h]=v_h$. Equation \eqref{eq:linDN} finishes the
proof.
\end{proof}
The proof only requires differentiability in the indicated H\"older
neighborhood. When two maps agree there, \eqref{eq:derivative} gives equality of
the linearized forms on smooth data and hence on $H^{1/2}(\bd)$ by density.
More precisely, for $h,k\in H^{1/2}$ choose smooth $h_m,k_m$ converging in
that norm. The error in replacing the pair $(h,k)$ by $(h_m,k_m)$ for
either linearized form is at most
\[
 C\big(\|h-h_m\|_{H^{1/2}}\|k\|_{H^{1/2}}
       +\|h_m\|_{H^{1/2}}\|k-k_m\|_{H^{1/2}}\big)
\]
by \eqref{eq:linDN}. Only the bounded bilinear forms are extended here.
The nonlinear solution map is differentiated on $B$. We
shall also use the homogeneity identity
\begin{equation}\label{eq:homog}
 C_{g,u}(du,d\psi)=(p-1)|du|_g^{p-2}g^{-1}(du,d\psi)\,dV_g .
\end{equation}
It follows by setting $\xi=du$ in \eqref{eq:C}. The weak equation for $u$ then
gives $\int_M C_{g,u}(du,d\psi)=0$ first for $\psi\in C_c^\infty(\inter)$ and
then for all $\psi\in H_0^1(M)$ by density and boundedness of $C_{g,u}$. This
justifies the change of test space also when $p>2$. Thus $u$ solves
\eqref{eq:lin} with trace $f_0$, and
\[
 \Lambda_{C_{g,u}}^{\lin} f_0=(p-1)\Lambda_{p,g}(f_0)
\]
as functionals on smooth traces.

\section{Recovery of the metric}\label{sec:recovery}
The theorem of Henkin and Santacesaria~\cite[Corollary~1.2]{HS}
identifies the linearized conductivity density up to a boundary-fixing
change of coordinates. We first show how, once this choice of coordinates has been made,
one recovers the metric without choosing a volume form.

\subsection{A pointwise reconstruction formula}
In dimension two \eqref{eq:push} gives
$\det C_y=J^{-2}(\det P)^2\det C_x=\det C_x$. Consequently the determinant of
the coordinate density matrix is an intrinsic scalar. A second invariant is the
tensor $C(v,v)C^{-1}$, where $v$ is a covector. In this expression $C^{-1}$ is a
covariant tensor with values in the inverse density bundle. Its density factor
cancels against $C(v,v)$.

\begin{lemma}\label{lem:algebra}
Fix $1<p<\infty$, $p\neq2$. Let $v\neq0$ and suppose $C$ is given by
\eqref{eq:C} with $du=v$ and $s=|v|_g$. Then
\begin{align}
 \det C&=(p-1)s^{2p-4},\qquad
 s^2=\left(\frac{\det C}{p-1}\right)^{1/(p-2)},\label{eq:det}\\
 \RR_p(C,v)&:=\frac{C(v,v)C^{-1}+(p-2)v\otimes v}{(p-1)s^2}=g .
 \label{eq:reconstruct}
\end{align}
The expression on the left commutes with pullback under an
orientation-preserving diffeomorphism.
\end{lemma}
\begin{proof}
In an oriented chart let $G$ be the metric matrix, still writing $v$ for the
column of covector components. Put $e=G^{-1/2}v/s$. Then $e^Te=1$, and the
coordinate density matrix is
\[
 C=\sqrt{\det G}\,s^{p-2}G^{-1/2}
       \big[I+(p-2)ee^T\big]G^{-1/2}.
\]
The middle factor has eigenvalues $p-1,1$. Taking determinants cancels $\det G$
against $(\det G)^{-1}$. This gives \eqref{eq:det}. Since $(ee^T)^2=ee^T$,
direct multiplication shows
\[
 [I+(p-2)ee^T]^{-1}=I-\frac{p-2}{p-1}ee^T .
\]
Substitution leads to
\[
 C^{-1}=\frac{s^{2-p}}{\sqrt{\det G}}\left[
   G-\frac{p-2}{p-1}\frac{vv^T}{s^2}\right],
 \qquad v^TCv=(p-1)\sqrt{\det G}\,s^p .
\]
Multiplying these two expressions gives
$(v^TCv)C^{-1}=(p-1)s^2 G-(p-2)vv^T$ and proves \eqref{eq:reconstruct}. For
$p<2$ positivity of the numerator is also seen directly from
$v(Z)^2\leq C(v,v)C^{-1}(Z,Z)$, which bounds its value below by
$(p-1)C(v,v)C^{-1}(Z,Z)$.

For the last assertion, the determinant is invariant as proved above. Under
\eqref{eq:push} the new covector is $P^{-T}v$. Its contraction with the
transformed density is $J^{-1}v^TCv$ and the new inverse density matrix is
$JP^{-T}C^{-1}P^{-1}$. Their product transforms by covariant congruence, as does
$v\otimes v$. Thus
\begin{equation}\label{eq:natural}
 \RR_p(\Phi^*C,\Phi^*v)=\Phi^*\RR_p(C,v).
\end{equation}
\end{proof}

\subsection{Identification of the two background solutions}
\begin{proof}[Proof of Proposition~\ref{prop:conditional}]
Choose the trace $f_0$ in the hypothesis and write $u_j$ for the two solutions.
The current equality at $f_0$ and Proposition~\ref{prop:transfer} give
$du_2\neq0$ on $M$. Both solutions are smooth by Proposition~\ref{prop:reg}. Set
$C_j=C_{g_j,u_j}$. Differentiating at $f_0$ and using
Proposition~\ref{prop:derivative} gives
\begin{equation}\label{eq:lindata}
 \Lambda^{\lin}_{C_1}=\Lambda^{\lin}_{C_2}:
 H^{1/2}(\bd)\longrightarrow H^{-1/2}(\bd).
\end{equation}
Theorem~\ref{th:HS} in Appendix~\ref{app:hs} supplies a smooth
orientation-preserving diffeomorphism $\Phi$ with $\Phi|_{\bd}=\Id$ such that
\begin{equation}\label{eq:correspond}
 \Phi^*C_2=C_1 .
\end{equation}
We must identify the two covectors in \eqref{eq:reconstruct} under the very same
diffeomorphism.

By \eqref{eq:homog}, $u_j$ solves the linear equation for $C_j$. Let $\wt
u=u_1\circ\Phi^{-1}$. For $\psi\in H^1_0(M)$ the change of variables in
\eqref{eq:correspond} gives
\[
 \int_M C_2(d\wt u,d\psi)
    =\int_M C_1(du_1,d(\psi\circ\Phi))=0 .
\]
Also $\Tr\wt u=f_0=\Tr u_2$. Uniqueness for \eqref{eq:lin} implies
\begin{equation}\label{eq:correspondu}
 u_2=u_1\circ\Phi^{-1},\qquad \Phi^*du_2=du_1 .
\end{equation}
We can now apply the reconstruction formula to the two pairs in the same
coordinates. By \eqref{eq:reconstruct}, \eqref{eq:natural},
\eqref{eq:correspond} and \eqref{eq:correspondu},
\[
 g_1=\RR_p(C_1,du_1)
     =\RR_p(\Phi^*C_2,\Phi^*du_2)=\Phi^*g_2 .
\]
This proves the proposition.
\end{proof}

\section{An exact coframe and a global transport equation}\label{sec:frame}
It remains to construct the solution required in
Proposition~\ref{prop:conditional}. There are two separate global questions. The
exponential and the periodic factor of a Wolff solution need single-valued
arguments. The slowly varying amplitude and phase must also solve a first order
system on the whole surface. We address both questions in this section.

\subsection{Construction of the coframe}
\begin{lemma}\label{lem:frame}
There are an open Riemann surface $S$ containing $M$ in its interior, a
neighborhood $U$ of $M$ in $S$, and smooth real functions $x,y,\lambda$ on $U$
satisfying
\begin{equation}\label{eq:frame}
 dx\wedge dy>0,\qquad g=e^{2\lambda}g_\circ,\qquad
 g_\circ=dx\otimes dx+dy\otimes dy
\end{equation}
for a smooth extension of $g$. The function $x+iy$ can be taken holomorphic on $S$.
\end{lemma}
\begin{proof}
Take the smooth oriented double of $M$, using a boundary collar to give its
smooth structure. In boundary charts the coefficients of $g$ admit smooth
extensions across the interface. Patching these extensions by a partition of
unity preserves $g$ on $M$ and, on a smaller neighborhood, positivity. A convex
combination with a background metric away from $M$ extends the metric over the
double. The same construction applied to $\log\sigma$ extends a positive weight
after exponentiation.

The oriented extended metric determines a complex structure by isothermal
coordinates~\cite{AB}. Delete a point in the interior of the second copy, away
from $M$. The resulting connected noncompact Riemann surface $S$ admits a
holomorphic immersion $F:S\to\C$ by Gunning and Narasimhan~\cite{GN}. For the
punctured compact surface one can also use the growth refinement of Forstneri\v
c and Ohsawa~\cite[Theorem~1.1]{FO}. Our estimates are on relatively compact
sets away from the puncture. Write $F=x+iy$. In a positively oriented
holomorphic coordinate $\zeta=\xi+i\eta$, the extended metric has the form
$e^{2\omega}|d\zeta|^2$ and
\[
 dx\wedge dy=|F'(\zeta)|^2d\xi\wedge d\eta,\qquad
 dx^2+dy^2=|F'(\zeta)|^2|d\zeta|^2 .
\]
The derivative never vanishes. Hence $e^{2\lambda}=e^{2\omega}/|F'(\zeta)|^2$.
This ratio is intrinsic, being the ratio of the two conformal metrics. The
expressions agree in overlapping charts and give \eqref{eq:frame}.
\end{proof}

Choose connected smooth relatively compact domains
\begin{equation}\label{eq:nest}
 M\Subset D_1\Subset D\Subset D_0\Subset U .
\end{equation}
They may be obtained by adding successively larger collars to $M$. Throughout
the construction $x,y$ are functions on $U$. A point is denoted by $q$. Even if
two points have the same values of $(x,y)$ all slow functions below are
evaluated at $q$.

Let $D_x,D_y$ be the global fields dual to $dx,dy$. In particular $D_x x=D_y
y=1$ and $D_x y=D_y x=0$. Applying $d(dx)=d(dy)=0$ to these fields gives
$dx([D_x,D_y])=dy([D_x,D_y])=0$. Since the forms span the cotangent bundle,
\begin{equation}\label{eq:commD}
 [D_x,D_y]=0,\qquad
 \Div_{g_\circ}D_x=\Div_{g_\circ}D_y=0,\qquad
 \Delta_{g_\circ}=D_x^2+D_y^2 .
\end{equation}
The divergence identities follow in any local coordinate neighborhood of the
immersion, where $dV_{g_\circ}=dx\wedge dy$. Write $\muf=dx\wedge dy$ and
$\mathcal Dv=(D_xv,D_yv)^T$. For $A=(A_1,A_2)^T$ let $\mathcal D\cdot A=D_x
A_1+D_y A_2$.

\subsection{Conformal reduction and transport}
Equation \eqref{eq:frame} gives $|du|_g=e^{-\lambda}|\mathcal Du|$ and
$dV_g=e^{2\lambda}\muf$. Define
\begin{equation}\label{eq:effective}
 \gamma=\sigma e^{(2-p)\lambda},\qquad \ell_\gamma=\log\gamma,\qquad
 J(\xi)=|\xi|^{p-2}\xi\quad(\xi\neq0),\qquad J(0)=0 .
\end{equation}
The weighted energy in a subdomain of $D_0$ is $\frac1p\int\gamma|\mathcal
Du|^p\muf$. Its equation is
\begin{equation}\label{eq:flat}
 \mathcal D\cdot\big(\gamma J(\mathcal Du)\big)=0 .
\end{equation}
In general $\gamma$ need not descend to a function on $F(D_0)$. This is why an
application of the Euclidean existence theorem on that image would require an
additional hypothesis.

\begin{lemma}\label{lem:transport}
For any $G\in C^\infty(\overline D_0;\C)$ there exists $B\in C^\infty(\overline
D_0;\C)$ such that
\begin{equation}\label{eq:transport}
 (D_x+iD_y)B=G .
\end{equation}
A linear choice is given by $B=(D_x-iD_y)(\Delta_{g_\circ,D_0}^{\rm
Dir})^{-1}G$, where the inverse uses zero boundary values on $\partial D_0$.
\end{lemma}
\begin{proof}
Solve $\Delta_{g_\circ}v=G$ in $D_0$, with $v=0$ on $\partial D_0$, for the real
and imaginary parts separately. Coercivity of the zero-trace Dirichlet form,
with a minus sign on the source, and smooth elliptic regularity give a unique
smooth $v$ up to the boundary. Now
\[
 (D_x+iD_y)(D_x-iD_y)v
   =(D_x^2+D_y^2)v+i[D_y,D_x]v=G
\]
by \eqref{eq:commD}. For $v=v_1+iv_2$, the real and imaginary parts of $B$ are
$D_xv_1+D_yv_2$ and $D_xv_2-D_yv_1$. They are single-valued. The boundary
condition was imposed only on $v$. No trace for $B$ has to be matched, and no
periods have to be prescribed.
\end{proof}

\subsection{Why the coefficient need not be a function on the image}
Consider the annulus $1\leq |z|\leq2$ with $g=|dz|^2$ and
$\sigma(z)=\exp(\operatorname{Re}z)$. The map $F(z)=z^2$ is a holomorphic
immersion on a neighborhood of the annulus. In the coframe furnished by $F$ we
obtain
\[
 e^\lambda=(2|z|)^{-1},\qquad
 \gamma(z)=e^{\operatorname{Re}z}(2|z|)^{p-2}.
\]
The points $3/2$ and $-3/2$ have the same image, but their coefficients have
ratio $e^3$. Thus the weighted equation cannot be interpreted as a single
equation on the image of this particular immersion. On an annulus we could
choose an embedding instead. On a surface of positive genus there is no planar
embedding.

In Lemma~\ref{lem:transport} the source $G$ is a function on $D_0$ and can
distinguish the two points. The same proof gives, for $k\geq0$ and $0<\alpha<1$,
\begin{equation}\label{eq:holdertransport}
 \|B\|_{C^{k+1,\alpha}(\overline D_0)}
 \leq C_{k,\alpha}\|G\|_{C^{k,\alpha}(\overline D_0)}.
\end{equation}
Indeed the zero boundary Poisson estimate controls $v$ in $C^{k+2,\alpha}$. The
possible $C^0$ term in the estimate can be removed by the compactness and
uniqueness argument of Proposition~\ref{prop:ift}. The fields $D_x,D_y$ are
smooth on the fixed closure. Applying either field loses just one derivative.
This estimate concerns smooth slow variables only. It will be used a finite
number of times before evaluating any function at a rapidly varying phase.

\begin{remark}
A closed coframe alone would allow commuting derivatives. The wave also uses
$e^{x/h}$ and the evaluation of a periodic function at $y/h$. If local
primitives of a closed one-form differ by a period $P$, the first expression
changes by $e^{P/h}$. For the second expression one would have to impose a
period condition $P/h\in T\Z$. The functions obtained in Lemma~\ref{lem:frame}
are single-valued. They eliminate both restrictions for every sufficiently small
real $h$.
\end{remark}

\section{The Wolff profile and its periodic linearization}\label{sec:profile}
The profile equation has two symmetries. Translating the periodic variable
changes the phase, and multiplying the profile by a positive constant changes
the amplitude. Differentiating these symmetries gives a basis of periodic
solutions of the linearized equation. In the next section their two
orthogonality conditions will determine the phase and the amplitude as functions
on the surface.

Varpanen~\cite{Var} studied a related linearization with rapidly
oscillating coefficients in a Neumann problem on the disk. For the
construction of noncritical solutions we follow
Colbrook~\cite[Section~3]{Col} and Qiu, Xu, Zhao
and Zhou~\cite[Section~2]{Q}. We give the details of the periodic calculation
since the normalization of the period affects the transport equations. In
Sections~\ref{sec:profile}--\ref{sec:exact} we fix $p$. The letter $h$ will
denote a small positive parameter.

\subsection{The profile equation}
First let $\gamma=1$ and insert $u=e^{x/h}w(y/h)$ into \eqref{eq:flat}. If a
prime denotes differentiation in $s=y/h$ and $\rho^2=w^2+(w')^2$, then
\[
 \mathcal D u=h^{-1}e^{x/h}\bmat{w\\w'},\qquad
 J(\mathcal D u)=h^{1-p}e^{(p-1)x/h}\rho^{p-2}\bmat{w\\w'} .
\]
After division by $h^{-p}e^{(p-1)x/h}$ the equation becomes
\begin{equation}\label{eq:w}
 (p-1)\rho^{p-2}w+(\rho^{p-2}w')'=0.
\end{equation}
This is the real exponential profile of Wolff~\cite{W}, in the normalization
of~\cite{Q,SZ}. Multiplication by $\rho^{4-p}$ and use of $\rho\rho'=ww'+w'w''$
give
\begin{equation}\label{eq:w2}
 \big(w^2+(p-1)(w')^2\big)w''
       +\big((p-1)w^2+(2p-3)(w')^2\big)w=0 .
\end{equation}

\begin{lemma}\label{lem:profile}
The solution with $w(0)=1$, $w'(0)=0$ is smooth and periodic with period $T=\pi
p/(p-1)$. It satisfies
\[
 0<c_p'\leq w^2+(w')^2\leq C_p'<\infty .
\]
Writing $w+iw'=\rho e^{i\varphi}$ with $\varphi(0)=0$ and using the continuous
argument on $\R$, put
$c=\cos\varphi$, $t=\sin\varphi$, $d=c^2+(p-1)t^2$. Then
\begin{align}
 \frac{\rho'}{\rho}&=-\frac{(p-2)ct}{d},&
 \varphi'&=-\frac{p-1}{d},\label{eq:polar}\\
 ww''-(w')^2&=-\frac{(p-1)\rho^2}{d}.\label{eq:wronskian}
\end{align}
\end{lemma}
\begin{proof}
The coefficient of $w''$ in \eqref{eq:w2} is positive at the initial point, so a
unique local solution exists. As long as $\rho>0$, differentiation gives
\[
 \frac{\rho'}{\rho}=\frac{w'(w+w'')}{\rho^2},
 \qquad \varphi'=\frac{ww''-(w')^2}{\rho^2}.
\]
By \eqref{eq:w2}, writing $D=w^2+(p-1)(w')^2$,
\[
 D(w+w'')=-(p-2)\rho^2w,\qquad
 D(ww''-(w')^2)=-(p-1)\rho^4 .
\]
This proves \eqref{eq:polar} and \eqref{eq:wronskian}. Division of the first
relation in \eqref{eq:polar} by the second gives
$d\log\rho/d\varphi=(p-2)\cos\varphi\sin\varphi/(p-1)$. Integrating this
equation and $ds/d\varphi=-d/(p-1)$ yields
\begin{equation}\label{eq:lift}
 \rho=\exp\left(\frac{p-2}{2(p-1)}\sin^2\varphi\right),\qquad
 s=-\frac{p\varphi}{2(p-1)}+\frac{p-2}{4(p-1)}\sin(2\varphi).
\end{equation}
The second relation has a smooth inverse on $\R$ since its derivative is
strictly negative and bounded away from zero. The first gives the asserted
bounds. In particular the solution never reaches the singular initial state
$(0,0)$ and exists for all $s$. Decreasing $\varphi$ by $2\pi$ increases $s$ by
$T$. Hence $\varphi(s+T)=\varphi(s)-2\pi$, whereas $\rho,w,w'$ are periodic.
\end{proof}

\subsection{The kernel and the range of the periodic operator}
Set $\T_T=\R/(T\Z)$, $Z=(w,w')^T$, $B=DJ(Z)$ and $m=\rho^{-p}$. Explicitly,
\begin{equation}\label{eq:B}
 B=\rho^{p-2}\bmat{1+(p-2)c^2&(p-2)ct\\
                     (p-2)ct&d},
 \qquad \det B=(p-1)\rho^{2p-4}.
\end{equation}
For real periodic functions define $(a,v)_m=\int_0^T mav\,ds$. The linearization
of \eqref{eq:w} at $w$ is
\begin{equation}\label{eq:cellT}
 \TT v=(p-1)(B_{11}v+B_{12}v')+(B_{21}v+B_{22}v')'.
\end{equation}
\begin{lemma}\label{lem:cell}
For a smooth periodic function $F$ the equation $\TT v=F$ has a periodic
solution precisely when
\begin{equation}\label{eq:orth}
 (w,F)_m=0,\qquad (w',F)_m=0 .
\end{equation}
The solution satisfying $(v,w)_m=(v,w')_m=0$ is unique, and for each integer
$j\geq0$ it satisfies
\[
 \|v\|_{H^{j+2}(\T_T)}\leq C_j\|F\|_{H^j(\T_T)} .
\]
\end{lemma}
\begin{proof}
Scaling and translation preserve the profile equation. Differentiating the
families $e^b w$ and $w(\cdot+\theta)$ at zero gives $\TT w=\TT w'=0$. They are
linearly independent by \eqref{eq:wronskian}. The solution space of the
homogeneous second order equation has dimension two since $B_{22}>0$.

The first-derivative coefficient in \eqref{eq:cellT} is $pB_{12}+B_{22}'$. By
\eqref{eq:polar},
\[
 \frac{m'}m=-p\frac{\rho'}{\rho}=p\frac{B_{12}}{B_{22}}.
\]
Consequently $m\TT v=(mB_{22}v')'+m[(p-1)B_{11}+B_{21}']v$. Integration by parts
on the circle proves symmetry for $(\cdot,\cdot)_m$ and therefore necessity of
\eqref{eq:orth}.

For sufficiency write $v=A_1w+A_2w'$ with $A_1'w+A_2'w'=0$. Variation of
parameters gives
\[
 A_1'=-\frac{w'F}{B_{22}\mathcal W},\qquad
 A_2'=\frac{wF}{B_{22}\mathcal W},\qquad
 \mathcal W=ww''-(w')^2 .
\]
By \eqref{eq:wronskian} and \eqref{eq:B},
\[
 B_{22}\mathcal W=-(p-1)\rho^p,\quad
 \int_0^T A_1'\,ds=\frac{(w',F)_m}{p-1},\quad
 \int_0^T A_2'\,ds=-\frac{(w,F)_m}{p-1}.
\]
Both integrals vanish by \eqref{eq:orth}. In particular the two
primitives are single-valued on the circle. Their additive constants
multiply the two homogeneous solutions. We may therefore integrate from $0$ to
$s$ and obtain periodic coefficients. Subtracting the weighted projection onto
the span of $w,w'$ gives the required normalization. The Gram matrix is positive
definite, so this fixes the two constants uniquely.

The integral formulas and Cauchy--Schwarz give $\|A_i\|_\infty\leq C\|F\|_2$ for
the primitives vanishing at zero. Since $v'=A_1w'+A_2 w''$ before the
projection, the same right hand side bounds $\|v\|_{H^1}$, also after the
bounded finite dimensional projection. Solving \eqref{eq:cellT} for $v''$ gives
the $H^2$ estimate. Differentiating the equation $j$ times gives
$B_{22}v^{(j+2)}$ plus terms of order at most $j+1$ with smooth bounded
coefficients. The positive minimum of $B_{22}$ now gives the assertion by
induction.
\end{proof}

\subsection{The pairings in the first transport equation}
Write $J_i=J_i(Z)$ and set
\[
 C_i(v)=p B_{1i}v+2B_{2i}v'+B_{2i}'v,\qquad i=1,2.
\]
These scalar differential expressions will be used only for the cell
calculation. We next evaluate their projections onto the two null solutions.
\begin{lemma}\label{lem:pairings}
Use rows $a=w,w'$ and columns $v=w,w'$ in that order. Then
\begin{align}
 \big((a,C_1(v))_m\big)_{a,v}&=\pi p I_2,\qquad
 \big((a,C_2(v))_m\big)_{a,v}=\pi p\bmat{0&-1\\1&0},
 \label{eq:pair1}\\
 \big((a,J_i)_m\big)_{a,i}&=\frac{\pi}{4(p-1)}
             \bmat{p+2&0\\0&3p-2}.\label{eq:pair2}
\end{align}
\end{lemma}
\begin{proof}
Integrate the term involving $B_{2i}'$ by parts. The derivative of $m$ combines
with the first term by $m'/m=pB_{12}/B_{22}$. Thus
\begin{align}
 (a,C_1(v))_m&=\int_0^T m\left[
 p\frac{\det B}{B_{22}}av+B_{12}(av'-a'v)\right]ds,\label{eq:pairint}\\
 (a,C_2(v))_m&=\int_0^T m B_{22}(av'-a'v)\,ds.\notag
\end{align}
In the second integral the diagonal entries vanish. For $(a,v)=(w,w')$, the
integrand is $m B_{22}\mathcal W=-(p-1)$, giving $-(p-1)T=-\pi p$. Interchanging
$a,v$ reverses the sign.

In the first integral with $a=v=w$, the integrand is $p(p-1)c^2/d$. For $a=v=w'$
replace $c^2$ by $t^2$. Over one period $ds=-d\,d\varphi/(p-1)$ and the angle
runs from $0$ to $-2\pi$. Both integrals equal $\pi p$. The two mixed integrands
are
\[
 \frac{(p-1)ct}{d}\big[p-(p-2)\big],\qquad
 \frac{(p-1)ct}{d}\big[p+(p-2)\big].
\]
Both integrate to zero because $\int_0^{2\pi}\cos\varphi\sin\varphi\,d\varphi=0$.

Finally $mwJ_1=c^2$, $mw'J_2=t^2$, $mwJ_2=mw'J_1=ct$. The mixed terms integrate
to zero also with the factor $d$ in $ds$. The diagonal terms are
\begin{align*}
 \frac1{p-1}\int_0^{2\pi} (c^4+(p-1)c^2t^2)\,d\varphi
   &=\frac{\pi(p+2)}{4(p-1)},\\
 \frac1{p-1}\int_0^{2\pi} (c^2t^2+(p-1)t^4)\,d\varphi
   &=\frac{\pi(3p-2)}{4(p-1)}.
\end{align*}
Here the integrals of the pure fourth powers equal $3\pi/4$ and the integral of
the mixed square equals $\pi/4$, by the double angle identities. This proves
\eqref{eq:pair2}.
\end{proof}
As a check on the normalization, for $p=2$ we have $w=\cos s$,
$w'=-\sin s$, $m=1$ and $B=I$. In that case $C_1(v)=2v$ and
$C_2(v)=2v'$. The two mode matrices are $2\pi I$ and $2\pi$ times the
positive quarter-turn, while the matrix in \eqref{eq:pair2} is $\pi I$.
In particular the sign of the quarter-turn uses $w'$ as the second mode.

\section{Modulation and the finite approximation}\label{sec:modulation}
For constant $\gamma$ the function $e^{x/h}w(y/h)$ already solves the equation.
If $\gamma$ varies, differentiation of the coefficient produces an error one
order below the leading terms. We shall first compute this error with an
independent periodic variable $s$. We set $s=y(q)/h$ only after solving the
periodic equations.

\subsection{An exact formula for the residual}
For a smooth function $V=V(q,s)$ on $\overline D_0\times\T_T$ write
\[
 u=e^{x/h}V(q,y/h),\qquad
 Z_h(V)=V e_1+V_s e_2+h\mathcal D V,\qquad
 e_1=\bmat{1\\0},\quad e_2=\bmat{0\\1}.
\]
In $\mathcal D$ the variable $s$ is held fixed. For evaluation at $s=y(q)/h$ use
the notation $[\,\cdot\,]_h$. The chain rule gives
\[
 \mathcal D u=h^{-1}e^{x/h}[Z_h(V)]_h,\qquad
 \mathcal D [A]_h=[\mathcal D A+h^{-1}e_2\partial_s A]_h .
\]
We use the classical flux identity below on sets where $Z_h(V)$ stays away from
zero. For $1<p<2$ the map $J$ is not differentiable at zero. The profiles
constructed here satisfy a uniform separation on the product for small $h$.
Indeed at $h=0$ the leading profile $V=e^b w(s+\theta)$ has
$|Z_0(V)|=e^b\rho(s+\theta)>0$, and on the compact product this persists for
small $C^1$ perturbations and small $h$.

The $i$-th flux component is $h^{1-p}e^{(p-1)x/h}\gamma[J_i(Z_h(V))]_h$. In its
divergence, differentiation of the exponential contributes $(p-1)/h$ only to the
first component and differentiation of the fast argument contributes $1/h$ only
to the second. Indeed $D_x(y)=D_y(x)=0$ and $D_x(x)=D_y(y)=1$. All other
derivatives act on the weight or at fixed $s$. Thus
\begin{align}
 \mathcal D\cdot(\gamma J(\mathcal Du))
 &=\gamma h^{-p}e^{(p-1)x/h}[\EE_h(V)]_h,\label{eq:residual}\\
 \EE_h(V)&=(p-1)J_1(Z_h(V))+\partial_s J_2(Z_h(V))\notag\\
 &\quad+h\big(\mathcal D\cdot J(Z_h(V))
          +\mathcal D\ell_\gamma\cdot J(Z_h(V))\big).\label{eq:Eh}
\end{align}
In particular $[\partial_s J_2]_h$ occurs at leading order while the slow
divergence has coefficient $h$. All expansions will first be made on the fixed
product with the circle.

\subsection{The equations for the amplitude and phase}
Put $\CC(b,\theta)=e^b w(s+\theta)$, with real smooth $b,\theta$ depending on
$q$. At order zero in \eqref{eq:Eh} the residual vanishes by \eqref{eq:w}. In
this calculation write $D_i=D_x,D_y$ for $i=1,2$ respectively and $b_{,i}=D_i
b$, $\theta_{,i}=D_i\theta$. Suppress the common shift $s+\theta$ in the
periodic functions. Since
\[
 Z_h(\CC)=e^b\left(Z+h\sum_{i=1}^2(b_{,i}w+\theta_{,i}w')e_i\right),
\]
the coefficient of $h$ after division by $e^{(p-1)b}$ is
\begin{align*}
 &\sum_{i=1}^2\Big\{(p-1)B_{1i}(b_{,i}w+\theta_{,i}w')
  +\partial_s[B_{2i}(b_{,i}w+\theta_{,i}w')]\\
 &\hspace{39mm}+(p-1)b_{,i}J_i+\theta_{,i} J_i'
                    +(D_i\ell_\gamma)J_i\Big\}.
\end{align*}
The last three terms come from differentiating the leading slow flux and the
coefficient. The identities $BZ=(p-1)J(Z)$ and $BZ'=J(Z)'$ imply
\[
 (p-1)J_i=B_{1i}w+B_{2i}w',\qquad J_i'=B_{1i}w'+B_{2i}w''.
\]
Collecting the terms thus gives
\begin{equation}\label{eq:firstsource}
 \sum_{i=1}^2\big[(D_i\ell_\gamma)J_i+b_{,i} C_i(w)+\theta_{,i} C_i(w')\big] .
\end{equation}
Adding $hR$ to $\CC$ changes the coefficient of $h$ in the residual by
$e^{(p-2)b}\TT_\theta R$, with the coefficients of $\TT$ shifted by $\theta$.
This follows by differentiating the first two terms of \eqref{eq:Eh} at $h=0$.
Thus after division by $e^{(p-1)b}$ the extra summand is $e^{-b}\TT_\theta R$.
Both its moments vanish in the translated weight. These moments are the only
obstructions by Lemma~\ref{lem:cell}. In the ordering of
Lemma~\ref{lem:pairings}, the moments of \eqref{eq:firstsource}, divided by $\pi
p$, are
\[
 \bmat{D_x b\\D_x\theta}+
 \bmat{0&-1\\1&0}\bmat{D_y b\\D_y\theta}
 +\bmat{c_p D_x\ell_\gamma\\s_p D_y\ell_\gamma}.
\]
Here $w,w',m$ are shifted together, so translation over a period preserves the
matrices in \eqref{eq:pair1}--\eqref{eq:pair2}. Setting both components to zero
gives
\begin{equation}\label{eq:pairtransport}
 \begin{split}
 D_x b-D_y\theta&=-c_p D_x\ell_\gamma,\qquad c_p=\frac{p+2}{4p(p-1)},\\
 D_y b+D_x\theta&=-s_p D_y\ell_\gamma,\qquad s_p=\frac{3p-2}{4p(p-1)} .
 \end{split}
\end{equation}
At $p=2$ the constants both equal $1/2$, so $b_0=-\ell_\gamma/2$ and
$\theta_0=0$ solve the system. For $p\neq2$ the two constants differ. A scalar
power of $\gamma$ with a fixed phase therefore does not in general solve both
equations. Combining them gives
\[
 (D_x+iD_y)(b_0+i\theta_0)
       =-c_p D_x\ell_\gamma-i s_pD_y\ell_\gamma .
\]
Lemma~\ref{lem:transport} supplies the desired pair $b_0,\theta_0$.

\subsection{Why one scalar amplitude is insufficient}
Suppose we try to solve \eqref{eq:pairtransport} with $\theta=0$. A necessary
condition for the existence of a single $b$ is
\[
 D_yD_x b=-c_pD_yD_x\ell_\gamma,\qquad
 D_xD_y b=-s_pD_xD_y\ell_\gamma.
\]
Commutation and $s_p-c_p=(p-2)/(2p(p-1))$ imply that $D_xD_y\ell_\gamma$
vanishes when $p\neq2$. For $\gamma=e^{xy}$ on a disk this mixed derivative
equals one. Adding a periodic term $hR_1$ cannot repair the defect. Its
contribution to the coefficient of $h$ is in the range of $\TT_\theta$, so both
of its projections are zero. The choice
\[
 b_0=-c_pxy,\qquad \theta_0=\tfrac12(c_p-s_p)x^2
\]
gives $D_xb_0-D_y\theta_0=-c_py$ and $D_y b_0+D_x\theta_0=-s_px$. This example
explains the phase correction in~\cite{Col,Q}. The global transport lemma makes
the same two equations solvable for any smooth positive weight on the surface.

Decoupling the system by differentiation also gives
\[
 \Delta_{g_\circ} b_0=-c_pD_x^2\ell_\gamma-s_pD_y^2\ell_\gamma,\qquad
 \Delta_{g_\circ}\theta_0=(c_p-s_p)D_xD_y\ell_\gamma.
\]
These equations by themselves lose the two original first order constraints.
Solving two independent Poisson equations with arbitrarily chosen zero traces
for $b_0,\theta_0$ need not recover the constraints. In
Lemma~\ref{lem:transport} the two unknowns are derivatives of a common complex
potential, which enforces them exactly.

\subsection{Successive removal of the periodic and projected errors}
\begin{proposition}\label{prop:approx}
Fix a smooth solution $(b_0,\theta_0)$ of \eqref{eq:pairtransport}. For each
integer $N\geq1$ there exist $h_0>0$ and a smooth real function $V_h(q,s)$ of
$(h,q,s)\in[0,h_0]\times\overline D_0\times\T_T$ such that
$\inf_{h,q,s}|Z_h(V_h)|>0$. For every integer $k\geq0$ we have
\begin{align}
 \|\EE_h(V_h)\|_{C^k}&\leq C_{N,k}h^{N+1},\label{eq:approx1}\\
 Z_h(V_h)&=e^{b_0}\bmat{w(s+\theta_0)\\w'(s+\theta_0)}+O(h)
                   \quad\text{in }C^k .\label{eq:approx2}
\end{align}
The norms are taken in $(q,s)$ on $\overline D_0\times\T_T$. The constants may
depend on $p$, the extension of the coefficients and the chosen solution of
\eqref{eq:pairtransport}.
\end{proposition}
\begin{proof}
We first remove the error perpendicular to the two modes, with $b,\theta$ free.
Define $U_\theta v(q,s)=v(q,s+\theta(q))$. Put $m_\theta=U_\theta m$,
$e_{\theta,1}=w_\theta=U_\theta w$ and $e_{\theta,2}=w'_\theta=U_\theta w'$.
Translation gives $\TT_\theta=U_\theta\TT U_{-\theta}$ and preserves the
weighted inner product when the weight is translated as well. The Gram matrix
\[
 G_{ab}=(e_{\theta,a},e_{\theta,b})_{m_\theta}
       =(e_{0,a},e_{0,b})_m
\]
is constant and positive definite by independence of $w,w'$. The orthogonal
projection and the normalized inverse on the complement are
\[
 \Pi_\theta F=\sum_{a,b=1}^2 e_{\theta,a}(G^{-1})_{ab}
                   (e_{\theta,b},F)_{m_\theta},\qquad
 K_\theta=U_\theta K_0 U_{-\theta}.
\]
Here $K_0 F$ solves $\TT v=(I-\Pi_0)F$ with $\Pi_0 v=0$ by Lemma~\ref{lem:cell}.
In particular $\TT_\theta K_\theta=I-\Pi_\theta$ and $\Pi_\theta K_\theta=0$.
These operators preserve smooth dependence on a parameter for smooth input
families. For $K_0$ one can differentiate the integral formulas of that lemma.
For translations the rule is
\[
 D_i(U_\theta v)=U_\theta D_i v+(D_i\theta)U_\theta\partial_s v .
\]
Each such differentiation can cost one circle derivative. We use smooth inputs
throughout and require no operator norm differentiability of translations on a
fixed Sobolev space.

For $j=1,\ldots,N$ let $S_j$ be the coefficient of $h^j$ in
\[
 \EE_h\left(\CC(b,\theta)+\sum_{l=1}^{j-1} h^l R_l\right)
\]
with the sum empty for $j=1$. Adding $h^j R_j$ changes the coefficient at order
$j$ by $D\EE_0(\CC)R_j=e^{(p-2)b}\TT_\theta R_j$. The derivative of the slow
part in \eqref{eq:Eh} has an extra factor $h$, and $DJ$ is homogeneous of degree
$p-2$. Choose $R_j$ by
\begin{equation}\label{eq:perinv}
 e^{(p-2)b}\TT_\theta R_j=-(I-\Pi_\theta)S_j,\qquad \Pi_\theta R_j=0 .
\end{equation}
Here and throughout, the coefficient of $h^j$ is the $j$-th derivative at zero
divided by $j!$, taken before fast evaluation. For fixed $b,\theta$ the leading
covector has length $e^b\rho(s+\theta)$ bounded below. Consequently the required
Taylor derivatives exist for every $p$ under consideration. Equation
\eqref{eq:perinv} has the unique normalized solution
\[
 R_j=-e^{(2-p)b}K_\theta S_j .
\]
The full coefficient becomes $\Pi_\theta S_j$ and all lower ones are unchanged.
This prescription is local in the slow variables. Indeed \eqref{eq:Eh} takes at
most two slow derivatives, and $K_\theta$ at a point $q$ acts only in $s$.
Inductively $R_j$ depends smoothly on the values of $b,\theta,\ell_\gamma$ and
their slow derivatives through order at most $2j$. For the resulting
$V(b,\theta;h)=\CC(b,\theta)+\sum_{j=1}^N h^jR_j(b,\theta)$ we have
\[
 (I-\Pi_\theta)\EE_h(V(b,\theta;h))=O(h^{N+1})
\]
in each $C^k$ norm. To justify the later substitution, take smooth parameters
$b(t,q),\theta(t,q)$ with $t$ in a compact interval. Freeze $t$ when expanding
in $h$. The minimum of $e^{b(t,q)}\rho(s+\theta(t,q))$ is positive on this
larger compact product. For small $h$, the finitely many partial profiles and
the full profile therefore have covectors in one fixed compact annulus away from
zero. All derivatives of $J$ used in Taylor's formula are bounded there.
Applying the integral remainder formula also to derivatives in $(q,s)$ gives
constants independent of $t$. This proves the estimate even on the diagonal
$t=h$, with $\Pi_{\theta(h)}$ evaluated at the same parameter as the error.
For example, let $\mathcal H(t,h)$ denote this complementary residual
before the substitution. For every $t$, its first $N+1$ Taylor coefficients
(orders zero through $N$) vanish. The exact identity
\[
 \mathcal H(h,h)=\frac{h^{N+1}}{N!}
       \int_0^1(1-\lambda)^N
        (\partial_2^{N+1}\mathcal H)(h,\lambda h)\,d\lambda
\]
exhibits the required factor of $h$ in each $C^k$ norm in $(q,s)$. Here
$\partial_2$ acts on the second parameter, leaving the modulation fixed.

It remains to cancel both projected components. Combine the two pairings, the
second multiplied by $i$, into the complex expression
\[
 \frac{(w_\theta,\EE_h(V))_{m_\theta}
      +i(w'_\theta,\EE_h(V))_{m_\theta}}{\pi p\,e^{(p-1)b}}
 =\sum_{l=0}^{N-1}h^{l+1}F_l(b,\theta)+O(h^{N+1}).
\]
By \eqref{eq:firstsource}--\eqref{eq:pairtransport},
\[
 F_0(b,\theta)=(D_x+iD_y)(b+i\theta)
             +c_pD_x\ell_\gamma+i s_pD_y\ell_\gamma .
\]
The factor $e^{(p-1)b}$ and the two shifted modes are included in this
expansion. Each $F_l$ depends smoothly on finitely many slow derivatives of the
parameters. Put $B_0=b_0+i\theta_0$. Then $F_0(b_0,\theta_0)=0$. Suppose $1\leq
j\leq N-1$ and that insertion of
\[
 B^{<j}(h)=\sum_{a=0}^{j-1}h^a B_a
\]
as $b+i\theta$ has canceled the powers through $h^j$. Denote the coefficient of
$h^{j+1}$ after this insertion by $G_j$. Adding $h^j B_j$ changes $h F_0$ by
precisely $h^{j+1}(D_x+iD_y)B_j$. For $l\geq1$ the change in $h^{l+1} F_l$ is
$O(h^{l+1+j})$ in every fixed $C^k$ norm. Indeed all the finitely many
derivatives of the parameters in $F_l$ change by $O(h^j)$, so the assertion
follows by integration along the segment joining the two sets of arguments. The
same reasoning applies after taking $k$ more slow derivatives. Thus the motion
of the projection introduces no additional term at order $j+1$. Solve
\[
 (D_x+iD_y)B_j=-G_j
\]
by Lemma~\ref{lem:transport}. This cancels both real equations at that order and
continues the induction to $j=N-1$. In particular the coefficient at a
given step can be read from the already constructed terms. With $F_l$ evaluated
on the real and imaginary parts of $B^{<j}(t)$, it is
\[
 G_j=\sum_{l=1}^{j}\frac{1}{(j-l)!}
      \left.\frac{d^{\,j-l}}{dt^{\,j-l}}
          F_l\big(\operatorname{Re}B^{<j}(t),\operatorname{Im}B^{<j}(t)\big)
      \right|_{t=0}.
\]
The term $h F_0$ contributes nothing to $G_j$ because it is affine in the
parameters and the truncated polynomial has degree at most $j-1$.

Set $b_h+i\theta_h=\sum_{j=0}^{N-1} h^j B_j$ and substitute these functions in
\emph{every} $R_j$ in $V_h=V(b_h,\theta_h;h)$. For $N=1$ only $B_0$ is needed.
The projection formula with $G^{-1}$ shows that the two pairings, now
$O(h^{N+1})$, bound the projected error in $C^k$ since all derivatives of the
modes of fixed order are uniformly bounded. The complementary error satisfies
the same bound by the preceding two-parameter argument. This proves
\eqref{eq:approx1}. Finally $V_h=\CC(b_0,\theta_0)+O(h)$ in $C^{k+1}$ and $Z_h$
takes only one derivative. This proves \eqref{eq:approx2} and the asserted
separation after reducing $h_0$.
\end{proof}

\subsection{The first two corrections in explicit form}
We illustrate the induction through order two. The first calculation keeps
$b,\theta$ fixed. We then differentiate with respect to these two functions to
account for their dependence on $h$. Write
\[
 \mathcal Z V=(V,\partial_sV)^T,\quad
 \mathcal L_s A=(p-1)A_1+\partial_s A_2,\quad
 \mathcal L_q A=\mathcal D\cdot A+\mathcal D\ell_\gamma\cdot A.
\]
For fixed smooth parameters $b,\theta$, take $V_0=\CC(b,\theta)$ and put
\[
 \zeta_0=\mathcal Z V_0,\qquad
 \zeta_1=\mathcal Z R_1+\mathcal D V_0,\qquad
 \zeta_2=\mathcal Z R_2+\mathcal D R_1 .
\]
For $V=V_0+hR_1+h^2R_2$, one has $Z_h(V)=\zeta_0+h\zeta_1+h^2\zeta_2+h^3\mathcal
D R_2$. Taylor expansion of $J$ around $\zeta_0$ gives
\[
 J(Z_h(V))=J(\zeta_0)+h DJ(\zeta_0)\zeta_1
  +h^2\left(DJ(\zeta_0)\zeta_2+\tfrac12D^2J(\zeta_0)[\zeta_1,\zeta_1]\right)
  +O(h^3).
\]
The second differential exists for all our exponents because $\zeta_0$ is
separated from zero. For $\xi\neq0$ it is given by
\begin{align*}
 D^2J(\xi)[a,b]
 &= (p-2)|\xi|^{p-4}\big((\xi\cdot a)b+(\xi\cdot b)a+(a\cdot b)\xi\big)\\
 &\quad +(p-2)(p-4)|\xi|^{p-6}(\xi\cdot a)(\xi\cdot b)\xi .
\end{align*}
Applying $\mathcal L_s+h\mathcal L_q$ shows, in the notation of
\eqref{eq:perinv}, that
\begin{align}
 S_1&=\mathcal L_s(DJ(\zeta_0)\mathcal D V_0)+\mathcal L_q J(\zeta_0),\notag\\
 S_2&=\mathcal L_s\left(DJ(\zeta_0)\mathcal D R_1+
       \tfrac12D^2J(\zeta_0)[\zeta_1,\zeta_1]\right)
           +\mathcal L_q(DJ(\zeta_0)\zeta_1).\label{eq:S2}
\end{align}
By definition $S_2$ omits $R_2$. The term that must be added to $S_2$ to obtain
the full coefficient at fixed parameters is
\[ \mathcal L_s(DJ(\zeta_0)\mathcal Z R_2)=e^{(p-2)b}\TT_\theta R_2 .\]

At $b=b_0,\theta=\theta_0$ the source $S_1$ is already orthogonal to both modes.
Lemma~\ref{lem:cell} determines $R_1$. To compute the next modulation, evaluate
\eqref{eq:S2} at this pair and set
\[
 G_1=\frac{(w_{\theta_0},S_2)_{m_{\theta_0}}+
        i(w'_{\theta_0},S_2)_{m_{\theta_0}}}{\pi p\,e^{(p-1)b_0}}.
\]
If $b_1+i\theta_1$ solves $(D_x+iD_y)(b_1+i\theta_1)=-G_1$, the order-two
projected term disappears. In the unprojected profile the coefficient of $h$ is
then
\[
 e^{b_0}(b_1w_{\theta_0}+\theta_1w'_{\theta_0})+R_1(b_0,\theta_0).
\]
The two summands inside the parentheses describe precisely the freedom in the
homogeneous periodic equation. Their values affect the transport equation one
order later. This explains why the construction uses $N$ periodic corrections
and $N-1$ further pairs of slow parameters after $b_0,\theta_0$.

One can check directly where the derivative of $R_1$ enters. Write
$\delta_j=(b_j,\theta_j)$ for the real pair represented by $B_j$, taking
$\delta_2=0$ if the expansion stops at $B_1$. For $N\geq2$ the coefficient of
$h^2$ in the profile after substitution is
\[
 R_2+D R_1[\delta_1]+\tfrac12D^2\CC[\delta_1,\delta_1]+D\CC[\delta_2],
\]
where the differentials are in $(b,\theta)$ at $(b_0,\theta_0)$. For the
residual let $T_1=\Pi_\theta S_1$ and write $\mathcal M_{b,\theta}$ for the
normalized complex pairing above. The identity $\mathcal M_{b,\theta}T_1=F_0$
holds for all parameters. At the base pair $T_1=0$, so the derivative of the
pairing applied to $T_1$ vanishes. Thus $\mathcal M_{b_0,\theta_0}D
T_1[\delta_1]=(D_x+iD_y)B_1$. This calculation includes the dependence of the
first correction on both parameters and recovers the same equation for $B_1$.

\begin{remark}
The recursion takes Taylor coefficients on the product $\overline D_0\times\T_T$
and produces a finite expression. It makes no assertion of convergence of an
infinite series. For example, after evaluation, one $D_y$ derivative of the
error may cost $h^{-1}$. The scaled derivative $hD_y$ preserves the error order.
This distinction is needed to estimate the forcing in the correction equation.
\end{remark}

\section{The nonlinear correction on the surface}\label{sec:exact}
We have constructed a solution up to an error of arbitrarily high order after
removal of the exponential factor. To correct it we must control the linearized
operator on the same exponential scale. In the original coframe its principal
coefficients oscillate on the scale $h$. The two functions introduced below
reduce the leading matrix to the identity, up to a term of order $h$ in scaled
derivatives. This is the change of variables used in~\cite{Col,Q}.

There is a geometric point to check here. The new functions need only be local
coordinates. We take adjoints with respect to the volume form they define on $D$
and prove the estimate there. For interior regularity we return to fixed charts
on the surface. In particular none of the domains in \eqref{eq:nest} depends on
$h$.

\subsection{Adapted functions and vector fields}
Set $\kappa_p=\sqrt{p-1}$, $s_h=y/h+\theta_0$ and
\begin{equation}\label{eq:adapt}
 X=x+hb_0+h\log\rho(s_h),\qquad Y=-\frac{h}{\kappa_p}\varphi(s_h).
\end{equation}
We use the continuous lift of the angle in \eqref{eq:lift}. In particular $Y$ is
single-valued. Since $\varphi(s)+2\pi s/T$ is periodic, $X=x+O(h)$ and
$Y=(2\kappa_p/p)y+O(h)$ uniformly on $\overline D_0$. For a family $a_h$ we
write $a_h=O_{\rm sc}(h^j)$ if on each compact set in use and for every fixed
multi-index $\alpha$ one has
\[
 |(hD_x)^{\alpha_1}(hD_y)^{\alpha_2}a_h|\leq C_\alpha h^j .
\]
The notation applies componentwise in the indicated frames. Iteration of the
chain rule gives
\[
 (hD_x)^a(hD_y)^b[A]_h
  =\sum_{\ell=0}^b\binom b\ell h^{a+b-\ell}
      [D_x^aD_y^{b-\ell}\partial_s^\ell A]_h .
\]
Thus an $O(h^j)$ bound in every fixed product $C^k$ norm survives evaluation as
$O_{\rm sc}(h^j)$. Only differentiation in $q$ is involved here.

Let $P$ be the $2\times2$ matrix with rows $(D_x X,D_y X)$ and $(D_xY,D_yY)$,
and put $j=\det P$. Using \eqref{eq:polar}, now with $c,t,d$ evaluated at $s_h$,
gives
\begin{equation}\label{eq:P}
 P=P_0
 \begin{pmatrix}1+hD_xb_0&hD_y b_0\\
          hD_x\theta_0&1+hD_y\theta_0\end{pmatrix},\qquad
 P_0=\begin{pmatrix}1&-(p-2)ct/d\\0&\kappa_p/d\end{pmatrix}.
\end{equation}
Indeed \eqref{eq:adapt} first replaces $x,y$ by $x+hb_0,y+h\theta_0$ and then
applies the unmodulated profile change to this pair. Thus
\[
 P=P_0+O_{\rm sc}(h),\qquad j=\kappa_p/d+O_{\rm sc}(h).
\]
As $d$ lies between $\min(1,p-1)$ and $\max(1,p-1)$, $j$ has a positive lower
bound for small $h$. The entries of $P,P^{-1},j,j^{-1}$ are $O_{\rm sc}(1)$ by
differentiation of the inverse formula.

The coframe $dX,dY$ is consequently nonsingular. Its global dual fields $\X,\Y$
are local coordinate derivatives, with
\begin{equation}\label{eq:prime}
 \mathcal D'v=\bmat{\X v\\ \Y v}=P^{-T}\mathcal Dv,\qquad
 \dmu=dX\wedge dY=j\muf.
\end{equation}
In particular
\begin{equation}\label{eq:adjfields}
 [\X,\Y]=0,\qquad \X^*=-\X,\qquad \Y^*=-\Y
 \quad\text{on }C_c^\infty(D)\text{ in }L^2(D,\dmu).
\end{equation}
To see this intrinsically, the exterior derivatives of $dX,dY$ vanish. Inserting
$\X,\Y$ in these exterior derivatives gives $dX([\X,\Y])=dY([\X,\Y])=0$, hence
the bracket vanishes. The contractions of $dX\wedge dY$ with $\X,\Y$ are
$dY,-dX$, respectively, and are closed. The two divergences vanish, which proves
the adjoint relations. The scaled derivatives formed with $\X,\Y$ give the same
$O_{\rm sc}$ bounds as those formed with $D_x,D_y$ by repeated use of
\eqref{eq:prime} and the product rule. No injectivity of $(X,Y)$ has been
invoked.

\subsection{The equation for the correction}
Let $U_h=e^{x/h}[V_h]_h$ be the approximation of Proposition~\ref{prop:approx}. Define
\[
 a=he^{-X/h}\mathcal D U_h
    =e^{(x-X)/h}[Z_h(V_h)]_h,\qquad
 u=U_h+e^{X/h}r .
\]
Equations \eqref{eq:approx2} and \eqref{eq:adapt} imply
\begin{equation}\label{eq:relative}
 a=\bmat{c\\t}+O_{\rm sc}(h),\qquad
 he^{-X/h}\mathcal D u=a+z_r,\qquad
 z_r=P^T(e_1r+h\mathcal D'r).
\end{equation}
In the expression for $a$ we used $e^{(x-X)/h}=e^{-b_0}/\rho(s_h)$. Thus
$1/2\leq|a|\leq2$ for small $h$. We use the following classical identities for
smooth $r$ with $\|z_r\|_\infty<1/3$. In the fixed point argument the smaller
bound $\|z_r\|_\infty\leq1/4$ will hold. Every differentiation of the flux will
therefore take place away from zero.

For any smooth vector with components $A$ in the original frame we have
\begin{equation}\label{eq:piola}
 \mathcal D\cdot A=j\,\mathcal D'\cdot(j^{-1}P A).
\end{equation}
Indeed, pairing the left side with a compactly supported test $\zeta$ in $\muf$
and integrating by parts gives $-\int (\mathcal D'\zeta)^T P A\,j^{-1}\dmu$. A
second integration by parts proves the identity. This proof also applies on
overlapping sheets of the immersion, since both integrals have the same domain
in $M$ or its extension.

Put
\begin{equation}\label{eq:normalized}
 \begin{split}
 W(r)&=\frac{\gamma}{j}P J(a+z_r),\\
 \PP_h(r)&=\frac{(p-1)e_1\cdot W(r)+h\mathcal D'\cdot W(r)}
                    {\kappa_p\gamma}.
 \end{split}
\end{equation}
From \eqref{eq:relative} the original flux is $h^{1-p}e^{(p-1)X/h}\gamma
J(a+z_r)$. Formula \eqref{eq:piola} and $\mathcal D'X=e_1$ give
\[
 \mathcal D\cdot(\gamma J(\mathcal D u))=
  j h^{-p}e^{(p-1)X/h}\kappa_p\gamma\,\PP_h(r).
\]
It follows that $\PP_h(r)=0$ is exactly the desired equation. Comparing with
\eqref{eq:residual} at $r=0$ gives
\begin{equation}\label{eq:Pzero}
 \PP_h(0)=\frac{e^{(p-1)(x-X)/h}}{\kappa_p j}
               [\EE_h(V_h)]_h=O_{\rm sc}(h^{N+1}).
\end{equation}
Indeed $(x-X)/h=-b_0-\log\rho(s_h)$ is bounded with all scaled derivatives. The
binomial formula following \eqref{eq:adapt} applies to the residual in
\eqref{eq:approx1}. This gives the order in \eqref{eq:Pzero} without
differentiating an unscaled oscillatory error.

\subsection{Linearization of the correction equation}
Define
\[
 B_h=\frac1{\kappa_p j}P DJ(a)P^T .
\]
By \eqref{eq:relative}, the leading matrix in $DJ(a)$ is
\[
 A_0=I+(p-2)\bmat{c\\t}(c,t)
    =\begin{pmatrix}1+(p-2)c^2&(p-2)ct\\(p-2)ct&d\end{pmatrix}.
\]
Its determinant is $p-1$. The first row of $P_0$ in \eqref{eq:P} cancels the
off-diagonal entry of $A_0$ by subtracting $(A_0)_{12}/d$ times the second row.
The upper diagonal entry after congruence is $\det A_0/d$, and the lower one is
$(\kappa_p/d)^2d$. Thus
\begin{equation}\label{eq:matrix}
 P_0 A_0 P_0^T=\frac{p-1}{d}I=\kappa_p\det(P_0) I,
 \qquad B_h=I+h E_h,\qquad E_h=O_{\rm sc}(1).
\end{equation}
For the last two assertions write $e=(c,t)^T$. Then
\[
 DJ(a)-DJ(e)=\int_0^1 D^2J(e+\lambda(a-e))[a-e,\,\cdot\,]\,d\lambda .
\]
All intermediate points have length at least $1/2$ for small $h$ since
$a-e=O_{\rm sc}(h)$. In each scaled derivative of the integral there is still a
factor $a-e$ or one of its scaled derivatives. This gives $O_{\rm sc}(h)$, and
replacing $P,j$ by $P_0,\det P_0$ costs the same amount by \eqref{eq:P}. This
proves \eqref{eq:matrix} including its differentiated bounds.

Differentiate \eqref{eq:normalized} at zero and write $D\PP_h(0)=h^2 L_h$. Directly,
\begin{equation}\label{eq:Lexact}
 h^2 L_h r=(p-1)e_1\cdot B_h(e_1r+h\mathcal D'r)
  +h\gamma^{-1}\mathcal D'\cdot\big(\gamma B_h(e_1r+h\mathcal D'r)\big).
\end{equation}
For $B_h=I$ and $\gamma$ constant, the terms are
$(p-1)r+(p-1)h\X r+h\X r+h^2(\X^2+\Y^2)r$. Accordingly put
\begin{equation}\label{eq:Q}
 Q_h=\X^2+\Y^2+\frac{p}{h}\X+\frac{p-1}{h^2}.
\end{equation}
Writing $\partial'_1=\X$, $\partial'_2=\Y$ gives
\begin{equation}\label{eq:perturb}
 L_h-Q_h=\delta^{ij}\partial'_i\partial'_j+\beta^i\partial'_i+c_0,
 \qquad \delta^{ij}=O_{\rm sc}(h),\quad
 \beta^i=O_{\rm sc}(1),\quad c_0=O_{\rm sc}(h^{-1}).
\end{equation}
Indeed the second-order coefficient difference is $h E_h$. The first-order terms
contain $E_h$, $h\partial'_i E_h$ or bounded multiples of
$\partial'_i\log\gamma$. The latter are $O_{\rm sc}(1)$ since the unscaled
original derivatives of $\log\gamma$ are smooth and $P^{-1}=O_{\rm sc}(1)$. The
zeroth-order terms contain at worst $h^{-1}E_h$, $\partial'_i E_h$ or
$h^{-1}\partial'_i\log\gamma$ times bounded factors. By \eqref{eq:adjfields},
forming the formal adjoint differentiates $\delta^{ij}$ at most twice and
$\beta^i$ at most once. The bounds in \eqref{eq:perturb} therefore hold for
$L_h^*-Q_h^*$ as well.

For clarity, put $l_i=\partial'_i\log\gamma$, $B=B_h$ and sum repeated indices
from one to two. Expanding the divergence in \eqref{eq:Lexact} before
conjugating gives the exact coefficients
\begin{align*}
 \delta^{ij}&=B_{ij}-I_{ij},\\
 \beta^j&=p h^{-1}(B_{1j}-I_{1j})+\partial'_iB_{ij}+l_i B_{ij},\\
 c_0&=(p-1)h^{-2}(B_{11}-1)+h^{-1}(\partial'_iB_{i1}+l_i B_{i1}).
\end{align*}
The two contributions to the factor $p$ are $p-1$ from the first row and $1$
from differentiating $B e_1r$ in the divergence. Symmetry of $B$ identifies the
row and column. The formal adjoint of the perturbation is
\[
 \delta^{ij}\partial'_i\partial'_j+
 (2\partial'_i\delta^{ij}-\beta^j)\partial'_j+
 \partial'_i\partial'_j\delta^{ij}-\partial'_j\beta^j+c_0 .
\]
In particular the term with two derivatives on $\delta^{ij}$ is bounded by
$Ch^{-1}$. Estimating it by the size of two ordinary derivatives of an arbitrary
bounded oscillatory function would lose an additional power of $h$. The
improvement is exactly the factor $h$ gained in \eqref{eq:matrix}.

Two different smallness statements enter the argument. The coefficients of
$h^2(L_h^*-Q_h^*)$, with derivatives written as $h\partial'_i$, are $O(h)$.
The inverse estimate for the principal operator below loses one power of
$h$. The small coefficient alone therefore gives no contraction. The
additional parameter $L$ in the next proof permits absorption of this
error before we remove the conjugating weight.

\subsection{A uniform estimate for the adjoint}
The principal part of the error in \eqref{eq:perturb} contains two derivatives.
To absorb it we need an estimate which controls the second derivatives as well
as the $L^2$ norm of a test function. For an integer $k\geq0$ and a domain $O$
in \eqref{eq:nest} put
\[
 \|v\|_{H_h^k(O)}^2=\sum_{\alpha_1+\alpha_2\leq k}
 \|(hD_x)^{\alpha_1}(hD_y)^{\alpha_2}v\|_{L^2(O,\muf)}^2 .
\]
Replacing the fields by $\X,\Y$ and $\muf$ by $\dmu$ gives a uniformly
equivalent norm. Indeed $h\mathcal D'=P^{-T}h\mathcal D$ and $h\mathcal D=P^T
h\mathcal D'$. Repeated use of either identity writes each product of $k$ fields
as a sum of products of at most $k$ of the other fields, with coefficients
formed from scaled derivatives of $P^{\pm1}$. These are bounded and $j$ is
bounded above and below by positive constants independent of $h$. In this
subsection $\|\cdot\|_2$ uses $\dmu$ on $D$.

\begin{lemma}\label{lem:adj}
There exist $h_0>0$ and $C>0$ such that
\begin{equation}\label{eq:adj}
 \|v\|_2\leq Ch\|L_h^*v\|_2,\qquad v\in C_c^\infty(D),\quad 0<h<h_0 .
\end{equation}
The boundary of $D$ is independent of $h$.
\end{lemma}
\begin{proof}
Put $\tau=h^{-1}$. We treat $Q_h$ and its formal adjoint at the same time by
taking $\epsilon=1,-1$, respectively. The two operators are
\[
 Q_{h,\epsilon}=(\X+\epsilon p\tau/2)^2+\Y^2
                         -(p-2)^2\tau^2/4 .
\]
Choose $T_0\geq1$ such that $|X|\leq T_0$ on $D$ for all small $h$. For $L\geq1$
put $\psi=LX^2/2$, $a_L=\epsilon p\tau/2-LX$. We impose $hLT_0\leq p/4$ and
$hL\leq1$. In particular $|a_L|\geq p\tau/4$. Since $\Y X=0$ and $\X X=1$,
\begin{align*}
 e^\psi Q_{h,\epsilon}e^{-\psi}&=S+K,\\
 S&=\X^2+\Y^2+a_L^2-(p-2)^2\tau^2/4,\qquad K=2a_L\X-L .
\end{align*}
The operator $S$ is symmetric and $K$ is skew-symmetric on compactly supported
tests by \eqref{eq:adjfields} and $\X a_L=-L$. The relations $\Y a_L=0$,
$[\X,\Y]=0$ make all terms from $\Y^2$ commute with $K$. For any smooth
multiplier $a$, $[\X^2,a]=2(\X a)\X+(\X^2a)$ and
$[a^2,a\X]=-2a^2(\X a)$. Taking $a=a_L$ gives
\[
 [\X^2,2a_L\X]=-4L\X^2,\qquad [a_L^2,2a_L\X]=4La_L^2.
\]
The mixed term is $2\operatorname{Re}\langle Sv,Kv\rangle=\langle
[S,K]v,v\rangle$ with $[S,K]=SK-KS$. In particular the contribution of $-4L\X^2$
is positive after integration by parts. Expanding the square gives
\begin{equation}\label{eq:comm}
 \|(S+K)v\|_2^2
  =\|Sv\|_2^2+\|Kv\|_2^2+4L\|\X v\|_2^2+4L\|a_Lv\|_2^2 .
\end{equation}
In particular, with $A_v=\|(S+K)v\|_2$,
\begin{equation}\label{eq:zerofirst}
 \tau\|v\|_2+\|\X v\|_2\leq C L^{-1/2}A_v,\qquad \|Sv\|_2\leq A_v .
\end{equation}

We give a direct second-derivative estimate on the surface. Set
$\Delta'=\X^2+\Y^2$. Since $\sup |a_L|\leq C_p\tau$,
\[
 \|\Delta' v\|_2\leq A_v+C_p\tau^2\|v\|_2.
\]
Two integrations by parts, using the commutation of the fields, give
\begin{align*}
 \|\X v\|_2^2+\|\Y v\|_2^2&=-\langle\Delta'v,v\rangle,\\
 \|\X^2v\|_2^2+2\|\X\Y v\|_2^2+\|\Y^2v\|_2^2&=\|\Delta'v\|_2^2 .
\end{align*}
Indeed $\langle\X^2 v,\Y^2 v\rangle=\langle\Y\X v,\X\Y v\rangle$. The second
identity controls the second derivatives after multiplication by $h^4$. For the
first derivatives we have
\[
 h^2(\|\X v\|_2^2+\|\Y v\|_2^2)
 \leq h^2\|\Delta'v\|_2\|v\|_2
 \leq \tfrac12 h^4\|\Delta'v\|_2^2+\tfrac12\|v\|_2^2 .
\]
Using $h\tau=1$ and the equivalence of norms gives
\begin{equation}\label{eq:H2}
 \|v\|_{H_h^2(D)}\leq C\big(h^2 A_v+\|v\|_2\big).
\end{equation}
This calculation uses no integration over the planar image and no coordinate cutoffs.

Take $\epsilon=-1$. Set $T_i=h\partial'_i$, $d_i=hLX\delta_{i1}$, where
$\delta_{i1}$ is the Kronecker symbol. With coefficients placed on the left,
$h^2(L_h^*-Q_h^*)$ is a sum of terms $r_\alpha T^\alpha$, $|\alpha|\leq2$, each
with $\|r_\alpha\|_\infty\leq Ch$ by \eqref{eq:perturb} and its adjoint
expansion. Conjugation replaces $T_i$ by $T_i-d_i$. In particular,
\[
 (T_i-d_i)(T_j-d_j)v
  =T_iT_jv-d_iT_jv-d_jT_iv+(d_i d_j-T_i d_j)v .
\]
Here $|d_i|\leq hLT_0$ and $T_i d_j=h^2 L\delta_{i1}\delta_{j1}$. Both bounds
are uniform in $L,h$ under the imposed restrictions. Dividing by $h^2$ gives
\begin{align*}
 \|e^\psi(L_h^*-Q_h^*)e^{-\psi}v\|_2
 &\leq Ch^{-1}\|v\|_{H_h^2(D)}\\
 &\leq C(h+L^{-1/2})\|e^\psi Q_h^*e^{-\psi}v\|_2
\end{align*}
by \eqref{eq:zerofirst} and \eqref{eq:H2}, with $C$ independent of $L,h$ under
the imposed conditions. Fix $L$ so large that $CL^{-1/2}<1/4$. With $L$ fixed,
choose $h_0$ to satisfy the conditions and $Ch_0<1/4$. Then
\[
 \tfrac12 A_v\leq\|e^\psi L_h^*e^{-\psi}v\|_2,\qquad
 \|v\|_{H_h^2(D)}
 \leq C(h^2+hL^{-1/2})\|e^\psi L_h^*e^{-\psi}v\|_2 .
\]
The second bound follows from \eqref{eq:zerofirst} and \eqref{eq:H2}.
For the fixed $L$, the multipliers $e^{\pm\psi}$ and their first two
scaled derivatives are bounded uniformly in $h$. This follows immediately
from $\X X=1$, $\Y X=0$ and $|X|\leq T_0$. Substitution of $v=e^\psi w$
now gives $\|w\|_{H_h^2(D)}\leq C_Lh\|L_h^*w\|_2$ for compactly supported
$w$. In particular \eqref{eq:adj} holds. The constant may grow with $L$,
which is why the absorption precedes this last substitution.
\end{proof}

\subsection{A right inverse on a fixed domain}
The aim is to find one solution on a neighborhood of $M$. Its trace on $\bd$
will be chosen afterwards. We may therefore use compactly supported tests in $D$
and restrict the resulting solution to the smaller domain $D_1$. The strict
inclusion $\overline D_1\subset D$ is important in the regularity argument.
\begin{lemma}\label{lem:rightinv}
For small $h$ there is a real linear right inverse $R_h:H^2(D_1)\to H^4(D_1)$ of
$h^2 L_h$ satisfying
\begin{equation}\label{eq:rightinv}
 \|R_h f\|_{H_h^4(D_1)}\leq C h^{-1}\|f\|_{H_h^2(D_1)} .
\end{equation}
\end{lemma}
\begin{proof}
Let $\mathscr H_h=L^2(D,\dmu;\R)$ and
$\mathscr Z_h=\overline{L_h^* C_c^\infty(D;\R)}^{\,\mathscr H_h}$.
For $F\in\mathscr H_h$ define $\ell_F(L_h^*v)=\langle F,v\rangle$.
By Lemma~\ref{lem:adj} a test with $L_h^*v=0$ vanishes, and
\[
 |\ell_F(L_h^*v)|\leq Ch\|F\|_2\|L_h^*v\|_2 .
\]
Extend by continuity to $\mathscr Z_h$ and by zero to its orthogonal
complement. The Riesz representative $w=T_h F$ belongs to $\mathscr Z_h$.
This fixed choice of complement gives the same selection for every $F$.
Uniqueness of the representative implies real linearity of $T_h$, and
$\langle T_hF,L_h^*v\rangle=\langle F,v\rangle$ gives
\begin{equation}\label{eq:L2inv}
 L_hw=F\quad\text{in }D,\qquad \|w\|_{L^2(D,\dmu)}\leq Ch\|F\|_2 .
\end{equation}
The equality is distributional. In a
fixed coordinate chart with $\dmu=j\,dx\,dy$, the test identity is the usual
coordinate distributional equation. Indeed the adjoint in the density is
$j^{-1}L_h^{\,t}j$, with $t$ the Lebesgue formal transpose. Taking $v=\eta/j$
for a compactly supported coordinate test $\eta$ gives the claim. At this point
$w$ has only been constructed in $L^2$.

For $f\in H^2(D_1)$ take a fixed linear extension $F=Ef$ to $D$, bounded in the
unscaled norms of orders zero, one and two. Such an extension follows by using
smooth boundary flattening, reflection and fixed cutoffs. For example on the
negative side of a half-space one can use $3f(x,-t)-2f(x,-2t)$ for $t<0$, in a
sufficiently narrow strip, matching the value and the first normal derivative at
zero. Multiplying the bounds at order $l$ by $h^l$ and summing gives
$\|F\|_{H_h^2(D)}\leq C\|f\|_{H_h^2(D_1)}$.

\smallskip
\noindent\emph{Rescaling on the original surface.}
Use finitely many relatively compact subcharts of the original $(x,y)$
coordinates covering $\overline D_1$, with the larger charts contained in $D$.
For small $h$, lattices of mesh $h$ in the larger charts give a cover by balls
of radius $h$ whose doubles remain in the charts and have bounded overlap.
Retain only balls meeting the chosen subcharts. Each chart is used on its own
sheet. There is no need for a uniform injectivity radius for the varying map
$(X,Y)$.

In one such ball use $\zeta=((x,y)-(x(q_0),y(q_0)))/h$. Write $W=\widehat w$ and
$H=h^2\widehat F$, with hats denoting this change of scale. Let $B_r$ denote the
concentric ball of radius $r$ in the $\zeta$ variables. Equations
\eqref{eq:prime} and \eqref{eq:Lexact} give in distributions on $B_2$
\[
 \partial_i(A^{ij}\partial_j W)+b^j\partial_j W+c_*W=H,\qquad
 A=\widehat{P^{-1}B_h P^{-T}}
   =\widehat{\frac{DJ(a)}{\kappa_p j}} .
\]
Here $\partial_i=\partial_{\zeta_i}$ and repeated indices are summed. For
clarity set $C=\widehat{P^{-T}}$, $B=\widehat B_h$, $g_0=\widehat\gamma$. Before
collecting terms the rescaled left side is
\[
 (p-1)e_1^T B(e_1W+C\nabla_\zeta W)
 +g_0^{-1}C_{ik}\partial_k\!\left(g_0 B_{ij}
       \big((e_1)_j W+C_{jl}\partial_lW\big)\right).
\]
Thus the coefficient of $\partial_k\partial_lW$ is $(C^T B C)_{kl}$. Moving this
matrix inside the divergence subtracts $(\partial_k A^{kl})\partial_l W$ from
the remaining terms. All coefficients have bounds in each fixed $C^k(B_2)$
independent of $h$ and the center. This follows from the scaled coefficient
bounds, including those on $\gamma^{\pm1}$. The eigenvalues of $DJ(a)$ are
$|a|^{p-2}$ and $(p-1)|a|^{p-2}$. Thus $A$ is uniformly elliptic for our fixed
$p$.

\smallskip
\noindent\emph{From a distributional solution to a weak solution.}
We prove the first derivative estimate before invoking weak solution regularity.
The equation can be written
\[
 \operatorname{div}(A\nabla W)=H_0+\operatorname{div}G,\qquad
 G=-bW,\qquad H_0=H+(\operatorname{div}b-c_*)W .
\]
Both right-hand factors $G,H_0$ belong to $L^2(B_2)$ with norms bounded by
$C(\|W\|_{L^2(B_2)}+\|H\|_{L^2(B_2)})$. Let $\rho_\epsilon$ be a smooth
nonnegative mollifier of mass one supported in $B_\epsilon$, $0<\epsilon<1/8$,
obtained by dilation of a fixed kernel. Use a subscript $\epsilon$ for
convolution on $B_{7/4}$. Define
\[
 E^i_\epsilon=A^{ij}\partial_j W_\epsilon
                    -(A^{ij}\partial_j W)*\rho_\epsilon .
\]
For $z\in B_{7/4}$, integration by parts in the sense of distributions gives
\begin{align*}
 E^i_\epsilon(z)
 &=\int_{B_2}(A^{ij}(z)-A^{ij}(y))
       (\partial_j\rho_\epsilon)(z-y)W(y)\,dy\\
 &\quad+\int_{B_2}(\partial_j A^{ij})(y)\rho_\epsilon(z-y)W(y)\,dy .
\end{align*}
The sign in the second term comes from transferring the derivative of $W$ to the
product of $A^{ij}$ and the kernel. The first kernel is bounded in absolute
value by $C|z-y||\nabla\rho_\epsilon(z-y)|$. Its $L^1$ majorant is uniform by
scaling. Young's inequality, using zero extension of $W$ for this bound alone,
gives
\[
 \|E_\epsilon\|_{L^2(B_{7/4})}\leq C\|W\|_{L^2(B_2)} .
\]
In particular no derivative of $W$ is needed on the right. The mollified equation is
\[
 \operatorname{div}(A\nabla W_\epsilon)
   =H_{0,\epsilon}+\operatorname{div}(G_\epsilon+E_\epsilon).
\]
Choose $\eta\in C_c^\infty(B_{7/4})$, $0\leq\eta\leq1$, identically one on
$B_{3/2}$. Test with $\eta^2 W_\epsilon$. Writing $\lambda_*>0$ for a uniform
ellipticity constant and using norms on $B_{7/4}$, we obtain
\begin{align*}
 \lambda_*\|\eta\nabla W_\epsilon\|_2^2
 &\leq 2\|A\|_\infty\|\eta\nabla W_\epsilon\|_2
                            \|W_\epsilon\nabla\eta\|_2
         +\|H_{0,\epsilon}\|_2\|W_\epsilon\|_2\\
 &\quad+\|G_\epsilon+E_\epsilon\|_2
    \big(\|\eta\nabla W_\epsilon\|_2+2\|W_\epsilon\nabla\eta\|_2\big).
\end{align*}
Absorb half the left side by Young's inequality. As $\epsilon\to0$,
$W_\epsilon\to W$ in $L^2(B_{3/2})$, and a subsequence converges weakly in
$H^1(B_{3/2})$. Lower semicontinuity gives
\[
 \|W\|_{H^1(B_{3/2})}\leq C\big(\|W\|_{L^2(B_2)}+\|H\|_{L^2(B_2)}\big).
\]
The original distributional equation now holds in the weak $H^1$ sense.

\smallskip
\noindent\emph{Higher derivatives and summation.}
Apply the interior estimates of~\cite[Theorems~8.8 and~8.10]{GT} on nested balls
of radii $3/2,4/3,7/6,1$. First $H\in L^2$ gives $H^2$ on $B_{4/3}$. On
differentiating once, the commutators contain at most two derivatives of $W$
multiplied by bounded coefficient derivatives. Applying the $H^2$ estimate to
each first derivative gives $H^3$ on $B_{7/6}$. The commutators for two
differentiations involve at most three derivatives of $W$. A final application
to the second derivatives gives
\[
 \|W\|_{H^4(B_1)}\leq C\left(h^2\|\widehat F\|_{H^2(B_2)}
                                  +\|W\|_{L^2(B_2)}\right).
\]
Each differentiation here is distributional, with the function to which the
estimate is applied already in $H^1$ on the preceding ball. Constants are
uniform by the coefficient bounds and the fixed gaps in the radii. Square this
estimate and multiply by $h^2$ since $dx\,dy=h^2d\zeta$. Derivatives in $\zeta$
correspond to $hD_x,hD_y$ and $j$ is bounded above and below. Summation using
bounded overlap gives
\[
 \|w\|_{H_h^4(D_1)}
 \leq C\left(h^2\|F\|_{H_h^2(D)}+\|w\|_{L^2(D,\dmu)}\right)
 \leq Ch\|f\|_{H_h^2(D_1)} .
\]
In terms of the extension and solution operators, the required map is
\[
 R_h f=h^{-2}(T_hEf)|_{D_1}=h^{-2}w|_{D_1}.
\]
Then $h^2L_h R_h f=F|_{D_1}=f$ in distributions,
hence in $H^2(D_1)$, and multiplication of the last bound by $h^{-2}$ gives
\eqref{eq:rightinv}. Extension, the Hilbert space construction and restriction
are linear. At every iteration the input and output live on $D_1$. No trace
condition is imposed on $R_h f$.
\end{proof}

\subsection{Nonlinear estimates and the fixed point}
On $D_1$ we use the normalized norms
\[
 |v|_{k,h}=h^{-1}\|v\|_{H_h^k(D_1)} .
\]
The normalization is specific to dimension two. Under the change of scale
$q=q_0+h\zeta$ in a chart, area contributes a factor $h^2$ and each scaled
derivative becomes an ordinary derivative in $\zeta$. Thus $|v|_{k,h}^2$ is
comparable to the sum of the squared $H^k$ norms on rescaled boxes with bounded
overlap.

\begin{lemma}\label{lem:nonlinear}
There are constants $\delta,C>0$ independent of small $h$ such that the remainder
\[
 N_h(r)=\PP_h(r)-\PP_h(0)-h^2L_hr
\]
satisfies, for $|r|_{4,h},|v|_{4,h}\leq\delta$,
\begin{equation}\label{eq:nonlinear}
 |N_h(r)-N_h(v)|_{2,h}
 \leq C\big(|r|_{4,h}+|v|_{4,h}\big)|r-v|_{4,h}.
\end{equation}
\end{lemma}
\begin{proof}
For the composition estimate we follow~\cite[Appendix~A]{Col}. The constant
function $1$ already has
$|1|_{k,h}=h^{-1}\operatorname{Vol}_{g_\circ}(D_1)^{1/2}$. Estimating a
coefficient in the global normalized norm would therefore lose a power of $h$.
We use a local multiplier estimate instead.

In a finite collection of fixed coordinate patches covering $\overline D_1$, use
boundary flattening where needed. Use smaller relatively compact patches for the
centers so enlargements stay within the charts. In a flattened chart with normal
coordinate $t\geq0$, cover $0\leq t<3h$ by half-boxes centered at $t=0$ of
half-width and height $3h$, enlarged to $5h$. The tangential mesh is $h$. For
$t\geq3h$ use a mesh $h$ starting at $t=3h$ and boxes of half-width $h$ enlarged
to $2h$ in each direction. These enlarged boxes remain inside the half-space.
Use the same full boxes in interior charts. This gives bounded overlap and only
finitely many rescaled shapes, with no arbitrarily thin portions near the
boundary. All changes of fixed charts, inverse changes and Jacobians have
bounded derivatives of the required orders on the chosen patches. Write
$\widehat f_\ell$ for $f$ in the rescaled box $U_\ell$ with coordinates
$\zeta=(q-q_\ell)/h$, using the local coordinate vector for $q$. We distinguish
smaller covering boxes $U_\ell^-$ from the enlarged boxes. The chain rule and
bounded overlap yield, for $0\leq k\leq4$,
\begin{equation}\label{eq:cover}
 |f|_{k,h}^2\leq C\sum_\ell\|\widehat f_\ell\|_{H^k(U_\ell^-)}^2,\qquad
 \sum_\ell\|\widehat f_\ell\|_{H^k(U_\ell)}^2\leq C|f|_{k,h}^2 .
\end{equation}
Indeed a derivative in $\zeta$ introduces $h$ times a chart derivative. The
volume element is comparable to $h^2\,d\zeta$. A derivative falling on a fixed
transition coefficient produces a bounded coefficient with one additional $h$.
In the reverse direction use the inverse chart. Summation counts any given point
only a bounded number of times. These estimates also apply to vector components.

On each rescaled box in dimension two,
\[
 H^2\hookrightarrow L^\infty,\qquad
 H^3\hookrightarrow W^{1,\infty},\qquad H^1\hookrightarrow L^4 .
\]
For the $H^2$ product inequality the term with two first derivatives is
estimated in $L^4\cdot L^4$. For a third derivative of a product the split $2+1$
uses $L^2\cdot L^\infty$, and the split $3+0$ uses the same pair. The estimates
are uniform on boxes and half-boxes by the usual Sobolev extension across the
flat face. Explicitly, in a narrow strip on the reflected side one can use
$\sum_{j=1}^4c_j f(x,-jt)$ where $\sum_j c_j(-j)^l=1$ for $0\leq l\leq3$. The
Vandermonde matrix is invertible, and the matching traces of derivatives through
order three give bounded extension through order four after fixed cutoffs
supported where all reflected arguments lie in the box. Together with
\eqref{eq:cover}, the local product bounds give, for $k=2,3$,
\begin{equation}\label{eq:mult}
 |Af|_{k,h}\leq C\left(\sup_\ell\|\widehat A_\ell\|_{H^k(U_\ell)}\right)|f|_{k,h}.
\end{equation}
In particular a family with bounded scaled derivatives is a uniform multiplier.
For $A$ also in the normalized space the supremum is bounded by $C|A|_{k,h}$.
Equations \eqref{eq:prime} and \eqref{eq:relative} now imply
\[
 \|r\|_\infty+\|h\mathcal D' r\|_\infty\leq C|r|_{4,h},\qquad
 |z_r|_{3,h}\leq C|r|_{4,h}.
\]

Choose $\delta$ so small that $|z_r|,|z_v|\leq1/4$ pointwise. Since $1/2\leq
|a|\leq 2$, all segments below lie in the annulus $1/4\leq|\xi|\leq3$. Define
$\mathcal R(a,z)=J(a+z)-J(a)-DJ(a)z$. Integrating first along the segment from
$z_v$ to $z_r$, then from $0$ to $z(t)$, gives
\begin{align*}
 \mathcal R(a,z_r)-\mathcal R(a,z_v)
 &=\int_0^1\!\!\int_0^1
 D^2J(a+\theta z(t))[z(t),z_r-z_v]\,d\theta\,dt,\\
 z(t)&=z_v+t(z_r-z_v).
\end{align*}
For use in \eqref{eq:mult} let $A=D^2J(a+\theta z(t))$. On a rescaled box write
$b=\widehat a+\theta\widehat {z(t)}$. The $H^3$ norm of $b$ on that box is
uniformly bounded, since the first summand is bounded in the scaled $C^3$ norm
and the second is controlled by \eqref{eq:cover}. For $F=D^2J$ and any
component, the terms of positive order in $F(b)$ have the following types, with
permutations of the derivative indices understood,
\begin{align*}
 D(F(b))&=F'(b)Db,\\
 D^2(F(b))&=F''(b)[Db,Db]+F'(b)D^2b,\\
 D^3(F(b))&=F'''(b)[Db,Db,Db]
       +\sum_{\rm perm}F''(b)[D^2b,Db]+F'(b)D^3b .
\end{align*}
Here $D$ is differentiation on the rescaled box and the sum has three terms.
Each derivative of $F$ through order three is bounded on the annulus for the
fixed $p$. Keep any derivative of order two or three in $L^2$ and all first
derivatives in $L^\infty$. The terms of order zero and those containing only
first derivatives use the bounded volume of the box. These calculations extend
to $H^3$ by approximation, using a smooth cutoff of $F$ away from the annulus if
necessary. They prove $\sup_\ell\|\widehat A_\ell\|_{H^3(U_\ell)}\leq C$
independently of $t,\theta,h$.

Applying \eqref{eq:mult} to $A$ and then the product inequality to the two
increments gives
\[
 |\mathcal R(a,z_r)-\mathcal R(a,z_v)|_{3,h}
 \leq C(|r|_{4,h}+|v|_{4,h})|r-v|_{4,h}.
\]
The sum over boxes is taken only after a factor containing an increment has been
kept in the square-summable norm. In fact, putting
\[
 W_{\rm rem}(r)=\frac{\gamma}{j}P\,\mathcal R(a,z_r),
\]
we obtain by subtraction of \eqref{eq:Lexact} from the increment in
\eqref{eq:normalized}
\[
 \kappa_p\gamma N_h(r)=(p-1)e_1\cdot W_{\rm rem}(r)
                             +h\mathcal D'\cdot W_{\rm rem}(r).
\]
The factors $\gamma^{\pm1},j^{-1},P$ are uniform multipliers and $h\mathcal
D'\cdot$ maps the order-three norm to the order-two norm uniformly. This proves
\eqref{eq:nonlinear}. The identities extend from smooth arguments to $H^4$ by
smooth approximation at each fixed $h$. Indeed the gradients then converge
uniformly, the approximants can be kept in $\|z\|_\infty<1/3$, and the same
composition estimates apply on a slightly larger compact annulus.

Here is the summation in the quadratic estimate explicitly. Write $b_\ell=\|\widehat{z(t)}_\ell\|_{H^3(U_\ell)}$ and
$d_\ell=\|\widehat{z_r-z_v}_\ell\|_{H^3(U_\ell)}$. The squared order-three
norm of the integrand is at most
\[
 C\sum_\ell b_\ell^2d_\ell^2
 \leq C\Big(\sum_\ell b_\ell^2\Big)\Big(\sum_\ell d_\ell^2\Big)
 \leq C(|r|_{4,h}+|v|_{4,h})^2|r-v|_{4,h}^2 .
\]
Taking square roots and integrating over $t,\theta\in[0,1]$ preserves the
bound. In particular the number of boxes contributes no additional factor.

\end{proof}

\begin{proof}[Proof of Theorem~\ref{th:exist}]
Take $N=4$ in Proposition~\ref{prop:approx}. We record the powers of $h$ since
there are two losses, one from the area normalization and one from the right
inverse. Equation \eqref{eq:Pzero} gives $\|\PP_h(0)\|_{H_h^2(D_1)}\leq Ch^5$ on
the fixed domain $D_1$. Hence
\[
 |\PP_h(0)|_{2,h}\leq C h^4.
\]
On the closed ball $\mathcal B_h=\{r\in H^4(D_1):|r|_{4,h}\leq h^2\}$ define
\[
 \mathcal A_h(r)=-R_h\big(\PP_h(0)+N_h(r)\big).
\]
For small $h$ the ball is within the radius in Lemma~\ref{lem:nonlinear}.
Multiplication of \eqref{eq:rightinv} by $h^{-1}$ on both sides gives $|R_h
f|_{4,h}\leq Ch^{-1}|f|_{2,h}$. Since $N_h(0)=0$,
\begin{align*}
 |\mathcal A_h(r)|_{4,h}
 &\leq Ch^{-1}\big(h^4+|r|_{4,h}^2\big)\leq C' h^3,\\
 |\mathcal A_h(r)-\mathcal A_h(v)|_{4,h}
 &\leq Ch^{-1}\big(|r|_{4,h}+|v|_{4,h}\big)|r-v|_{4,h}
 \leq 2Ch |r-v|_{4,h}.
\end{align*}
Choose $h$ small enough that $h^2\leq\delta$, $C'h\leq1$ and $2Ch\leq1/2$, along
with the preceding smallness conditions. The norm is equivalent to the ordinary
$H^4$ norm for each such fixed $h$, so the ball is complete. The contraction
theorem gives a real fixed point $r_h$ satisfying the stronger estimate
$|r_h|_{4,h}\leq C'h^3$ by the first inequality. Apply $h^2 L_h$ to the fixed
point identity on $D_1$. Since $h^2L_h R_h$ is the identity on $H^2(D_1)$, we
get
\[
 h^2L_h r_h=-\PP_h(0)-N_h(r_h),\qquad \PP_h(r_h)=0.
\]
The second equality holds in $H^2(D_1)$. It also holds pointwise since $H^4$
embeds locally in $C^{2,\alpha}$ for $0<\alpha<1$ in dimension two and
$a+z_{r_h}$ stays away from zero. Thus the normalized flux identity applies and
\[
 u_h=U_h+e^{X/h}r_h
\]
solves \eqref{eq:flat} on $D_1$. In particular $\|z_{r_h}\|_\infty\leq
C|r_h|_{4,h}\leq Ch^3$. By \eqref{eq:relative} and $c^2+t^2=1$ we have
\[
|he^{-X/h}\mathcal D u_h|\geq1-Ch-Ch^3\geq\tfrac12
\]
after decreasing $h$ once more. Therefore
\begin{equation}\label{eq:lower}
 \inf_M |du_h|_g
 \ \geq\ \frac1{2h}\exp\left(\frac{\min_M X}{h}-\max_M\lambda\right)>0 .
\end{equation}
Only one fixed sufficiently small $h$ is needed. The lower bound may decrease as
$h\to0$. The solution is initially $H^4_{\rm loc}$, hence $C^{2,\alpha}_{\rm
loc}$ for $0<\alpha<1$. The differential is nonzero on $D_1$, so the elliptic
bootstrap in Proposition~\ref{prop:reg} gives smoothness on an open neighborhood
of $M$. The equivalence in \eqref{eq:effective}--\eqref{eq:flat} proves the
result for the original weighted metric.
\end{proof}

\begin{proof}[Proof of Theorem~\ref{th:main}]
Assume that $\Lambda_{p,g_1}=\Lambda_{p,g_2}$. Apply Theorem~\ref{th:exist} with
$g=g_1$ and $\sigma=1$. Choose a single sufficiently small $h$ for which
\eqref{eq:lower} holds, and prescribe $f_0=u_h|_{\bd}$. By uniqueness in
Proposition~\ref{prop:forward} the solution for $g_1$ with this trace is
$u_h|_M$. It is noncritical. Proposition~\ref{prop:conditional} now gives a
smooth boundary-fixing diffeomorphism $\Phi$ with $\Phi^*g_2=g_1$. Conversely,
such a diffeomorphism preserves the data by \eqref{eq:cov}.
\end{proof}

\begin{remark}
If $\gamma$ in \eqref{eq:effective} is constant, the choice $b=\theta=0$ and
$V_h=w(s)$ gives an exact solution without correction. Its differential has
length $h^{-1}e^{x/h-\lambda}\rho(y/h)$. This case also illustrates the
distinction between single-valuedness on $M$ and injectivity of $(x,y)$.
\end{remark}

\section{Prescribed backgrounds and perturbations}\label{sec:prescribed}
The preceding construction chooses a trace after the coefficients have been
specified. We now keep that trace fixed and vary the exponent, the metric and
the weight. This gives a finite set of admissible choices on compact families,
as in the Euclidean argument of~\cite[Corollary~6.3]{Col}. For a flat reference
metric we can choose the trace explicitly.

\subsection{Simultaneous variation of the metric, weight and exponent}
Fix $0<\alpha<1$. Norms on functions and tensors are defined using a fixed
smooth atlas. The positive $C^{1,\alpha}$ weights and the positive definite
$C^{1,\alpha}$ metrics form open subsets of the corresponding Banach spaces.
\begin{proposition}\label{prop:joint}
Let $p_*>1$, let $g_*$ be a smooth metric and $\sigma_*$ a smooth positive
weight. Suppose that the corresponding equation has a smooth solution $u_*$ with
$m=\inf_M |du_*|_r>0$. Put $f_*=\Tr u_*$. On a neighborhood of
$(p_*,\sigma_*,g_*)$ in the product of the spaces above, the solution
$u_{p,\sigma,g}$ with trace $f_*$ depends smoothly on the three parameters with
values in $C^{2,\alpha}(M)$. After decreasing the neighborhood one has
\begin{align}
 \|u_{p,\sigma,g}-u_*\|_{C^{2,\alpha}}
 &\leq C\big(|p-p_*|+\|\sigma-\sigma_*\|_{C^{1,\alpha}}
                      +\|g-g_*\|_{C^{1,\alpha}}\big),\label{eq:joint}\\
 \inf_M|du_{p,\sigma,g}|_r&\geq m/2 .\notag
\end{align}
\end{proposition}
\begin{proof}
Use the spaces $X_0,Y$ of Section~\ref{sec:lin} and consider
\[
 (p,\sigma,g,z)\longmapsto\NN_{p,\sigma,g}(u_*+z),\qquad z\in X_0 .
\]
Restrict the variables to a neighborhood where $|d(u_*+z)|_r\geq m/2$, the
metrics are uniformly equivalent and $\sigma$ stays positive. Writing
\[
 |d(u_*+z)|_g^{p-2}=\exp\left(\frac{p-2}{2}
        \log g^{-1}(d(u_*+z),d(u_*+z))\right)
\]
shows that composition is smooth even across $p=2$. Matrix inversion and the
square root of the determinant are smooth on positive matrices. The resulting
flux belongs to $C^{1,\alpha}$ and the divergence belongs to $Y$.

The derivative in $z$ at the reference point is \eqref{eq:Linop} with the
positive factor $\sigma_*$ inside the divergence. The same argument as in
Proposition~\ref{prop:ift} proves that it is an isomorphism. The implicit
function theorem gives the solution $z=z(p,\sigma,g)$ near zero. Its trace
vanishes and Proposition~\ref{prop:forward} identifies $u_*+z$ with the
variational solution. On a smaller convex neighborhood the derivative of the
solution map is bounded, by its continuity at the reference point. Integrating
along the segment from the reference triple proves \eqref{eq:joint}. Shrinking
once more preserves the stated minimum.
\end{proof}

\begin{corollary}\label{cor:finite}
Let $\mathcal K$ be a compact family of triples $(p,\sigma,g)$ in the product of
$(1,\infty)$ and the $C^{1,\alpha}$ spaces, consisting of smooth positive
weights and smooth metrics. There exist $m_0>0$ and finitely many functions
$f_1,\ldots,f_N\in C^\infty(\bd)$ such that for every triple in $\mathcal K$ at
least one $f_j$ has a solution satisfying $\min_M |du|_r\geq m_0$.
\end{corollary}
\begin{proof}
For each member of the family, Theorem~\ref{th:exist} supplies a smooth trace
for which the differential has a positive minimum. Proposition~\ref{prop:joint}
gives an open neighborhood on which the same trace retains at least half this
minimum. Choose a finite subcover and let $m_0$ be the least of the resulting
positive lower bounds.
\end{proof}

\subsection{A prescribed trace near a flat metric}
Use $\kappa,g_0,\ell$ as in Theorem~\ref{th:fixed}. In each local chart of the
immersion the components of $d\ell$ are the fixed vector $a$ and the metric
matrix is $G_0$. The components of $\nabla_{g_0}\ell$ are $G_0^{-1}a$ and its length is constant. Hence
\[
 \Delta_{p,g_0}\ell=0,\qquad |d\ell|_{g_0}=s_0
 \quad\text{for every }1<p<\infty .
\]
This assertion holds on all sheets of the immersion. In particular no global
inverse of $\kappa$ occurs in the prescription $f_0=\ell|_{\bd}$.

\begin{proof}[Proof of Theorem~\ref{th:fixed}]
Set $r=g_0$ in \eqref{eq:N} and $N_{p,g}(z)=\NN_{p,1,g}(\ell+z)$ for $z\in X_0$.
At $g=g_0$ and $z=0$ its $z$ derivative in an immersion chart is
\begin{equation}\label{eq:constL}
 L_p z=s_0^{p-2}\left[(G_0^{-1})^{ij}
   +(p-2)\frac{(G_0^{-1}a)^i(G_0^{-1}a)^j}{s_0^2}\right]\partial_i\partial_j z .
\end{equation}
The eigenvalues relative to $g_0$ are $s_0^{p-2}$ and $(p-1)s_0^{p-2}$. They
have uniform positive lower and finite upper bounds for $p\in I$. Each $L_p$ is
invertible by the argument of Proposition~\ref{prop:ift}. The operator family
$L_p:X_0\to Y$ is norm continuous. For fixed $q\in I$, when
$\|(L_p-L_q)L_q^{-1}\|<1/2$ a Neumann series gives
$\|L_p^{-1}\|\leq2\|L_q^{-1}\|$. Compactness implies $S_I=\sup_{p\in
I}\|L_p^{-1}\|<\infty$.

Write $\eta=\|g-g_0\|_{C^{1,\alpha}}$ and
\[
 N_{p,g}(z)=R_{p,g}+L_p z+Q_{p,g}(z),\qquad R_{p,g}=N_{p,g}(0).
\]
After shrinking the neighborhoods in Proposition~\ref{prop:joint}, choose
$r_0>0$ so that $\|z\|_{C^{2,\alpha}}\leq r_0$ implies $|d(\ell+z)|_{g_0}\geq
s_0/2$. For $p\in I$, small $\eta$ and $r_0$ sufficiently small, the smoothness
estimates of Proposition~\ref{prop:joint} are uniform, by compactness of
$I\times\{g_0\}\times\{0\}$ and continuity of the first two derivatives. In the
following bounds $\|\cdot\|$ on the input denotes the $C^{2,\alpha}$ norm. Since
$N_{p,g_0}(0)=0$, integration in the metric variable gives
\[
 \|R_{p,g}\|_Y\leq K_0\eta,\qquad
 \|D_z N_{p,g}(z)-L_p\|_{X_0\to Y}\leq K_1(\eta+\|z\|).
\]
Integrating the second estimate on the segment from $w$ to $z$ yields
\begin{equation}\label{eq:lip}
 \|Q_{p,g}(z)-Q_{p,g}(w)\|_Y
 \leq K_1(\eta+\|z\|+\|w\|)\|z-w\|.
\end{equation}
As $Q_{p,g}(0)=0$, this also bounds the remainder by $K_1(\eta\|z\|+\|z\|^2)$.

Put $R=2S_I K_0\eta$ and choose $\eps_I$ so small that $R<r_0$ and $S_I
K_1(\eta+2R)<1/2$ when $\eta<\eps_I$. The map
$z\mapsto -L_p^{-1}(R_{p,g}+Q_{p,g}(z))$
has norm at most $R/2+S_I K_1(\eta+R)R\leq R$ on the ball of radius $R$.
Equation \eqref{eq:lip} makes it a contraction there. Its fixed point gives the
solution $\ell+z$ by strict convexity. The bound by $R$ and the choice of $r_0$
prove \eqref{eq:fixed}.
\end{proof}

\subsection{Derivatives with respect to the metric and exponent}
When $G_0=I$ and $a=e_1$, write $G_\tau=I+\tau k+O(\tau^2)$ and $u_\tau=x+\tau
W+O(\tau^2)$ for fixed $p$ and fixed trace. The remainders are taken in
$C^{1,\alpha}$ and $C^{2,\alpha}$, respectively. The previous result and the
implicit function theorem justify this expansion for a smooth metric path. Then
$W|_{\bd}=0$ and
\[
 G_\tau^{-1}=I-\tau k+O(\tau^2),\enspace
 \sqrt{\det G_\tau}=1+\tfrac{\tau}{2}\tr k+O(\tau^2),\enspace
 |du_\tau|_{g_\tau}^2=1+\tau(2D_x W-k_{11})+O(\tau^2).
\]
Differentiating the product of the three factors in the flux at $\tau=0$ gives
\[
 \mathcal DW+(p-2)(D_xW)e_1
       +\tfrac12(\tr k)e_1-\tfrac{p-2}{2}k_{11}e_1-ke_1.
\]
Its divergence vanishes. Thus
\begin{equation}\label{eq:metricvar}
 \begin{cases}
 (p-1)D_x^2 W+D_y^2 W=\dfrac{p-1}{2}D_xk_{11}
                 -\dfrac12D_x k_{22}+D_yk_{12}&\text{in }\inter,\\
 W=0&\text{on }\bd .
 \end{cases}
\end{equation}
The fields $D_x,D_y$ here are the fields of the specified immersion $\kappa$.

For the exponent variation, fix a smooth $g$ and take $U=x$ in
Lemma~\ref{lem:frame}. Then $\Delta_g U=e^{-2\lambda}\Delta_{g_\circ}x=0$ and
$|dU|_g=e^{-\lambda}>0$. Proposition~\ref{prop:joint} at $(2,1,g)$ with fixed
trace gives
\[
 u_p=U+(p-2)W+O((p-2)^2)\quad\text{in }C^{2,\alpha}(M).
\]
The derivative of $\exp((p-2)\log |du_p|_g)$ at $2$ is $\log|dU|_g$, since the
other term is multiplied by $p-2$. Therefore
\begin{equation}\label{eq:pvar}
 \begin{cases}
 \Delta_g W=-\Div_g\big(\log|dU|_g\,\nabla_g U\big)&\text{in }\inter,\\
 W=0&\text{on }\bd .
 \end{cases}
\end{equation}
This yields a common trace for exponents near two by a shorter argument. The
construction in Sections~\ref{sec:profile}--\ref{sec:exact} allows arbitrary
fixed exponents, with the trace chosen anew when necessary.

\subsection{The planar argument in genus zero}\label{sub:genuszero}
For comparison we give the disk construction, which supplies a second proof of
Theorem~\ref{th:exist} for genus zero. A compact oriented genus-zero surface
with $b\geq1$ boundary components is diffeomorphic to a sphere with $b$ open
disks removed. Choosing a point in a removed disk and using stereographic
projection gives a smooth planar realization $\kappa:M\to\overline\Omega$ for a
bounded smooth plane domain, possibly with holes.

Extend the transported metric and $\log\sigma$ smoothly to a neighborhood of
$\overline\Omega$, shrinking the neighborhood so that the extended metric stays
positive definite. Form the matrix $A$ from these extensions by
\eqref{eq:localA}. Choose $\chi\in C_c^\infty$ of this neighborhood with
$0\leq\chi\leq1$ and $\chi=1$ on a smaller neighborhood of $\overline\Omega$.
The matrix
\[
 \widetilde A=\chi A+(1-\chi)I
\]
extended by $I$ outside is smooth, uniformly positive definite and globally
Lipschitz. This choice ensures that the matrix represents the extended weighted
equation on both sides of every boundary component. Choose a disk $B_R$ centered
at the origin with $\overline\Omega\subset B_R$. For $i=1,2$ solve
\[
 \begin{cases}
 \Div\big((\nabla U^i\cdot\wt A\nabla U^i)^{(p-2)/2}
                   \wt A\nabla U^i\big)=0&\text{in } B_R,\\
 U^i=x^i/R&\text{on }\partial B_R .
 \end{cases}
\]
The direct method and the regularity estimates of Section~\ref{sec:forward}
apply to the matrix $\widetilde A$. The trace of $(U^1,U^2)$ maps $\partial B_R$
homeomorphically and with positive orientation onto the boundary of the convex
unit disk. The nonlinear Rad\'o theorem~\cite[Theorem~5.1(a)]{AS} gives $\det
D(U^1,U^2)>0$ in $B_R$. In particular $dU^1$ never vanishes, and its length has
a positive minimum on $\overline\Omega$.

Intersect the neighborhood where $\chi=1$ with $B_R$. There $U^1$ is
smooth by the noncritical part of Proposition~\ref{prop:reg}. Identifying $M$
with $\overline\Omega$ by $\kappa$ and adjoining the exterior collar in that
neighborhood gives the extension required in Theorem~\ref{th:exist}.

\section{Weights and the conformal obstruction}\label{sec:weights}
If both a weight and a metric are unknown, a single exponent leaves a conformal
ambiguity. We first describe this ambiguity. We then show how two different
powers, or a linear term added to one power, change what can be recovered.

\subsection{The effective metric}
For any real $\omega\in C^\infty(M)$,
\begin{equation}\label{eq:conf}
 |du|_{e^{2\omega}g}^p\,dV_{e^{2\omega}g}
      =e^{(2-p)\omega}|du|_g^p\,dV_g .
\end{equation}
When $p\neq2$ choose $\omega=(\log\sigma)/(2-p)$. For $\widehat
g=\sigma^{2/(2-p)}g$ this gives
\begin{equation}\label{eq:effectiveDN}
 E_{p,\sigma,g}(u):=\frac1p\int_M\sigma|du|_g^p\,dV_g
   =E_{p,\widehat g}(u),\qquad
 \Lambda_{p,\sigma,g}=\Lambda_{p,\widehat g}.
\end{equation}
Indeed the energy identity holds for every competitor. Uniqueness identifies the
minimizing solutions for each trace, and the first variations against any
lifting of a test trace agree. In particular the pointwise transformation
\[
 (\sigma,g)\longmapsto (e^{(p-2)\omega}\sigma,e^{2\omega}g)
\]
leaves the measurements invariant. The effective metric retains precisely the
combination that occurs in the energy.

\subsection{A boundary-fixing conformal map}
\begin{lemma}\label{lem:conf}
An orientation-preserving smooth conformal self-diffeomorphism of a connected
compact bordered Riemannian surface fixing the boundary pointwise is the
identity.
\end{lemma}
\begin{proof}
Take a boundary point, extend its metric across the boundary and choose an
oriented isothermal chart $z$. By continuity and the fixed point property the
map and its image are in this same chart after shrinking the neighborhood. In
the coordinate $\zeta$ the function
\[
 H(\zeta)=(z\circ\Phi\circ z^{-1})(\zeta)-\zeta
\]
is holomorphic on the interior side of the smooth boundary arc and has zero
trace there. Extend $H$ by zero to the exterior side in a smaller disk. For a
smooth test function supported in that disk, integration by parts for
$\partial_{\bar\zeta}$ on the interior side has no boundary term because $H$
vanishes on the arc. Thus the extension is distributionally holomorphic. It is
smooth by ellipticity, for instance by applying $\partial_\zeta$ and using the
distributional harmonic equation. The holomorphic extension vanishes on the open
exterior side, so it vanishes throughout the disk. The identity theorem for
holomorphic maps propagates equality with the identity on the connected
interior. Continuity gives equality on $M$.
\end{proof}

\begin{proof}[Proof of Theorem~\ref{th:weight}]
For $p\neq2$ the first equivalence is \eqref{eq:effectiveDN} followed by
Theorem~\ref{th:main}. If $g_1=g_2=g$, the resulting diffeomorphism satisfies
\[
 (\sigma_2\circ\Phi)^{2/(2-p)}\Phi^*g=\sigma_1^{2/(2-p)}g .
\]
It is conformal for $g$ and fixes every boundary point. Lemma~\ref{lem:conf}
gives $\Phi=\Id$, and positivity of the weights then gives $\sigma_1=\sigma_2$.

For $p=2$ the equation with known $g$ has conductivity density $C_j=\sigma_j
g^{-1}dV_g$. Theorem~\ref{th:HS} gives $\Phi^*C_2=C_1$. Since
$\det(g^{-1}dV_g)=1$, taking determinants yields
$(\sigma_2\circ\Phi)^2=\sigma_1^2$. Canceling the positive factors in the
density equation now gives
\[
 (\Phi^*g)^{-1}dV_{\Phi^*g}=g^{-1}dV_g .
\]
Inverting the two positive matrices shows $\Phi^*g=(dV_{\Phi^*g}/dV_g)g$, so
$\Phi$ is conformal. Apply Lemma~\ref{lem:conf} again.
\end{proof}

\subsection{Separating the metric and the weight at two exponents}
At one exponent the effective metric is the most that can be determined for an
unknown pair. The ambiguity disappears up to a common change of variables if two
constitutive laws with the same weight and geometry are available.

\begin{proposition}\label{prop:twop}
Let $p_1,p_2\in(1,\infty)$ be distinct. For $j=1,2$ let the smooth positive
$\sigma_j$ and the smooth metric $g_j$ be independent of the exponent. Suppose
\[
 \Lambda_{p_i,\sigma_1,g_1}=\Lambda_{p_i,\sigma_2,g_2}\qquad (i=1,2).
\]
There is a single boundary-fixing smooth diffeomorphism $\Phi$ with
\[
 \Phi^*g_2=g_1,\qquad \sigma_2\circ\Phi=\sigma_1 .
\]
Conversely these two identities imply equality at every exponent.
\end{proposition}
\begin{proof}
First suppose $p_i\neq2$ for both $i$. Theorem~\ref{th:weight} gives
diffeomorphisms $\Phi_i$ and relations
\[
 \Phi_i^*g_2=
 \left(\frac{\sigma_1}{\sigma_2\circ\Phi_i}\right)^{2/(2-p_i)}g_1 .
\]
Both $\Phi_i$ are conformal from $(M,g_1)$ to $(M,g_2)$. The composition
$\Phi_2^{-1}\circ\Phi_1$ is a conformal self-diffeomorphism of $(M,g_1)$ which
fixes the whole boundary. Lemma~\ref{lem:conf} makes it the identity. Only now
do we compare the two powers of the weight ratio, since they are evaluated at
the same point $\Phi(q)$ for $\Phi=\Phi_1=\Phi_2$. Taking logarithms gives
\[
 \left(\frac{2}{2-p_1}-\frac{2}{2-p_2}\right)
    \log\frac{\sigma_1}{\sigma_2\circ\Phi}=0 .
\]
The prefactor is nonzero. Equality of the weights in this gauge follows, and
substitution gives equality of the metrics.

If $p_1=2$, Theorem~\ref{th:HS} applied to $\sigma_j g_j^{-1}dV_{g_j}$ gives a
map $\Phi_1$. The determinant identifies $\sigma_2\circ\Phi_1=\sigma_1$.
Cancellation gives $(\Phi_1^*g_2)^{-1}dV_{\Phi_1^*g_2}=g_1^{-1}dV_{g_1}$, so
$\Phi_1^*g_2$ is a scalar multiple of $g_1$. Comparison with the conformal map
for $p_2\neq2$ gives $\Phi_1=\Phi_2$ by the same composition argument.
Substitution into the $p_2$ identity proves equality of the metrics.
Interchanging the indices covers $p_2=2$. The converse is weighted covariance.
\end{proof}

The assumption that the weight is independent of the exponent is essential for
this statement. If independent weights $\sigma^{(i)}$ are allowed, replace $g$
by $e^{2\omega}g$ and each $\sigma^{(i)}$ by $e^{(p_i-2)\omega}\sigma^{(i)}$.
The energies are unchanged simultaneously. Here we prescribe voltages
for two separate equations. We consider the different problem of measuring
a single equation with two powers in Section~\ref{sub:mixed}.

\subsection{The anisotropic matrix formulation}
For comparison with the planar formulation in~\cite{AS}, consider smooth
positive symmetric matrices $A_x$ in the different coordinate charts. Suppose a
change of positively oriented coordinates with derivative $P$ and determinant
$J$ gives
\begin{equation}\label{eq:ptrans}
 A_y=J^{-2/p}P A_x P^T .
\end{equation}
This law is forced by invariance of the nonlinear energy
$p^{-1}\int (\partial u^T A_x\partial u)^{p/2}\,dx^1dx^2$.
Indeed $\partial_xu=P^T\partial_yu$ and the volume change is $J^{-1}$. Bringing
that scalar inside the power $p/2$ gives exactly \eqref{eq:ptrans}. The flux for
this energy is the expression inside the divergence in \eqref{eq:local}.

\begin{corollary}\label{cor:aniso}
Let $p\neq2$. Two smooth positive matrix fields with law \eqref{eq:ptrans} give
the same full nonlinear boundary map if and only if they agree under a
boundary-fixing change of variables with this transformation law.
\end{corollary}
\begin{proof}
Set $G_x=(\det A_x)^{1/(2-p)}A_x^{-1}$. Since the matrices are two-dimensional,
\[
 \det A_y=J^{2-4/p}\det A_x,\qquad
 G_y=J^{(2-4/p)/(2-p)+2/p}P^{-T}G_xP^{-1}=P^{-T}G_xP^{-1}.
\]
Thus the $G_x$ form a metric. Conversely $\det G_x=(\det A_x)^{p/(2-p)}$, so
$(\det G_x)^{1/p}G_x^{-1}=A_x$. The two energies agree for every competitor, and
their weak first variations agree as well. Apply Theorem~\ref{th:main} and
convert the metric transformation back by this inverse relation.
\end{proof}
The matrix $A$ transforms with exponent $-2/p$ by
\eqref{eq:ptrans}. The linearized conductivity $C$ transforms with exponent
$-1$ by \eqref{eq:push}. One can check the distinction directly in a chart. For
$v=\partial u\neq0$, write $q=v^T A v$. The matrix of the derivative of the
nonlinear flux is
\[
 C=q^{(p-2)/2}
 \left(A+(p-2)\frac{(Av)(Av)^T}{q}\right).
\]
It follows that $Cv=(p-1)q^{(p-2)/2}Av$. Contracting with $v$ and then
substituting for $Av$ gives
\[
 q=\left(\frac{v^TCv}{p-1}\right)^{2/p},\qquad
 A=q^{-(p-2)/2}C-\frac{p-2}{(p-1)^2}q^{1-p}(Cv)(Cv)^T .
\]
The scalar $q$ here is a coordinate expression. Under \eqref{eq:ptrans} it is
multiplied by $J^{-2/p}$, while $\det C$ in Lemma~\ref{lem:algebra} is
independent of coordinates. The two reconstruction formulas agree after
conversion from $A$ to $G$.

\subsection{A linear conductivity added to a power law}\label{sub:mixed}
C\^arstea and Kar~\cite{CK} recovered the coefficients of a weighted
$p$-Laplacian perturbed by a linear conductivity in a Euclidean domain.
For a double phase equation with two distinct powers, C\^arstea and
Zimmermann~\cite{CZ} study the recovery of the coefficient of one power
when the other coefficient is fixed at one. Their reconstruction uses
small or large boundary values according to the ordering of the powers.
Here both coefficients and the surface metric may be unknown. We use
both limits to separate the two pure boundary maps and then show that
the same diffeomorphism identifies the two sets of coefficients.

Let $p\neq2$, put $r_*=\max(2,p)$, and let
$\alpha,\sigma$ be smooth strictly positive functions. Consider
\begin{equation}\label{eq:mix}
 \Div_g\big((\alpha+\sigma|du|_g^{p-2})\nabla_g u\big)=0,\qquad
 \Tr u=f,
\end{equation}
with the nonlinear flux defined by continuity at $du=0$. Let $\mathcal E^{\rm
mix}(f)$ denote the minimum over $W^{1,r_*}(M)$ functions of trace $f$ of
\[
 A(v)+B(v),\qquad
 A(v)=\tfrac12\int_M\alpha |dv|_g^2\,dV_g,\qquad
 B(v)=\tfrac1p\int_M\sigma |dv|_g^p\,dV_g .
\]
The mixed Dirichlet-to-Neumann map $\mathcal L^{\rm mix}$ is the weak flux
pairing with any lifting in this space. Explicitly it is the sum of the two
first variations evaluated at the same mixed solution. In general it is not the
sum of the two pure boundary maps, since the latter use different minimizing
functions.

\begin{lemma}\label{lem:mix}
Knowledge of $\mathcal L^{\rm mix}$ on smooth traces determines both
$\Lambda_{2,\alpha,g}$ and $\Lambda_{p,\sigma,g}$ on smooth traces.
\end{lemma}
\begin{proof}
The larger power makes the mixed energy coercive after subtraction of a trace
lift. Both energies are weakly lower semicontinuous in $W^{1,r_*}$, and strict
convexity and connectedness give a unique solution with prescribed trace. As in
Lemma~\ref{lem:energyone}, convergence of traces in $X_{r_*}$ and comparison
with the limit minimizer plus a vanishing lift give weak convergence and
convergence of the minimum values. Each energy has lower limit at least its
value on the weak limit. Because the sum converges, each separate energy
converges. Uniform convexity of the larger-power gradient norm and Poincar\'e
give strong convergence in $W^{1,r_*}$. Continuity of both fluxes follows from
the inequalities in Lemma~\ref{lem:energyone} applied at the two exponents and
the finite volume of $M$. The same tangent inequalities prove $D\mathcal E^{\rm
mix}=\mathcal L^{\rm mix}$. In particular one recovers
\begin{equation}\label{eq:mixpath}
 \mathcal E^{\rm mix}(f)=\int_0^1
       \langle\mathcal L^{\rm mix}(tf),f\rangle\,dt ,
\end{equation}
using the zero minimum at zero boundary value. This is the
averaged Dirichlet-to-Neumann identity of Corbo Esposito, Faella,
Piscitelli, Prakash and Tamburrino~\cite{CE} in the present setting.
The integration in \eqref{eq:mixpath} is essential because the two terms
have different degrees of homogeneity.

Corbo Esposito and coauthors obtained weighted power laws as limits
of nonlinear two-material problems for small Dirichlet data
in~\cite{CEsmall} and for large Dirichlet data in~\cite{CElarge}.
In \eqref{eq:mix} both powers are present at every point of $M$. This
allows us to identify the two limiting energies directly by comparison
with smooth competitors.

Fix smooth $f$. For $\lambda>0$, the substitution $u=\lambda v$ identifies the
affine trace classes and gives the two expressions
\begin{align*}
 \lambda^{-2}\mathcal E^{\rm mix}(\lambda f)
     &=\inf_{\Tr v=f}\big(A(v)+\lambda^{p-2}B(v)\big),\\
 \lambda^{-p}\mathcal E^{\rm mix}(\lambda f)
     &=\inf_{\Tr v=f}\big(\lambda^{2-p}A(v)+B(v)\big).
\end{align*}
Let $a_f$ and $b_f$ be the separate minima of $A$ and $B$ in $W^{1,2}$ and
$W^{1,p}$. The first infimum is at least $a_f$, the second at least $b_f$. For
the first expression use a smooth competitor $v_\epsilon$ of trace $f$ with
$A(v_\epsilon)\leq a_f+\epsilon$. Such competitors are obtained by subtracting a
smooth lift from the minimizer, approximating the zero-trace remainder in
$W^{1,2}$ by compactly supported smooth functions, and adding the lift back. Its
other energy is finite, with no uniform bound in $\epsilon$ required. Let
$\lambda^{p-2}\to0$ first and then $\epsilon\to0$. The same argument in
$W^{1,p}$ for the second expression proves
\begin{equation}\label{eq:mixtwolimits}
 a_f=\lim_{\lambda^{p-2}\to0}\lambda^{-2}\mathcal E^{\rm mix}(\lambda f),
 \qquad
 b_f=\lim_{\lambda^{2-p}\to0}\lambda^{-p}\mathcal E^{\rm mix}(\lambda f).
\end{equation}
For $p>2$, the first limit is taken at zero and the second at infinity. For
$p<2$ their roles are reversed. More explicitly, the first
squeeze is
\[
 0\leq\lambda^{-2}\mathcal E^{\rm mix}(\lambda f)-a_f
       \leq\epsilon+\lambda^{p-2}B(v_\epsilon).
\]
A competitor $w_\epsilon$ with $B(w_\epsilon)\leq b_f+\epsilon$ bounds
the corresponding difference for the second limit by
$\epsilon+\lambda^{2-p}A(w_\epsilon)$. We have therefore determined the two functions
$f\mapsto a_f$ and $f\mapsto b_f$ on smooth traces. For every smooth $k$,
Lemma~\ref{lem:energyone} gives
\[
 \left.\frac{d}{dt}\right|_{t=0}a_{f+tk}
     =\langle\Lambda_{2,\alpha,g}(f),k\rangle,\qquad
 \left.\frac{d}{dt}\right|_{t=0}b_{f+tk}
     =\langle\Lambda_{p,\sigma,g}(f),k\rangle .
\]
We differentiate the recovered functions after taking the limits, so no uniform
differentiability in the scaling parameter is needed.
\end{proof}

\begin{theorem}\label{th:mixedrecovery}
Let $(g_j,\alpha_j,\sigma_j)$, $j=1,2$, be smooth data as above. Equality of the
full boundary maps for \eqref{eq:mix} is equivalent to the existence of a single
smooth boundary-fixing diffeomorphism $\Phi$ satisfying
\begin{equation}\label{eq:mixgauge}
 \alpha_2\circ\Phi=\alpha_1,\qquad
 \Phi^*(\sigma_2^{2/(2-p)}g_2)=\sigma_1^{2/(2-p)}g_1 .
\end{equation}
In particular, for a known metric both coefficients are determined.
\end{theorem}
\begin{proof}
By Lemma~\ref{lem:mix} the pure maps agree at each exponent on smooth traces. By
the continuity in Lemma~\ref{lem:energyone} and density, they agree on
$H^{1/2}(\bd)$ and $X_p(\bd)$, respectively. For exponent two,
Theorem~\ref{th:HS} gives $\Phi_2$ pulling back $\alpha_2g_2^{-1}dV_{g_2}$ to
$\alpha_1g_1^{-1}dV_{g_1}$. Taking determinants gives
$\alpha_2\circ\Phi_2=\alpha_1$, and cancellation shows $\Phi_2$ is conformal
from $(M,g_1)$ to $(M,g_2)$. For exponent $p$, Theorem~\ref{th:weight} yields a
map $\Phi_p$ satisfying the second identity of \eqref{eq:mixgauge}. It too is
conformal between the same surfaces. Apply Lemma~\ref{lem:conf} to
$\Phi_2^{-1}\circ\Phi_p$ to conclude that the maps coincide.

Conversely the second identity of \eqref{eq:mixgauge} implies conformality of
$\Phi$ and equality of the pure $p$-energies after pullback for every
competitor. The quadratic energy is conformally invariant in dimension two, and
the first identity matches its weight. The mixed energies therefore agree on
corresponding competitors. Equality of their minima and the identity $D\mathcal
E^{\rm mix}=\mathcal L^{\rm mix}$ give equality of the maps. If the metric is
fixed, the common map is a boundary-fixing conformal self-map and is the
identity. Both weights then coincide.
\end{proof}
The ambiguity for an unknown metric can be exhibited explicitly. For every
smooth $\omega$ the triple $(e^{2\omega}g,\alpha,e^{(p-2)\omega}\sigma)$ gives
the same mixed energy for every competitor. For $p=2$ the two terms in
\eqref{eq:mix} would involve only the sum $\alpha+\sigma$.

\subsection{The linear exponent and the role of full data}
For an unknown unweighted metric, \eqref{eq:conf} gives
$\Lambda_{2,e^{2\omega}g}=\Lambda_{2,g}$. Choose a nonnegative nonzero smooth
$\omega$ compactly supported in $\inter$. For every $t>0$,
\[
 \vol(M,e^{2t\omega}g)=\int_M e^{2t\omega}\,dV_g>\vol(M,g).
\]
The volumes are different, so the metrics cannot be isometric. They agree near
$\bd$ and approach one another as $t\downarrow0$. In the reconstruction formula
the same obstruction appears in the exponent of the determinant. For $p\neq2$ we
have
\[
 \log s=\frac1{2(p-2)}\log\left(\frac{\det C}{p-1}\right).
\]
Even when $s$ has a uniform positive lower bound, the derivative of $\log s$
with respect to $\log\det C$ is $1/(2(p-2))$, which is unbounded as $p\to2$.

The full boundary enters our proof twice. Proposition~\ref{prop:transfer}
compares the currents on every component, and Theorem~\ref{th:HS} uses the full
linearized boundary map. The trace at which we linearize may depend on the first
metric. Once it has been chosen, we only need information near that trace in the
space of voltages.

We record what a finite difference estimate gives at this stage. Let
$\LL_1,\LL_2$ be twice continuously Fr\'echet differentiable boundary maps in
the H\"older spaces of Section~\ref{sec:lin} with $\|\LL_1-\LL_2\|\leq\eta$
pointwise on a common ball and $\|D^2\LL_j\|\leq K$ there. For any unit
direction $h$ and $t>0$ such that the segment from $f_0$ to $f_0+th$ lies in the
ball, the fundamental theorem of calculus gives
\[
 \left\|\frac{\LL_j(f_0+th)-\LL_j(f_0)}{t}-D\LL_j(f_0)[h]\right\|
 \leq t\int_0^1(1-s)K\,ds=Kt/2 .
\]
Subtracting the two difference quotients bounds the directional derivative
discrepancy by $2\eta/t+Kt$. If all such directions are allowed, the same bound
holds in operator norm. Additional estimates for the linear inverse problem and
the recovery formula would be necessary for a stability statement for the
metric.

\subsection{The first variation at one boundary value}
In higher dimensions, Lin and Lin~\cite{LinLin} prove a rigidity result
for smooth scalar weights sufficiently close to one by comparing the
derivative of the boundary map at one affine voltage with that for the
unit weight. Here we compare two surface metrics. We can choose the
voltage using the first metric alone, since the derivative in the radial
direction determines the current needed in Proposition~\ref{prop:transfer}.

Fix $p\neq 2$ and a reference metric $g_1$. Theorem~\ref{th:exist}
provides at least one trace for the following assertion.
\begin{corollary}\label{cor:der}
Let $f_0\in C^\infty(\bd)$ have a noncritical solution for $g_1$. Suppose for
every $h,k\in C^\infty(\bd)$ the limits
\[
 B_j(h,k)=\lim_{t\to0}
 \frac{\langle\Lambda_{p,g_j}(f_0+th)-\Lambda_{p,g_j}(f_0),k\rangle}{t},
 \qquad j=1,2,
\]
exist and agree. Then $\Phi^*g_2=g_1$ for a smooth boundary-fixing diffeomorphism.
\end{corollary}
\begin{proof}
Take $h=f_0$. For $|t|<1$, homogeneity gives
\[
 \Lambda_{p,g_j}((1+t)f_0)=(1+t)^{p-1}\Lambda_{p,g_j}(f_0).
\]
Hence $B_j(f_0,k)=(p-1)\langle\Lambda_{p,g_j}(f_0),k\rangle$. This identity
holds without any assumption on critical points of the second solution. Equality
for all $k$ therefore gives the same boundary current at $f_0$.
Proposition~\ref{prop:transfer} yields noncriticality for $g_2$. Now
Proposition~\ref{prop:derivative} identifies both $B_j$ with the smooth-data
pairings of the linearized maps. Their equality gives \eqref{eq:lindata} by
density. The proof from \eqref{eq:correspond} through \eqref{eq:correspondu}
gives the result.
\end{proof}
This assertion uses all boundary directions and observations at the chosen
input. If the first metric belongs to a known compact family,
Corollary~\ref{cor:finite} allows a finite list of candidate inputs for a fixed
$p$. Equality of the nonlinear maps in neighborhoods of those inputs suffices,
since at least one of them is noncritical for the first metric.

\section{Second variations of the reduced energy}\label{sec:response}
In Section~\ref{sec:lin} we differentiated the boundary map at a noncritical
solution. We now ask what one can measure from the second differences of the
scalar energy. There are two questions. Does the second variation exist in the
presence of interior critical points? If we know the second variations at a
single voltage in all directions, can we recover the metric?

For the first question we adapt the variational argument of
Colbrook~\cite[Theorem~2.1]{Col}, see also~\cite[Section~2]{Q}. In the singular
range we derive the compactness needed for the lower bound directly from the
energy. For the second question we use homogeneity, as in~\cite[Section~4]{Q}.
The argument for Theorem~\ref{th:response} in
Section~\ref{sub:currentfromenergy} can be read independently of the analysis at
critical points.

\subsection{The two variational spaces}
Fix $f\in C^\infty(\bd)$ and let $u=u_f$ be the solution for a smooth positive
weight $\sigma$ and metric $g$. For this section all covector norms, inner
products, and integrals without another metric are taken with $g$. Put
\[
 a=du,\quad R=\{q\in\inter:|a(q)|>0\},\qquad Z=\inter\setminus R.
\]
On $R$ define the positive self-adjoint endomorphism of covectors
\begin{equation}\label{eq:AA}
 A b=\sigma |a|^{p-2}\left(b+(p-2)\frac{\langle a,b\rangle}{|a|^2}a\right).
\end{equation}
It obeys $\langle Ab,c\rangle dV_g=\sigma C_{g,u}(b,c)$ with $C_{g,u}$ as in
\eqref{eq:C}. The volume density is thus included exactly once. If $p>2$, extend
$A$ by zero on $Z$. If $p<2$, we will specify what happens on $Z$ separately.

For the remainder of the variational argument let $p\neq2$. Suppose that
$\Gamma$ is a nonempty relatively open subset of $\bd$ and $|a|$ has a positive
lower bound in a collar over $\Gamma$. For $k\in C_c^\infty(\Gamma)$ let $K$ be
a smooth lift supported in this collar. It can be chosen linearly in $k$ by
extension along the collar lines and multiplication by a cutoff. When
$\Gamma=\bd$ all smooth directions are allowed. The two ranges of $p$ lead to
different spaces because $|a|^{p-2}$ vanishes in one case and becomes unbounded
in the other.

For $p>2$ the matrix $A$ is bounded but may have no positive lower bound. Define
\[
 \mathcal M=\overline{\{A^{1/2}d\phi:\phi\in W^{1,p}_0(M)\}}^{\,L^2(T^*M)},
 \qquad
 Q_f(k)=\min_{\xi\in A^{1/2}dK+\mathcal M}\|\xi\|_2^2 .
\]
The ambient Hilbert space uses $dV_g$. Its elements are covectors, and the
completion does not presuppose that each limit comes from the differential of a
global $H^1$ function.

For $1<p<2$, boundedness of $a$ gives a positive lower bound for $A$ on $R$,
while its upper bound may fail. Define
\begin{align*}
 \mathcal V&=\left\{\phi\in H^1_0(M): d\phi=0\ \text{a.e.\ on }Z,\
       \int_R\langle A d\phi,d\phi\rangle\,dV_g<\infty\right\},\\
 Q_f(k)&=\min_{v\in K+\mathcal V}\int_R\langle A dv,dv\rangle\,dV_g .
\end{align*}
Although the planar index theorem gives additional information about $Z$, the
variational proof below uses no estimate for its size.

\begin{lemma}\label{lem:formspace}
The minima are attained uniquely in the indicated spaces. They are independent
of the collar lifting. Each $Q_f$ is a nonnegative quadratic form.
\end{lemma}
\begin{proof}
For $p>2$ write $P_{\mathcal M}$ for orthogonal projection. The minimizer is
$(I-P_{\mathcal M})A^{1/2}dK$. Changing the lift by a smooth zero-trace function
leaves this vector unchanged. The vector depends linearly on $k$ when the lift
is linear.

For $p<2$ give $\mathcal V$ the inner product obtained by polarizing its energy.
The lower bound on $R$, the condition on the gradient on $Z$ and the zero trace
imply
\[
 \|\phi\|_{H^1(M)}\leq C\|A^{1/2}d\phi\|_{L^2(R)}.
\]
A Cauchy sequence converges to $\phi\in H^1_0(M)$ with $d\phi=0$ a.e.\ on $Z$.
The weighted gradients also converge in $L^2(R)$. On every compact subset of $R$
the multiplication by $A^{1/2}$ is bounded, so the limit is $A^{1/2}d\phi$
there. Exhausting $R$ proves completeness. The image
$\{A^{1/2}d\phi:\phi\in\mathcal V\}$ is therefore a closed linear subspace of
$L^2(T^*R)$, by which we mean square integrability on $R$ with the restricted
metric. Projection gives the unique minimizing increment. Differences of smooth
collar lifts have finite energy, vanish on the boundary and have differential
zero on $Z$, hence belong to $\mathcal V$. In either case the squared norm of a
linear map is a quadratic form.
\end{proof}

\subsection{A convexity estimate valid across zero}
In one fiber write $\Phi(b)=|b|^p/p$, $J(b)=|b|^{p-2}b$ with $J(0)=0$, and
\[
 D_p(b,a)=\Phi(b)-\Phi(a)-\langle J(a),b-a\rangle .
\]
The estimates needed for the upper and lower bounds are the following. All
constants depend only on $p$.
\begin{align}
 D_p(b,a)&\geq c_p^*(|a|+|b|)^{p-2}|b-a|^2,\label{eq:lowerB}\\
 D_p(a+d,a)&\leq C_p\big(|a|^{p-2}|d|^2+|d|^p\big) &&(p>2),\label{eq:bup}\\
 D_p(a+d,a)&\leq C_p |a|^{p-2}|d|^2 &&(1<p<2,\ a\neq0).\label{eq:bsing}
\end{align}
At $a=b=0$ the right side of \eqref{eq:lowerB} is defined as zero.
\begin{proof}
For $d=b-a\neq0$ the fundamental theorem of calculus on the segment gives
\[
 D_p(a+d,a)=\int_0^1(1-s)\langle DJ(a+sd)d,d\rangle\,ds .
\]
If the segment crosses zero at $s_0$, the singular factor is a multiple of
$|s-s_0|^{p-2}$, integrable since $p>1$. Splitting at $s_0$ justifies both
integrations. The eigenvalues of $DJ(z)$ are $|z|^{p-2}$ and $(p-1)|z|^{p-2}$.
For $p<2$ use $|a+sd|\leq|a|+|b|$ for the lower bound. For $p>2$ let
$m=\max(|a|,|b|)$. When $|a|=m$ use $0\leq s\leq1/4$, and when $|b|=m$ use
$3/4\leq s\leq7/8$. In either interval $|a+sd|\geq m/2$, the length is bounded
below and $1-s\geq1/8$. Since $2m\geq |a|+|b|$, this proves \eqref{eq:lowerB}.

For $p>2$ the upper bound follows from $|a+sd|\leq |a|+|d|$. For $p<2$ split
according to $|d|\leq |a|/2$ or $|d|>|a|/2$. In the first case the entire
segment stays at distance at least $|a|/2$ from zero. In the second case the
definition gives $D_p(a+d,a)\leq C|d|^p$. Since $|d|^{p-2}\leq 2^{2-p}|a|^{p-2}$
the latter bound gives \eqref{eq:bsing}.
\end{proof}

\subsection{Existence of the second variation}
\begin{theorem}\label{th:form}
Let $1<p<\infty$, $p\neq2$. Under the collar assumption above and for $k\in
C_c^\infty(\Gamma)$,
\begin{equation}\label{eq:qform}
 \lim_{t\to0}\frac{2}{t^2}
 \left(\mathsf E_{\sigma,g}(f+tk)-\mathsf E_{\sigma,g}(f)
       -t\langle\Lambda_{p,\sigma,g}(f),k\rangle\right)=Q_f(k).
\end{equation}
Consequently the symmetric response of \eqref{eq:symintro}, with the weight
included, also equals $Q_f(k)$.
\end{theorem}
\noindent\emph{Why a regular collar is useful.}
The collar hypothesis guarantees an admissible comparison function of
finite quadratic energy. To see why existence of the limit needs care,
take a constant trace $f$ and a nonconstant $k$. Translation by constants
and homogeneity give the symmetric quotient
$2|t|^{p-2}\mathsf E_{\sigma,g}(k)$. It tends to $+\infty$ for $1<p<2$
and to zero for $p>2$. In particular a finite response for every direction
at every trace would be false in the singular range.
\begin{proof}
Set $v_t=(u_{f+tk}-u)/t$ for $t\neq0$. Among $v\in W^{1,p}(M)$ of trace $k$,
this function minimizes
\[
 q_t(v)=\int_M F_t(q,dv)\,dV_g,\qquad
 F_t(q,b)=\frac{2\sigma(q)}{t^2}D_p(a(q)+tb,a(q)).
\]
Indeed the linear term subtracted from the energy is constant in this affine
class by \eqref{eq:DN}. The minimum is the quotient in \eqref{eq:qform}. We
separate the estimates for fixed competitors from the estimates on the moving
minimizers.

\smallskip
\noindent\emph{Upper bound.}
At a point in $R$ Taylor's formula gives $F_t(q,b)\to\langle Ab,b\rangle$. For
$p>2$, \eqref{eq:bup} for $|t|\leq1$ bounds the integrand by
$C(|a|^{p-2}|dv|^2+|dv|^p)$, which is integrable for $v\in K+W^{1,p}_0(M)$. On
$Z$ the integrand tends to zero. Dominated convergence gives
$q_t(v)\to\|A^{1/2}dv\|_2^2$. Infimizing over these functions gives the same
infimum as over the closure defining $\mathcal M$.

For $p<2$ choose $v\in K+\mathcal V$. Then $v\in W^{1,p}$ by finite volume, and
the integrand vanishes on $Z$ since $dv=0$ there. On $R$, \eqref{eq:bsing} gives
an integrable majorant $C\langle A dv,dv\rangle$. Dominated convergence and
minimization prove in both ranges that
\[
 \limsup_{t\to0} q_t(v_t)\leq Q_f(k).
\]
In particular $q_t(v_t)$ is bounded, as is also seen by comparison with $K$ alone.

\smallskip
\noindent\emph{Compactness for $p>2$.}
Since $|a|+|a+t\,dv_t|\geq |a|$, \eqref{eq:lowerB} implies
\[
 \|A^{1/2}dv_t\|_2^2\leq C q_t(v_t).
\]
Along a sequence attaining the lower limit pass to a weak limit $\xi$. The
affine space $A^{1/2}dK+\mathcal M$ is weakly closed. All its elements vanish
a.e.\ on $Z$. On each compact subset of $R$ one has $dv_t\rightharpoonup
A^{-1/2}\xi$ in $L^2$.

\smallskip
\noindent\emph{Compactness for $1<p<2$.}
In this range \eqref{eq:lowerB} does not immediately bound $\|dv_t\|_2$. Put
\[
 D_t=|a|+|a+t\,dv_t|=|du_f|+|du_{f+tk}|.
\]
By Proposition~\ref{prop:forward}, $\int_M D_t^p\,dV_g$ is bounded for
$0<|t|\leq1$. We have $dv_t=0$ wherever $D_t=0$, and use zero for the weighted
integrand at those points. By \eqref{eq:lowerB} and $\min_M\sigma>0$,
\[
 \int_M D_t^{p-2}|dv_t|^2\,dV_g\leq C q_t(v_t).
\]
H\"older's inequality with exponents $2/p$ and $2/(2-p)$ now gives
\begin{align*}
 \int_M |dv_t|^p\,dV_g
 &=\int_M\big(D_t^{p-2}|dv_t|^2\big)^{p/2}
                 D_t^{p(2-p)/2}\,dV_g\\
 &\leq \left(\int_M D_t^{p-2}|dv_t|^2\,dV_g\right)^{p/2}
       \left(\int_M D_t^p\,dV_g\right)^{(2-p)/2}\leq C .
\end{align*}
Applying Poincar\'e's inequality to $v_t-K$ gives a uniform $W^{1,p}$ bound.
Along a subsequence realizing the lower limit we may thus assume that
$v_t\rightharpoonup v$ in $W^{1,p}(M)$, where $\Tr v=k$. On $Z$ the integrand
has the exact value
\[
 F_t(q,dv_t)=\frac{2\sigma(q)}p |t|^{p-2}|dv_t|^p .
\]
It follows that $\int_Z|dv_t|^p\,dV_g\leq C|t|^{2-p}\to0$. Restriction to $Z$
preserves weak convergence in $L^p$, whence $dv=0$ almost everywhere on $Z$. We
have yet to show that $v$ lies in $H^1(M)$ and that its weighted energy on $R$
is finite. Both facts will follow from the lower bound.

\smallskip
\noindent\emph{The lower bound in both ranges.}
Let $c$ be a smooth covector field compactly supported in $R$. Convexity in $b$ yields
\[
 q_t(v_t)\geq\int_R\big(F_t(q,c)+
        \langle D_bF_t(q,c),dv_t-c\rangle\big)\,dV_g .
\]
We identify the fiber derivative with a covector by $g$. Off the support the
right integrand is zero. On the support we have uniform convergence
\[
 F_t(q,c)\longrightarrow\langle Ac,c\rangle,\qquad
 D_bF_t(q,c)=\frac{2\sigma}{t}(J(a+tc)-J(a))\longrightarrow 2Ac .
\]
These limits hold for either sign of $t$. On the compact support of $c$ the
second convergence is strong in both $L^2$ and $L^{p'}$. This suffices for the
weak $L^2$ convergence of the gradients on compact subsets of $R$ for $p>2$, and
for the weak $L^p$ convergence for $p<2$. Put $z=\xi$ on $R$ for $p>2$ and
$z=A^{1/2}dv$ there for $p<2$. In the latter case $z$ is at this stage only
locally in $L^p$. We obtain
\begin{equation}\label{eq:dualQ}
 \liminf_{t\to0} q_t(v_t)\geq
 \int_R \big(2\langle z,A^{1/2}c\rangle-|A^{1/2}c|^2\big)\,dV_g .
\end{equation}
Let $L=\liminf_{t\to0} q_t(v_t)<\infty$. We claim that $z\in L^2(T^*R)$ and
$\|z\|_2^2\leq L$. Indeed, $u$ is smooth on $R$ by Proposition~\ref{prop:reg},
so $A^{-1/2}$ is smooth there. For any $w\in C_c^\infty(R;T^*M)$ and any real
$\lambda$, take $c=\lambda A^{-1/2}w$ in \eqref{eq:dualQ}. Then
\[
 2\lambda\int_R\langle z,w\rangle\,dV_g-\lambda^2\|w\|_2^2\leq L.
\]
Maximizing over $\lambda$ gives
\[
 \left|\int_R\langle z,w\rangle\,dV_g\right|
       \leq L^{1/2}\|w\|_2 .
\]
By density and the Riesz representation theorem this functional has an $L^2$
representative of norm at most $L^{1/2}$. To spell out the identification,
call the representative $z_0$. On a relatively compact coordinate disk
$U\Subset R$ the difference $z-z_0$ is in $L^1(U)$ and pairs to zero with
each smooth covector supported there. Testing in each component of a
smooth orthonormal coframe proves $z=z_0$ almost everywhere on $U$.
A countable exhaustion of $R$ by such patches proves the assertion on $R$. This proves the claim.

For $p>2$, $\xi$ vanishes on $Z$ and belongs to $A^{1/2}dK+\mathcal M$, so
$Q_f(k)\leq\|\xi\|_2^2\leq L$. For $p<2$, the positive lower bound of $A$ on $R$
now gives $dv\in L^2(R)$. We already know that $dv=0$ on $Z$. Moreover
$W^{1,p}(M)\subset L^2(M)$ by the two-dimensional Sobolev inequality, since
$2p/(2-p)>2$. Thus $v\in H^1(M)$. The $H^1$ and $W^{1,p}$ traces agree by smooth
approximation in $H^1$ and the inclusion $H^1\subset W^{1,p}$. Since $K$ is
supported in the regular collar, $v-K\in\mathcal V$ and
\[
 Q_f(k)\leq\int_R\langle A dv,dv\rangle\,dV_g=\|z\|_2^2\leq L .
\]
Together with the upper bound this proves \eqref{eq:qform}. Averaging the two
quotients at $t$ and $-t$ cancels the linear terms and gives the symmetric
response.
\end{proof}

\subsection{The polarized form and its boundary current}
Let $B_f(h,k)=(Q_f(h+k)-Q_f(h-k))/4$. Denote the minimizing weighted covector by
$\xi_h$ in either range, so for $p<2$ it is $A^{1/2}dv_h$ on $R$. Orthogonality
to zero-trace increments implies
\begin{equation}\label{eq:polarboundary}
 B_f(h,k)=\langle\xi_h,\xi_k\rangle_{L^2}
         =\int_R\langle\xi_h,A^{1/2}dK\rangle\,dV_g .
\end{equation}
We explain why this is a conormal measurement even in the degenerate case. Use a
smaller connected collar box $U$ meeting a boundary arc of positive length and
with closure contained in the regular collar relative to $M$. Let $H$ lift $h$.
For $p>2$ choose $\phi_m\in W^{1,p}_0$ with $A^{1/2}d(H+\phi_m)\to\xi_h$ in
$L^2$. The lower ellipticity bound on the box and the Poincar\'e inequality with
zero trace on its boundary arc give
\[
 \|\phi_m-\phi_n\|_{H^1(U)}
 \leq C_U\|A^{1/2}d(\phi_m-\phi_n)\|_{L^2(U)} .
\]
The required Poincar\'e inequality follows by contradiction from compactness in
$L^2$, since a constant limit with zero trace on the arc must be zero. Thus
$H+\phi_m$ has a limit $v_h$ in $H^1(U)$. Continuity of the trace gives
$v_h=h$ on the boundary arc in the trace sense. To compare two lifts and
sequences, apply the same inequality to
$(H+\phi_m)-(\widetilde H+\widetilde\phi_m)$, whose trace vanishes on the arc.
The two weighted gradients converge to $\xi_h$, so the representatives
are equal. Using one approximating sequence on the whole surface also
proves agreement on overlaps, including any part of an overlap away from
the boundary. For $p<2$
use the global minimizing function directly.

On each such box $\xi_h=A^{1/2}dv_h$. A smooth zero-trace function supported in
the box gives an admissible variation in either minimization problem.
Orthogonality therefore implies
\[
 \Div_g\big((A dv_h)^\sharp\big)=0,\qquad \Tr v_h=h
\]
locally, where the sharp denotes the metric dual. By elliptic regularity $v_h$
is smooth on smaller boxes up to the boundary arc. Choose the lift $K$ with
support in a sufficiently thin collar over a compact subpatch of $\Gamma$. A
partition of unity decomposes $K$ into a sum of functions supported in the
smaller boxes. Integrating \eqref{eq:polarboundary} by parts separately in each
box and adding gives
\[
 B_f(h,k)=\int_\Gamma k\,(A dv_h)(\nu_g)\,dS_g .
\]
For a fixed subpatch compactly contained in $\Gamma$, a bounded $H^{1/2}$ to
$H^1$ lifting multiplied by a fixed collar cutoff gives $Q_f(k)\leq
C\|k\|_{H^{1/2}}^2$ there. This comparison can be made with a smooth lifting of
smooth data, for instance a harmonic extension times the cutoff. Cauchy--Schwarz
proves boundedness of the polarized pairing.

If $a$ is nonzero on all of $M$, the two-sided bounds on $A$ give $\mathcal
V=H_0^1$ in the singular range. In the degenerate range the image of $H^1_0$
under $A^{1/2}d$ is then closed by Poincar\'e. It contains the generators of
$\mathcal M$, and smooth compactly supported functions are dense in $H^1_0$. It
follows that $\mathcal M=A^{1/2}dH^1_0$. In either case
\begin{equation}\label{eq:qregular}
 Q_f(k)=\langle\Lambda_{\sigma C_{g,u}}^{\lin} k,k\rangle .
\end{equation}
This also follows by differentiating \eqref{eq:DE} and using
Proposition~\ref{prop:derivative}.

\subsection{Recovering the current from symmetric second
differences}\label{sub:currentfromenergy}

For the inverse problem the two comparison solutions need not both be known to
be regular near the boundary. We first recover the nonlinear current directly
from the symmetric differences. The key observation is that adding a multiple of
$f$ to a direction $k$ changes the parameter in a one-dimensional function by
only $O(t^2)$.
\begin{lemma}\label{lem:homresponse}
Let $E$ be a real $C^1$ functional on a real Banach space with $E(\lambda
f)=\lambda^p E(f)$ for $\lambda>0$. Denote the symmetric limit in
\eqref{eq:symintro} by $S_f(k)$ with $E$ in place of $\mathsf E_g$. If $S_f(k)$
exists as a finite real number, then for every $c\in\R$,
\begin{equation}\label{eq:shiftQ}
 S_f(k+cf)=S_f(k)+2c(p-1)DE(f)[k]+c^2p(p-1)E(f).
\end{equation}
\end{lemma}
\begin{proof}
Set $F(s)=E(f+sk)$ and let $\epsilon=1$ or $-1$. For $|ct|<1/2$,
\[
 E(f+\epsilon t(k+cf))=(1+\epsilon ct)^p
        F\left(\frac{\epsilon t}{1+\epsilon ct}\right).
\]
The new parameter differs from $\epsilon t$ by $-ct^2/(1+\epsilon ct)$. The
fundamental theorem of calculus and continuity of $F'$ give
\[
 F\left(\frac{\epsilon t}{1+\epsilon ct}\right)
   =F(\epsilon t)-ct^2F'(0)+o(t^2).
\]
Now expand $(1+\epsilon ct)^p=1+\epsilon pct+p(p-1)c^2t^2/2+O(t^3)$. In the sum
over the two signs the linear prefactor contributes
$pct(F(t)-F(-t))=2pct^2 F'(0)+o(t^2)$. The parameter shifts together contribute
$-2ct^2F'(0)+o(t^2)$. The quadratic prefactor gives $p(p-1)c^2t^2F(0)+o(t^2)$.
Subtract $2F(0)$ and divide by $t^2$. The remaining symmetric quotient tends to
$S_f(k)$. This establishes \eqref{eq:shiftQ} without a one-sided second order
expansion of $F$.
\end{proof}

\begin{proof}[Proof of Theorem~\ref{th:response}]
By Lemma~\ref{lem:energyone} and homogeneity the preceding lemma applies to
$E=\mathsf E_{g_j}$. Subtract the cases $c=1$ and $c=-1$. For each smooth $k$ it
gives
\begin{equation}\label{eq:symcurrent}
 \langle\Lambda_{p,g_j}(f),k\rangle
   =\frac{\mathsf S_{g_j,f}(k+f)-\mathsf S_{g_j,f}(k-f)}{4(p-1)} .
\end{equation}
The right hand sides coincide by hypothesis. Thus the two currents agree on
smooth tests and hence, by density, on $X_p(\bd)$.
Proposition~\ref{prop:transfer} yields noncriticality for $g_2$.

At each of the two noncritical solutions, Lemma~\ref{lem:energyone} and
Proposition~\ref{prop:derivative} give
\[
 \mathsf S_{g_j,f}(k)
    =\left.\frac{d^2}{dt^2}\right|_{t=0}\mathsf E_{g_j}(f+tk)
    =\langle\Lambda^{\lin}_{C_{g_j,u_j}}k,k\rangle .
\]
This also follows from \eqref{eq:qregular}. Polarization gives equality of the
linearized pairings for every pair of smooth boundary values. By density we
obtain \eqref{eq:lindata}. The identification of the two solutions and the
reconstruction in Section~\ref{sec:recovery} now give the desired isometry.
\end{proof}

The proof only needs the second variation at noncritical solutions after the
currents have been identified. Theorem~\ref{th:form} has a separate use. It
gives a local quadratic measurement even if the original solution has critical
points elsewhere in the surface.

\begin{corollary}\label{cor:energyfinite}
Fix $p\neq2$, $0<\alpha<1$, and a family of smooth metrics compact in the
$C^{1,\alpha}$ topology. There exist finitely many smooth traces
$f_1,\ldots,f_N$ with the following property. If the reduced energies of two
metrics in the family agree on a $C^{2,\alpha}$ neighborhood of each $f_j$, the
metrics are isometric by a boundary-fixing diffeomorphism. It suffices also
that, at every $f_j$, the symmetric responses exist and agree in all smooth
directions.
\end{corollary}
\begin{proof}
Use Corollary~\ref{cor:finite} with $\sigma=1$ and the fixed $p$. For the first
metric one listed trace is noncritical. Its responses exist by
\eqref{eq:qregular}. Equality of the two energies in a neighborhood gives
equality and existence of the second responses at that trace for both metrics.
In the alternative hypothesis this equality is given directly. Apply
Theorem~\ref{th:response}.
\end{proof}
The finite list specifies the voltages at which to linearize. At each of them
the hypothesis still involves every smooth direction.

\subsection{Boundary determination from the quadratic form}
We next determine what the quadratic form measures at one regular boundary
point. The leading coefficient depends only on the matrix of the linearized
conductivity there. To prove this directly we use a Dirichlet competitor for the
upper bound and a divergence-free current for the lower bound. Both tests are
supported in the same regular boundary patch. For a comparison of full boundary
symbols see~\cite[Corollary~2.2]{Col}. For boundary determination in the
nonlinear problem see also~\cite{SZ,Br,CF}.

Use local coordinates $(s,t)$ centered at $q_0\in\Gamma$, with $t\geq0$ inward,
and let $C(q)$ be the matrix of the density $\sigma C_{g,u}$ in these
coordinates. In particular $C$ includes the volume factor. Choose a nonzero real
function $\eta\in C_c^\infty(\R)$ and put $k_\delta(s)=\eta(s/\delta)$, extended
by zero off the patch for small $\delta>0$. With the Fourier transform
$\widehat\eta(\xi)=(2\pi)^{-1/2}\int_\R e^{-iS\xi}\eta(S)\,dS$, put
\[
 I_\eta=\int_\R|\xi|\,|\widehat\eta(\xi)|^2\,d\xi>0 .
\]
\begin{proposition}\label{prop:boundarylimit}
If $|du(q_0)|_g>0$, then for the corresponding local quadratic form
\begin{equation}\label{eq:limitlocal}
 \lim_{\delta\downarrow0}\frac{Q_f(k_\delta)}{I_\eta}
   =\sqrt{\det C(q_0)}
   =\sqrt{p-1}\,\sigma(q_0)|du(q_0)|_g^{p-2}.
\end{equation}
\end{proposition}
\begin{proof}
Shrink the coordinate box so that it is contained in a regular collar. Write
$C_0=C(q_0)=\left(\begin{smallmatrix}a_0&b_0\\b_0&c_0\end{smallmatrix}\right)$
and $d_0=\sqrt{a_0c_0-b_0^2}$. In the half-plane with variables $(S,T)$ the
constant coefficient solution with boundary value $\eta$ is given by
\[
 \widehat V(\xi,T)=e^{-\lambda(\xi) T}\widehat\eta(\xi),
 \qquad \lambda(\xi)=\frac{d_0|\xi|+i b_0\xi}{c_0}.
\]
In fact $c_0\lambda^2-2ib_0\xi\lambda-a_0\xi^2=0$, and
$\operatorname{Re}\lambda(\xi)>0$ for $\xi\neq0$. The value at $\xi=0$ does not
affect the Fourier integral. Let $P=C_0\nabla V$. Its second component is
$\widehat P_2=-d_0|\xi|\widehat V$. Thus its outward normal component at zero
has multiplier $d_0|\xi|$. Plancherel's theorem gives
\begin{equation}\label{eq:halfenergy}
 \int_{T>0}\nabla V^T C_0\nabla V\,dS\,dT
 =\int_{T>0}P^TC_0^{-1}P\,dS\,dT=d_0 I_\eta .
\end{equation}
Indeed the Fourier energy density is $2d_0^2\xi^2|\widehat V|^2/c_0$ and
integration in $T$ multiplies it by $c_0/(2d_0|\xi|)$ for $\xi\neq0$.

We localize the current by cutting off a stream function. Cutting off $P$
directly would introduce a nonzero divergence. Define $W$ by $\widehat W=-i
d_0\operatorname{sgn}(\xi)\widehat V$. Then
\[
 \widehat{\partial_T W}
   =\frac{i d_0^2\xi-b_0d_0|\xi|}{c_0}\widehat V
   =\widehat P_1,\qquad
 -\widehat{\partial_S W}=-d_0|\xi|\widehat V=\widehat P_2.
\]
The conjugate symmetry of the multipliers implies that $V,W$ are real. Since
$\widehat\eta$ decays rapidly, every differentiated Fourier integral is
absolutely convergent up to $T=0$. Both gradients are square integrable by
\eqref{eq:halfenergy}, and
$\sup_{T\geq0}(\|V(\cdot,T)\|_2+\|W(\cdot,T)\|_2)<\infty$ by the multipliers.
Let $\chi_L$ be one on the half-disk of radius $L$, supported in the half-disk
of radius $2L$, with $|\nabla\chi_L|\leq C/L$. Here support may meet $T=0$. Set
\[
 V_L=\chi_L V,\qquad
 P_L=(\partial_T(\chi_L W),-\partial_S(\chi_L W)).
\]
For large $L$, $V_L$ has trace $\eta$ and the normal component of $P_L$ agrees
with that of $P$ on $\supp\eta$. Also $\Div P_L=0$. We have $\nabla V_L\to\nabla
V$ and $P_L\to P$ in $L^2$. The tail terms tend to zero by square integrability,
and, for example,
\[
 \|W\nabla\chi_L\|_2^2\leq C L^{-2}\int_0^{2L}\|W(\cdot,T)\|_2^2\,dT
 \leq C/L .
\]
The same argument applies to $V$.

Fix $L$ and let $\delta$ be small enough for the rescaled supports to lie in the
coordinate box. Take the competitor $V_L(s/\delta,t/\delta)$, zero outside the
box. The cost in the quadratic form is its ordinary energy there. Substitution
$(s,t)=\delta(S,T)$ cancels the two factors $\delta^{-1}$ from the derivatives
against the area. Hence
\[
 \limsup_{\delta\downarrow0}Q_f(k_\delta)
 \leq\int_{T>0}\nabla V_L^T C_0\nabla V_L\,dS\,dT .
\]
For the reverse inequality let $P_{\delta,L}=\delta^{-1}P_L(s/\delta,t/\delta)$
on the box, extended by zero. Its support avoids the artificial sides and $\Div
P_{\delta,L}=0$. On a slightly larger regular box let $v$ denote the local
representative of the minimizer established after \eqref{eq:polarboundary}. Its
trace is $k_\delta$, and the energy on this box is at most $Q_f(k_\delta)$. The
nonnegativity of
\[
 \big|C^{1/2}\nabla v-C^{-1/2}P_{\delta,L}\big|^2
\]
on the box gives
\begin{align*}
 Q_f(k_\delta)
 &\geq 2\int P_{\delta,L}\cdot\nabla v\,ds\,dt
        -\int P_{\delta,L}^T C^{-1} P_{\delta,L}\,ds\,dt\\
 &=2d_0 I_\eta-\int_{T>0}P_L^T C(\delta S,\delta T)^{-1}P_L\,dS\,dT .
\end{align*}
Indeed the first integral reduces by integration by parts to
\[
 \int_\R \eta(S)(-P_{L,2})(S,0)\,dS
 =\int_\R \eta(S)(-P_2)(S,0)\,dS=d_0 I_\eta .
\]
The sign comes from the outward normal $-e_2$, and the change of boundary
variable cancels $\delta^{-1}$. The last integral over the half-plane is
understood over the support of $P_L$, where the rescaled coefficient is defined.
For fixed $L$, continuity and local uniform positivity imply uniform convergence
of $C(\delta S,\delta T)^{-1}$ to $C_0^{-1}$ on the support of $P_L$. Taking
first $\delta\downarrow0$ and then $L\to\infty$ gives the lower bound
$2d_0I_\eta-d_0I_\eta=d_0I_\eta$. The upper bound has the same limit by
\eqref{eq:halfenergy}. Finally $\det(\sigma C_{g,u})=\sigma^2(p-1)|du|_g^{2p-4}$
by \eqref{eq:det}, proving \eqref{eq:limitlocal}.
\end{proof}

\begin{corollary}\label{cor:boundarymetric}
Let $p\neq2$ and $du(q_0)\neq0$. The current at $f$ and the quadratic form for
variations supported near $q_0$ determine the induced arclength density of
$\widehat g=\sigma^{2/(2-p)}g$ at $q_0$. If $g$ is known, they determine
$\sigma(q_0)$.
\end{corollary}
\begin{proof}
Write the measured current as $j_f\,|ds|$, put $dS_g=\alpha |ds|$, and denote
the limit in \eqref{eq:limitlocal} divided by $\sqrt{p-1}$ by $\mu$. For the
unweighted case $\mu=|du|_g^{p-2}$. In this case the tangential and outward normal derivatives in a
$g$-orthonormal frame are $\partial_s f/\alpha$ and $j_f/(\alpha\mu)$,
respectively. Consequently
$\alpha^2|du|_g^2=(\partial_s f)^2+(j_f/\mu)^2$. Solving for $\alpha$ in
the unweighted case gives
\begin{equation}\label{eq:lengthformula}
 \alpha=\mu^{-1/(p-2)}
   \sqrt{(\partial_s f)^2+(j_f/\mu)^2}.
\end{equation}
For an unknown metric and weight, observe that
\[
 |du|_{\widehat g}^{p-2}=\sigma |du|_g^{p-2}=\mu .
\]
The currents and energy differences coincide by \eqref{eq:effectiveDN}. Thus
\eqref{eq:lengthformula} recovers $dS_{\widehat g}/|ds|$. If $g$ is known
instead, put $\alpha_g=dS_g/|ds|$. The current per unit $g$-arclength is $\mu\,\partial_{\nu_g}u$,
so $j_f=\alpha_g\mu\,\partial_{\nu_g}u$ in the chosen parameter. Therefore
\[
 s_*=\frac1{\alpha_g}\sqrt{(\partial_s f)^2+(j_f/\mu)^2}
       =|du|_g,\qquad \sigma=\mu\,s_*^{2-p}.
\]
Since $du(q_0)\neq0$, both $\mu$ and $s_*$ are strictly positive.
\end{proof}
If $\partial_s f(q_0)\neq0$, the collar required in this argument follows
immediately from the prescribed voltage and continuity, for every positive
weight. This determines the boundary value at $q_0$ using directions supported
in the patch.

\section{Determination of the genus and a test for noncriticality}\label{sec:topology}
Until now the inverse problem has been posed on a fixed surface. Suppose instead
that the boundary circles are given, but the number of handles is unknown. A
voltage and its current give a planar loop on each boundary circle by
\eqref{eq:winddef}. We shall show that the total winding differs from $-\chi(M)$
by the sum of the multiplicities of the interior critical points.
Theorem~\ref{th:exist} gives a voltage for which this sum vanishes.

Alessandrini and Magnanini~\cite{AM} related planar critical-point
counts to boundary data by index theory and the Gauss--Bonnet theorem.
We use their geometric approach with the local multiplicities of
Alessandrini and Sigalotti~\cite{AS}. The moving frame on the boundary
will convert the measured current and tangential derivative into a
degree. This argument is independent of the linear inverse theorem in
Appendix~\ref{app:hs}. For the question of how the topology can vary
when the linear boundary maps are close, see Korikov~\cite{Kor}.

\subsection{The moving boundary frame}
For a smooth trace $f$, the weak map determines the continuous representative of
$j_f$ by Lemma~\ref{lem:current} and the weighted identity following it. If
$d\widetilde s=\beta\,ds$ for a positive smooth $\beta$, then $\widetilde
j_f=\beta^{-1}j_f$ and $\partial_{\widetilde s}f=\beta^{-1}\partial_s f$. The
normalized loop is unchanged. Reversing the orientation of one boundary circle
leaves its current density unchanged since this density pairs with scalar test
functions. It reverses the sign of the tangential derivative. Thus the new loop
is the complex conjugate of the old one traversed in reverse. Conjugation and
reversal each negate the degree, so their combination preserves it. In the proof
we may therefore use the induced boundary orientations even when the measured
circles were parametrized independently.

For the proof take $ds=dS_{g_\circ}$ from Lemma~\ref{lem:frame}. The degree
calculation is independent of this choice, so no knowledge of $g_\circ$ is
required to use the formula. In the orthonormal frame $D_x,D_y$ of the flat
metric $g_\circ$ let $\nu,\tau$ denote the outward unit normal and positive unit
tangent. Our convention makes $(\nu,\tau)$ a positive frame. For a solution with
weight $\sigma$, set
\[
 X=\nabla_{g_\circ}u,\qquad
 a=\langle X,\nu\rangle_{g_\circ},\qquad
 b_1=\langle X,\tau\rangle_{g_\circ}=\partial_s f .
\]
Write $g=e^{2\lambda}g_\circ$. With $r=g_\circ$ we have $\rho_g=e^{2\lambda}$,
$|du|_g=e^{-\lambda}|X|_{g_\circ}$ and $\nabla_g u=e^{-2\lambda}X$. Substitution
into the weighted boundary identity gives
\[
 j_f=\sigma e^{(2-p)\lambda}|X|_{g_\circ}^{p-2}a
     =\gamma |X|_{g_\circ}^{p-2}a .
\]
This expression has value zero at $X=0$ by continuity, since its absolute value
is at most $\gamma |X|_{g_\circ}^{p-1}$. Conversely if $X\neq0$ and $b_1=0$,
then $a\neq0$ and $j_f$ has the same strict sign as $a$. Thus the measured pair
vanishes exactly at boundary critical points. If there are none, the homotopy
\[
 [0,1]\ni t\longmapsto
   \big(1-t+t\gamma|X|_{g_\circ}^{p-2}\big)a+i b_1
\]
never meets zero. Its real multiplier is positive throughout. The measured loop
and $a+i b_1$ therefore have the same winding on each component.

Along each boundary circle let $n:\Gamma\to\mathbb S^1$ represent $\nu$ in the
fixed frame $(D_x,D_y)$. Write $\widehat X=D_xu+iD_yu$ for the complex component
of $X$ in this frame. Then $\widehat X=n(a+i b_1)$ because $\tau$ is positive
rotation of $\nu$. The degree of a product of circle maps is the sum of their
degrees. This follows by adding their lifted arguments on a parametrizing
interval. We obtain
\begin{equation}\label{eq:moving}
\sum_\Gamma\deg_\Gamma\!\left(\frac{\widehat X}{|X|_{g_\circ}}\right)
     =\sum_\Gamma\deg_\Gamma n+\operatorname{wind}(f).
\end{equation}
The left side uses the fixed frame, while the measured winding uses the moving
normal and tangent frame. This difference accounts for the Euler characteristic.

\subsection{Counting the interior zeros}
\begin{proposition}\label{prop:count}
Suppose the boundary curve defining $\operatorname{wind}(f)$ never vanishes.
With the multiplicities $m_z=-\ind_z(\nabla_{g_\circ}u)>0$ of the interior
critical points, one has
\begin{equation}\label{eq:count}
 \operatorname{wind}(f)=-\chi(M)-\sum_{z:\,du(z)=0}m_z .
\end{equation}
\end{proposition}
\begin{proof}
The boundary assumption excludes a constant solution. Continuity and compactness
give $\min_{\bd}|X|_{g_\circ}>0$, so there is a collar free of zeros. All zeros
belong to a compact subset of the interior. They form a closed set, and each is
isolated by Lemma~\ref{lem:index}. An infinite set would have an accumulation
point which would itself be a zero, a contradiction.

Delete mutually disjoint open coordinate disks about the zeros, each containing
just its center as a zero. On the remaining compact surface the map $\widehat
X/|X|_{g_\circ}$ is continuous with values in the circle. The sum of its degrees
over the induced boundary is zero. Indeed the sum of the oriented boundary
cycles bounds the fundamental chain, so its image represents zero in
$H_1(\mathbb S^1;\Z)$. Each new boundary circle has orientation opposite to the
positive circle used for the local index. Thus
\[
 \sum_\Gamma\deg_\Gamma\!\left(\frac{\widehat X}{|X|_{g_\circ}}\right)
      =\sum_z\ind_z X=-\sum_z m_z .
\]
Here the sum on the left runs only over the original boundary circles. In the
last step we used the winding of the real vector field, with the sign checked in
Lemma~\ref{lem:index}.

It remains to compute the normal degrees. The global frame $D_x,D_y$ is parallel
for $g_\circ$ since it is Euclidean in each chart of the immersion. Let
$\mathcal J$ be rotation through $+\pi/2$. Then $\tau=\mathcal J\nu$ and
$\mathcal J\tau=-\nu$ points inward. Lift the tangent on a parametrizing
interval of a component to $\tau=\cos\vartheta D_x+\sin\vartheta D_y$. In the
boundary convention with the surface to the left we have
\[
 k_{g_\circ}=\langle\nabla^{g_\circ}_\tau\tau,\mathcal J\tau\rangle_{g_\circ}
            =d\vartheta/ds .
\]
The normal has lifted angle $\vartheta-\pi/2$. Thus the integral on a component
is $2\pi$ times its normal degree. On the original surface, before deleting the
disks, we get
\[
 2\pi\sum_\Gamma\deg_\Gamma n=\int_{\bd} k_{g_\circ}\,dS_{g_\circ}
      =2\pi\chi(M).
\]
The last equality is Gauss--Bonnet with boundary~\cite{doC}, since the Gaussian
curvature of $g_\circ$ vanishes. This argument counts each component on the
source surface and does not require a planar embedding. Equation
\eqref{eq:moving} now reads $-\sum_z m_z=\chi(M)+\operatorname{wind}(f)$,
proving \eqref{eq:count}.
\end{proof}

For comparison, take a smooth planar domain with $b$ boundary components,
$p=2$, unit weight and the Euclidean metric. Suppose the trace is constant
on each component, the constants are not all equal, and the gradient
has no boundary zeros. Then $\partial_s f=0$ and $j_f$ has a fixed sign
on each component. Every boundary loop has degree zero, so
\eqref{eq:count} gives $\sum_z m_z=b-2$. This is the case without
boundary critical points of Alessandrini and
Magnanini~\cite[Theorem~1.1]{AM}. Their formula also counts boundary
critical points with half multiplicity. Our nonvanishing condition on
the measured loop excludes such points.

\begin{proof}[Proof of Theorem~\ref{th:genus}]
For every smooth admissible trace, \eqref{eq:count} bounds the winding by
$-\chi(M)$. Apply Theorem~\ref{th:exist} with the given $g,\sigma,p$. Restrict
its solution to $M$ and let $f_*$ be its smooth trace. Variational uniqueness
identifies this restriction with the solution measured at $f_*$. Its
differential is nonzero on the boundary, so $f_*$ is admissible, and nonzero
throughout the interior, so the sum in \eqref{eq:count} is empty. Thus the upper
bound is attained. No compactness of a class of boundary traces is required.

Conversely, equality in \eqref{eq:count} with $\operatorname{wind}(f)=-\chi(M)$
forces the sum of the positive multiplicities to vanish. Thus the solution has
no interior critical points, and admissibility already excludes boundary
critical points. Since $\chi(M)=2-2g_{\rm top}-b$ for a connected compact
oriented surface with $b$ boundary circles, this proves Theorem~\ref{th:genus}.
The argument also applies to $p=2$.
\end{proof}

\paragraph{The orientation convention.}
On the Euclidean unit disk with $\sigma=1$ the function $u=x$ solves the
equation for every $p$. At the point $(\cos s,\sin s)$ the measured pair is
$(\cos s,-\sin s)$, so $\operatorname{wind}=-1$. On a concentric annulus the
inner component is traversed clockwise and its outward normal points towards the
hole. Its contribution for the same solution is $+1$. The two contributions sum
to zero. As a check including an interior zero, on the disk at $p=2$ take
$u=\operatorname{Re}(x+iy)^m$ for $m\geq2$. The measured loop is $m e^{-ims}$,
and the multiplicity at the origin is $m-1$. Formula \eqref{eq:count} gives
$-1-(m-1)=-m$.

\paragraph{An example of genus one.}
Let $\Omega$ be a closed round disk with three disjoint smaller open round disks
removed from its interior, with disjoint closures contained in the interior.
Pair the four boundary circles by two disjoint smooth arcs, one from the
exterior circle to a hole and one joining the other two holes, with interiors in
$\Omega^\circ$. Cut two copies along these arcs and glue each bank to the
opposite bank on the other sheet. The projection $\pi:M\to\Omega$ is an
unbranched double cover. Choose the arcs transverse to the boundary. Near an
endpoint the two pieces of a cut half-disk, taken from opposite sheets, join to
give a half-disk chart. Crossing a cut switches sheets, and a loop parallel to
any one boundary circle crosses exactly one cut. Hence the cover is connected
and each boundary circle lifts to one circle of degree two.

Lifting a triangulation doubles the Euler characteristic, giving
$\chi(M)=2(1-3)=-4$. Since $b=4$, the genus is one. With the pulled-back
Euclidean metric and unit weight, $u=x\circ\pi$ has unit parallel gradient and
solves the equation for every $1<p<\infty$. With pulled-back arclength the
measured loop on each lifted circle traverses its base loop twice. The outer
contribution is $-2$ and the three inner contributions are $+2$ each. Their sum
is $4$, which recovers $(2-4+4)/2=1$ as required.

\subsection{Selection of a noncritical boundary value}
If the genus is known, \eqref{eq:count} provides a test involving the boundary
values only. In the exact data setting one may choose a countable set of smooth
real traces dense among smooth traces in $C^{2,\alpha}$. For example, on each of
the finitely many parametrized boundary circles use real trigonometric
polynomials with rational coefficients. Smooth periodic functions can be
approximated in $C^3$ by their Fourier sums, by repeated integration by parts in
the Fourier coefficients. Rational approximation of each finite sum and the
continuous inclusion $C^3\hookrightarrow C^{2,\alpha}$ give the stated density
among smooth functions.

The density just used is relative to the smooth traces and requires no
separability assertion about the full H\"older space. In any enumeration of
these traces there is a finite index at which the loop is nowhere zero and has
total degree $2g_{\rm top}+b-2$. Indeed Theorem~\ref{th:exist} supplies a smooth
noncritical trace. For the weighted version of Proposition~\ref{prop:ift} use
$\NN_{p,\sigma,g}$ in its proof. The linearized conductivity becomes $\sigma
C_{g,u}$, still smooth and uniformly elliptic because $\min_M\sigma>0$ and the
background is noncritical. The same zero-trace Dirichlet isomorphism and
implicit function argument give continuity of the solution in $C^1$ for
$C^{2,\alpha}$ perturbations of the trace. Hence there is a neighborhood of the
trace whose solutions are still noncritical. The enumeration meets this
neighborhood. This is an existence statement for an exact current function at
each candidate trace. It gives no bound on the index of success and no procedure
for deciding nonvanishing from finitely many point samples alone.

A single voltage and its current can also give geometric bounds.
Kar and Wang~\cite{KW} obtained upper and lower bounds for the size of
an inclusion in a planar weighted $p$-Laplace problem from one such pair.
Here the geometric quantity is the genus. For each admissible trace,
\eqref{eq:count} gives the exact discrepancy
\[
 g_{\rm top}-\frac{2-b+\operatorname{wind}(f)}2
     =\frac12\sum_{z:\,du(z)=0}m_z .
\]
Since the genus is a nonnegative integer, a single admissible trace gives
the lower bound
\[
 g_{\rm top}\ \geq\
 \max\left\{0,\left\lceil
    \frac{2-b+\operatorname{wind}(f)}{2}
 \right\rceil\right\}.
\]
The number inside the ceiling can be a half-integer. For example, the
quadratic harmonic polynomial on the disk above gives $-1/2$. Moreover,
rounding can yield the true genus even with one simple critical point.
The test for noncriticality is equality of the \emph{unrounded} winding
with $2g_{\rm top}+b-2$. The running maximum over admissible traces in
the enumeration eventually attains the true maximum. The observed values
alone give no stopping criterion in this argument when the genus is unknown.

For an individual nonvanishing loop, a perturbation smaller in supremum norm
than its minimum modulus preserves the degree by a straight-line homotopy. There
can be no positive lower bound on this modulus over all admissible traces.
Indeed for $t>0$ the trace $tf$ gives the loop
\[
 t^{p-1}j_f+i t\partial_s f ,
\]
which is still nonvanishing and tends uniformly to zero as $t\downarrow0$.

\subsection{Two surfaces with identified boundaries}
For the linear equation $(\Delta_g+q)v=0$, C\^arstea, Liimatainen and
Tzou~\cite[Theorem~1.1]{CLT} recover the surface and the potential up to
the conformal gauge, allowing the two surfaces to have different
topologies at the outset. For the $p$-Laplace equation the winding
formula first identifies the genus. We can then apply the fixed-surface
metric theorem after extending the boundary identification.

\begin{corollary}\label{cor:twosurfaces}
Let $M_1,M_2$ be compact connected oriented smooth surfaces with nonempty
boundary, and let $\phi:\partial M_1\to\partial M_2$ be an
orientation-preserving smooth boundary diffeomorphism. Suppose $p\neq2$ and
\[
 \langle\Lambda_{p,g_1}(f),k\rangle
 =\langle\Lambda_{p,g_2}(f\circ\phi^{-1}),k\circ\phi^{-1}\rangle
\]
for all smooth $f,k$ on $\partial M_1$. There is a smooth diffeomorphism
$\Phi:M_1\to M_2$ with $\Phi|_{\partial M_1}=\phi$ and $\Phi^*g_2=g_1$.
\end{corollary}
\begin{proof}
Transport a boundary density by $\phi$. Equality of the pairings identifies the
current functions, and the tangential derivatives of corresponding data coincide
in transported parameters. Therefore the admissible traces and all the degrees
in \eqref{eq:winddef} correspond. Theorem~\ref{th:genus} shows that the Euler
characteristics are equal. The numbers of boundary components are already equal.
By the classification of compact smooth surfaces~\cite[Chapter~9, Theorems~3.7
and~3.11]{Hir} the two surfaces are diffeomorphic. We explain why the map can be
chosen with the required orientation and trace.

First, every orientable model of genus $g_{\rm top}$ with $b$ holes admits an
orientation-reversing self-diffeomorphism. For example, double a planar disk
with $g_{\rm top}$ holes along its boundary. The double has Euler characteristic
$2-2g_{\rm top}$ and the reflection exchanging copies is smooth in reflected
collar coordinates. Remove $b$ disjoint small invariant open disks centered on
the fixed curve. The reflection restricts to the desired map on this model.
Transporting it to $M_2$ allows a change of orientation of the initial
diffeomorphism if necessary.

We can realize any permutation of the boundary circles by a sequence of
interchanges. A regular neighborhood of two boundary circles and a connecting
embedded arc is a pair of pants. In a disk with two equal symmetric subdisks
removed, rotate by $\pi$ on the region of the holes and taper the angle smoothly
to zero near the outer boundary. Extending by the identity gives the
interchange. In the annulus the complement of the chosen neighborhood can be
taken to be a disk. After these interchanges we have an orientation-preserving
diffeomorphism $\Psi:M_1\to M_2$ matching $\phi$ on the set of boundary
components.

On each circle of $\partial M_2$ the remaining discrepancy
$\phi\circ(\Psi|_{\partial M_1})^{-1}$ is an orientation-preserving circle
diffeomorphism. In a period $2\pi$ parameter lift it to $\beta(s)$ with
$\beta(s+2\pi)=\beta(s)+2\pi$ and $\beta'>0$. The functions $(1-t)s+t\beta(s)$
have positive derivative for $0\leq t\leq1$. On disjoint collars take $t$ to be
a smooth function of collar distance valued in $[0,1]$, equal to one near the
boundary and zero near the inside edge. The angular maps commute with addition
of $2\pi$ and have smooth inverses depending on that distance. Keeping the
collar distance fixed gives a smooth diffeomorphism, extended by the identity
elsewhere. Composing $\Psi$ with it yields a map $\Psi_0$ with precisely the
prescribed trace.

Put $\widetilde g_2=\Psi_0^*g_2$. Formula \eqref{eq:cov} and the assumed equality give
\[
 \langle\Lambda_{p,g_1}(f),k\rangle
    =\langle\Lambda_{p,\widetilde g_2}(f),k\rangle
 \qquad(f,k\in C^\infty(\partial M_1)).
\]
First extend in $k$ by continuity of each functional, then in $f$ by
Lemma~\ref{lem:energyone} and density. Theorem~\ref{th:main} gives a
boundary-fixing $\Theta:M_1\to M_1$ with $\Theta^*\widetilde g_2=g_1$.
Consequently $\Phi=\Psi_0\circ\Theta$ satisfies both $\Phi|_{\partial M_1}=\phi$
and $\Phi^*g_2=g_1$.
\end{proof}

\appendix
\section{The linear anisotropic Calder\'on theorem}\label{app:hs}

For convenience we give the precise form of the result of Henkin and
Santacesaria used in Section~\ref{sec:recovery}. We explain how the weak pairing
in \eqref{eq:linDN} gives their current one-form, and how the regularity of the
change of variables follows from the smoothness of the two conductivities.

\begin{theorem}[Henkin--Santacesaria]\label{th:HS}
Let $M$ be a compact connected oriented smooth surface with nonempty smooth
boundary. If $C_1,C_2$ are smooth positive symmetric conductivity densities,
then $\Lambda^{\lin}_{C_1}=\Lambda^{\lin}_{C_2}$ if and only if there exists an
orientation-preserving smooth diffeomorphism $\Phi:M\to M$ fixing $\bd$
pointwise and satisfying $\Phi^*C_2=C_1$.
\end{theorem}
\begin{proof}
The uniqueness assertion is Corollary~1.2 of Henkin and Santacesaria~\cite{HS}.
In this application $M$ is fixed, so its genus is known. To use their
formulation for surfaces in $\R^3$, realize $M$ as a smooth closed oriented
surface of the specified genus with finitely many disjoint open disks
removed~\cite[Chapter~9]{Hir}. Transport both densities by this same
realization. The metric induced by the embedding plays no role in the
measurements.

We first identify the tensor convention. Write $C=(C^{ij})$ in the
coordinate density of a positive chart. For a covector $\alpha$ let
$w^i=C^{ij}\alpha_j$ and define a map of one-forms by
\[
 \mathfrak c\,\alpha=w^1dx^2-w^2dx^1 .
\]
It is characterized by
$\beta\wedge\mathfrak c\,\alpha=C(\alpha,\beta)$, identifying densities
with two-forms by the orientation. This gives an intrinsic map, with
the symmetry and positivity of the associated bilinear form. The pairing
is nondegenerate, so it determines $\mathfrak c$ uniquely and conversely
determines $C$ from $\mathfrak c$. Since wedge products commute with
orientation-preserving pullback, the two descriptions have the same
change-of-variables law.

For smooth Dirichlet data the solution $v$ is smooth up to the boundary.
Its current one-form is $j=\mathfrak c\,dv$, with $w^i=C^{ij}\partial_j v$. Directly,
\[
 dj=(\partial_i w^i)dx^1\wedge dx^2,\qquad
 d\psi\wedge j=C(dv,d\psi)
\]
when a positive density is identified with its oriented two-form. Thus $dj=0$
for the solution and Stokes' formula gives
\[
 \int_{\bd}(\Tr\psi)j=\int_M d(\psi j)=\int_M C(dv,d\psi).
\]
For each smooth trace of $v$, equality of the weak maps identifies the integrals
of the two restricted one-forms against every smooth boundary test function.
Since those one-forms are smooth, they agree pointwise on every component.

We explain the passage to the $C^1$ Dirichlet data used
in~\cite[(1.2)--(1.3)]{HS}. For $f\in C^1(\bd)$ write $v$ for the
$H^1$ solution and $j=\mathfrak c\,dv\in L^2$. The equation $dj=0$ holds
in distributions. Its tangential trace is the distribution defined by
\[
 \langle \iota^*j,k\rangle=\int_M d\psi\wedge j,\qquad
 \Tr\psi=k,\qquad \iota:\bd\hookrightarrow M .
\]
Independence of $\psi\in H^1(M)$ follows from the weak equation,
and the trace lifting estimate gives
$\|\iota^*j\|_{H^{-1/2}}\leq C\|j\|_{L^2}$.
For smooth data this agrees with the ordinary restriction by Stokes'
formula. Approximate $f$ in $C^1$, hence in $H^{1/2}$, by smooth $f_m$.
The estimate preceding \eqref{eq:linDN} gives $v_m\to v$ in $H^1$ and
$j_m\to j$ in $L^2$.

One can also identify this trace on a single arc without any global
conjugate function. Take a flattened half-rectangle $U$ with base on the
arc and with the interior on the left of the positively oriented base.
Since $dj_m=0$ and $U$ is simply connected, write $j_m=dH_m$ there,
normalizing each $H_m$ to have mean zero on $U$. Poincar\'e's inequality
gives $\|H_m-H_l\|_{H^1(U)}\leq C\|j_m-j_l\|_{L^2(U)}$. Thus $H_m\to H$
in $H^1(U)$ with $dH=j$. For tests supported on the base, passage to
the limit in the tangential derivative of the trace gives
\[
 \langle\iota^*j,k\rangle
    =-\int_{\text{base}}(\Tr H)\,dk .
\]
This is precisely the tangential restriction of the current in the sense
of distributions. In the formulation of~\cite{HS} this restriction has
an $L^q$ representative for each $1<q<\infty$. The $W^{1,q}$
solution in that formulation with $q>2$ is an $H^1$ solution by finite
volume and hence equals $v$ by uniqueness. Equality as distributions
identifies those representatives almost everywhere. Thus the weak
pairings supply the full current hypothesis of~\cite[Corollary~1.2]{HS}.

We obtain a $C^3$ diffeomorphism $\Phi$ fixing the whole boundary with
$\Phi_*C_1=C_2$. At the boundary its derivative fixes tangent vectors and maps
the inward side to the inward side. Its determinant is therefore positive there,
hence everywhere by connectedness.

To see that this diffeomorphism is smooth, normalize $C_j$ by $A_j=(\det
C_j)^{-1/2}C_j$, so $\det A_j=1$ and $\Phi_* A_1=A_2$. Each such density
specifies a smooth conformal structure. For instance, choose a smooth positive
volume density $\mu$ and define a metric $h_j$ by $h_j^{-1}=A_j/\mu$. In a chart
with $\mu=m|dx^1dx^2|$, the determinant of the matrix of $h_j$ is $m^2$, so
$dV_{h_j}=\mu$ and $A_j=h_j^{-1}dV_{h_j}$. In positively oriented isothermal
charts for these two metrics each $A_j$ has identity matrix. The local map
$\Psi$ representing $\Phi$ then satisfies
\[
 D\Psi(D\Psi)^T=(\det D\Psi)I .
\]
Consequently $D\Psi$ is a positive scalar multiple of a rotation. The
Cauchy--Riemann equations give holomorphicity in the interior. At a boundary
point extend the two smooth metrics across the boundary and choose isothermal
charts on full neighborhoods. The coordinate expression of the boundary
identification in these charts is smooth. Each component of $\Psi$ is harmonic
on the interior side with these smooth Dirichlet data on the arc. Local boundary
regularity for the Laplacian~\cite[Chapter~6]{GT} gives smoothness up to the
arc, and applying the same argument to the inverse gives a smooth
diffeomorphism.

Conversely, if $\Phi^*C_2=C_1$ and $\Phi$ fixes $\bd$, composition with
$\Phi^{-1}$ carries the solution for $C_1$ to the solution for $C_2$ with the
same trace. Changing variables in \eqref{eq:linDN} then gives equality of the
linear maps.
\end{proof}
\section*{Acknowledgments}
C.I.C. was supported by the National Science and Technology Council of Taiwan, grant 113-2115-M-A49-018-MY3.
M.K. was supported by the
Anusandhan National Research Foundation (ANRF) under Advanced Research Grant~ANRF/ARG/2025/012391/MS.

\subsection*{Use of AI-assisted tools}
Generative AI tools have been used in the production of this paper for drafting, proof exploration, and quality control. The authors have reviewed the manuscript and assert both credit and responsibility for its contents.

\end{document}